\documentclass[preprint,11pt]{elsarticle}
\usepackage[margin=2.5cm]{geometry}

\usepackage[utf8]{inputenc}
\usepackage{amssymb}
\usepackage{amsmath}
\usepackage{amsthm}
\usepackage{graphicx}
\usepackage{caption}
\usepackage{subcaption}
\usepackage{xfrac}
\usepackage{xcolor}
\usepackage[hidelinks]{hyperref}
\usepackage{cleveref}
\usepackage{lineno}
\graphicspath{{figures/}{./}}
\usepackage{changes}

\newtheorem{proposition}{Proposition}
\newtheorem{lemma}{Lemma}
\newtheorem{corollary}{Corollary}
\theoremstyle{remark}
\newtheorem{remark}{Remark}

\newcommand{\defined}{:=}
\newcommand{\eqdef}{=:}

\newcommand{\pd}[2]{\frac{\partial{#1}}{\partial{#2}}}
\newcommand{\structinner}[2]{\langle\kern-1pt\langle #1, #2 \rangle\kern-1pt\rangle}
\newcommand{\gen}[2]{\{#1,#2\}}            
\newcommand{\skw}[1]{\widehat{#1}}         
\newcommand{\base}{\mathcal{C}}
\newcommand{\fiber}{\mathcal{F}}
\newcommand{\solid}{\mathcal{S}}
\newcommand{\Emb}{\mathcal{E}}
\newcommand{\dV}{\mathrm{d}V}
\newcommand{\dC}{\mathrm{d}\base}
\newcommand{\dF}{\mathrm{d}\fiber}

\journal{Computer Methods in Applied Mechanics and Engineering}

\begin{document}
\begin{frontmatter}

\title{Embedding structures in continua: nonlinear models and finite element discretizations}

\author[1]{David Portillo}
\ead{david.portillo@upm.es}

\author[1,2]{Ignacio Romero\corref{cor1}}
\ead{ignacio.romero@upm.es}

\affiliation[1]{organization={Department of Mechanical Engineering, Universidad Polit\noexpand\'ecnica de Madrid},
  addressline={Jos\noexpand\'e Guti\noexpand\'errez Abascal, 2},
  postcode={28006},
  city={Madrid},
  country={Spain}}
\affiliation[2]{organization={IMDEA Materials Institute},
  addressline={Eric Kandel 2},
  postcode={28906},
  city={Getafe, Madrid},
  country={Spain}}

\cortext[cor1]{Corresponding author.}

\begin{abstract}
  This work extends a recently proposed framework for embedding structural members in deformable
  continua to the regime of finite deformations and finite rotations. As in the linear theory, the
  kinematics of the continuum and the structure are constrained to be compatible in an energy sense,
  extending ideas of the Arlequin method. In the nonlinear setting, however, the natural space of
  Lagrange multipliers depends on the current configuration of the structure. We propose a
  formulation in which the multipliers are built with the current orientation of the fibers and the
  compatibility constraint is measured on the deformed structure. The resulting coupling is
  objective, its constraint is satisfied exactly at every load level, and the linearized problem
  solved in every Newton iteration has the structure of the linear embedded problem and inherits its
  stability. The resulting mixed finite element method is independent of the meshes of the solid and
  the structure. Numerical examples of beams and shells embedded in hyperelastic solids illustrate
  the performance of the approach.
\end{abstract}

\end{frontmatter}


\section{Introduction}
\label{sec-intro}
Many solids of engineering and biological interest consist of a deformable matrix reinforced
with slender inclusions: fibers, rebars, membranes, collagen rings, etc. When the inclusions
are modeled as structures (beams, shells, rigid bodies) and the matrix as a continuum, the
resulting boundary value problem involves bodies of mixed dimensionality whose solution fields
live in functional spaces that, in general, do not admit traces on lower-dimensional manifolds.
The problem has a long history in the analysis of reinforced concrete, where the rebars are
modeled as one-dimensional members embedded in the elements of the
matrix~\cite{phillips1976pice,elwi1989jem}, and it appears in many other contexts, such as the
coupling of one- and three-dimensional models of vascularized
tissues~\cite{dangelo2008m3as,koppl2018m3as,laurino2019m2an} and of diffusion in solids with
embedded fibers~\cite{schenk2023rs,romero2026arxiv} and the immersed and fictitious domain
methods for structures in fluids~\cite{peskin2002an,glowinski1999ijmf,boffi2008cmame}.
Different strategies have been proposed to couple such bodies, including constrained
formulations~\cite{romero2018iu,romero2023jg,schenk2023rs}, mortar-type
methods~\cite{Steinbrecher2020,Steinbrecher2022,steinbrecher2022cm,Firmbach2024}, which build on
the theory of mortar methods and Lagrange
multipliers~\cite{babuska1973nm,belgacem1999nm,wohlmuth2000sinum}, and variationally consistent
formulations for fiber-reinforced materials~\cite{khristenko2021cma}. When the fibers are
dense and thin, they can also be smeared into an anisotropic continuum, as in the classical
theory of fiber-reinforced composites~\cite{spencer1984} and in the constitutive models of soft
tissues~\cite{holzapfel2000je,gasser2006jrsi}, but this approach cannot represent individual
structural members, their bending and torsional stiffness, or their arrangement.

In a previous work~\cite{portillo2026cmame}, the authors proposed a general framework to embed
structures into continua in the linearized theory. The approach extends the Arlequin
method~\cite{dhia2001iu,dhia2005iu} and imposes the compatibility of the displacements of the
continuum and the embedded structure in the energy sense, using an inner product that is naturally
defined on the structure. In that work it was shown that, when the Lagrange multipliers are
chosen in the same space as the generalized displacements of the structure, both the continuum
problem and its mixed finite element discretization are well-posed. The same ideas have been applied to the
diffusion problem in solids with embedded one-dimensional fibers, for which the well-posedness of
the coupled problem and the convergence of its finite element approximation have been
proved~\cite{romero2026arxiv}.

The goal of the present article is to extend the aforementioned framework to finite deformations. The
extension is not immediate because the configuration space of nonlinear structural models is a nonlinear
manifold, not a linear space: the cross-sections of a geometrically exact
beam~\cite{reissner1972zamp,simo1985cmame,simo1986cmame,meier2019acme,romero2017uv} rotate in $SO(3)$ and the
directors of a shell~\cite{simo1989cmame} move on the unit sphere. As a consequence, the space of generalized displacements,
which in the linear theory is also the space of multipliers, is replaced by the tangent space to
the configuration manifold, and the latter depends on the unknown configuration of the
structure. We will show that building the multipliers with the current orientation of the
fibers, and measuring the constraint on the deformed structure, yields an objective formulation
whose linearization has the structure of the linear problem and inherits its stability
properties.

The remainder of the article is organized as follows. Section~\ref{sec-model} summarizes the
linear models, the abstract description of structures, and the linear coupling
of~\cite{portillo2026cmame}.
Section~\ref{sec-nonlinear} presents the nonlinear models of continua, beams, and shells in
the same unified language, and Section~\ref{sec-nl-coupling} introduces the nonlinear
coupling formulation. The finite element discretization is described in
Section~\ref{sec-fem}, numerical examples are presented in Section~\ref{sec-examples}, and
Section~\ref{sec-summary} summarizes the main results and conclusions. The main symbols are listed in
Table~\ref{tab-symbols}.

\begin{table}[htbp]
  \centering
  \footnotesize
  \caption{List of the main symbols employed.}
  \label{tab-symbols}
  \begin{tabular}{ll}
    \hline
    $\Omega$, $\partial_D\Omega$ & Domain of the solid, Dirichlet boundary\\
    $\{E_i\}_{i=1}^3$ & Cartesian basis\\
    $\solid$, $\base$, $\fiber$ & Structure, base manifold, fiber manifold\\
    $n$, $m$ & Base and fiber dimensions\\
    $\Pi_{\base}$, $\Pi_{\fiber}$, $\Pi$ & Base, fiber, and complete projection\\
    $\Emb$ & Embedding of the structure, $\Emb=\Pi^{-1}$\\
    $(\sigma,\xi)$, $\Xi$ & Base and fiber coordinates, vector in the fiber\\
    $\tilde\solid,\tilde\base,\tilde\fiber$ & Overlap of solid and structure, and its projections\\
    $\ell$, $\ell_{\base}$, $\ell_{\fiber}$ & Characteristic lengths\\
    $u$ & Displacement of the solid (linear theory)\\
    $\gen{\Sigma}{\Theta}$ & Displacement of the structure (linear theory), $\Theta=\skw{\theta}$\\
    $\varphi$ & Deformation of the solid (nonlinear theory)\\
    $\gen{r}{\Lambda}$ & Configuration of the structure (nonlinear theory)\\
    $\gen{\gamma}{\mu}$ & Lagrange multipliers\\
    $i_{\fiber}$ & Inertia of the fiber\\
    $V_{LE}$, $V_{ST}$ & Potential energies of the solid and the structure (linear)\\
    $V_{NLE}$, $V_{NLST}$ & Potential energies of the solid and the structure (nonlinear)\\
    $X$, $Y$, $Z$ & Spaces of solid displacements, structure displacements, multipliers\\
    $\langle\cdot,\cdot\rangle_{\Omega}$, $\structinner{\cdot}{\cdot}$ & Inner products of the solid and of the structure\\
    $k$, $t_k$ & Load step index and pseudo-time\\
    \hline
  \end{tabular}
\end{table}

\section{Linear models and their coupling}
\label{sec-model}
This section summarizes the linear models, the unified description of structures, and the
coupling method of~\cite{portillo2026cmame}, to which we refer for details. As shown in
Section~\ref{sec-nl-coupling}, they provide the template of every step of the nonlinear
formulation.

\subsection{Linearized elasticity}
\label{subs-linear-continuum}

We restrict the exposition to three-dimensional elasticity, the template of more complex
continuum models. An elastic body is identified with an open, bounded set
$\Omega\subset\mathbb{R}^3$ with smooth boundary, whose points are denoted as $x$. Its deformation
is described with the displacement field $u$, which belongs to $X\defined[H^1_\partial(\Omega)]^3$,
the space of vector fields with square-integrable derivatives that vanish on the Dirichlet
boundary $\partial_D\Omega$, a part of the boundary with nonzero measure. If $\ell$ is a
characteristic length of the domain, for example, its diameter, two fields $u,v\in X$ have the
inner product
\begin{equation}
  \label{eq-inner-linearized}
  \langle u , v \rangle_{\Omega}
  \defined
  \int_{\Omega}
  \left( u\cdot v + \ell^2\, Du\cdot Dv \right) \dV\ ,
\end{equation}
where $Du=\pd{u_i}{x_j}E_i\otimes E_j$, the dot indicates the contraction of all indices, and
$\{E_i\}_{i=1}^3$ is the Cartesian basis. By Korn's inequality, the norm induced by this inner
product is equivalent to the energy norm.

A key feature of this model, which will be exploited repeatedly, is that it possesses a
variational statement: given external volume forces and surface tractions, the equilibrium
displacement minimizes a potential energy $V_{LE}:X\to\mathbb{R}$. In the linear theory, this
potential is quadratic, $V_{LE}(u)=\frac12a_{LE}(u,u)-f_{LE}(u)$, with $a_{LE}$ the bilinear form
of elasticity and $f_{LE}$ the work of the external loads.

\subsection{Structures as fiber bundles}
\label{subs-reduced}

\begin{figure}[htbp!]
  \centering
  \includegraphics[width=0.7\textwidth]{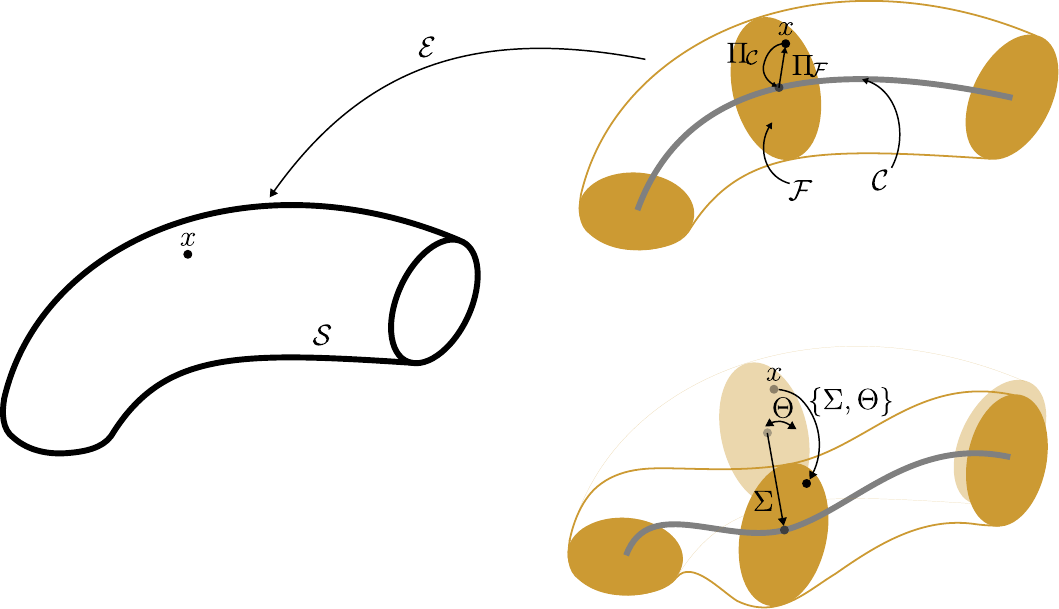}
  \caption{A beam modeled as a fiber bundle (top), with its base $\base$, its fiber $\fiber$, and
    the projections $\Pi_{\base}$, $\Pi_{\fiber}$; the embedding $\Emb$ maps the bundle onto the
    domain $\solid$ occupied by the beam (left). The displacement of the beam is described by the
    displacement $\Sigma$ of the base and the rotation $\Theta$ of the fibers (bottom).
    From~\cite{portillo2026cmame}.}
  \label{fig-beam-bundle}
\end{figure}

Structural models ---rigid bodies, beams, shells--- are reduced models that can be understood as
truncated asymptotic expansions of the equations of the continuum. The key idea
of~\cite{portillo2026cmame} is to give them a common description, which is then exploited to
formulate the coupling once for all of them. A structure is a deformable body that occupies,
like any other, a domain $\solid\subset\mathbb{R}^3$. In contrast with general bodies, however, a
structure can also be identified with a fiber bundle: there exist a base $\base$ of dimension $n$
(a point for a rigid body, a curve for a beam, a surface for a shell) and a fiber $\fiber$ of
dimension $m=3-n$ (the whole body, the cross-section, the thickness segment), identified with a
bounded subset of $\mathbb{R}^m$, together with a projection
$\Pi=(\Pi_{\base},\Pi_{\fiber}):\solid\to\base\times\fiber$. We call $(\sigma,\xi)=\Pi(x)$ the
base and fiber coordinates of a point $x\in\solid$, and the inverse of $\Pi$ is the embedding
$\Emb:\base\times\fiber\to\solid$. Figure~\ref{fig-beam-bundle} illustrates these definitions for
a beam. Integrals over the structure can be computed on $\base\times\fiber$ through the
embedding,
\begin{equation}
  \label{eq-jacobian}
  \int_{\solid} f\,\dV = \int_{\base}\int_{\fiber} (f\circ\Emb)\, J\; \dF\,\dC\ ,
  \qquad
  J(\sigma,\xi)\defined\left|\pd{\Emb(\sigma,\xi)}{(\sigma,\xi)}\right| ,
\end{equation}
where $J$ is the Jacobian of the embedding. We assume that the embedding is bi-Lipschitz, i.e.,
that its derivative is bounded and $J\ge J_{min}>0$ on $\base\times\fiber$. This holds if the
fibers are small compared with the radii of curvature of the structure, the usual assumption of
structural theories.

All structures possess two characteristic dimensions: $\ell_{\base}$, associated to the base (the
length of a beam, the square root of the area of a shell), and $\ell_{\fiber}$, associated to the
fiber (the gyration radius of the cross-section of a beam, the thickness of a shell). Structural models are
precisely those in which $\ell_{\fiber}\ll\ell_{\base}$. The fiber is collapsed onto the base, and
the fields of the structure are functions on $\base$. The characteristic length of the structure is
then that of its base,
\begin{equation}
  \label{eq-ell}
  \ell\defined\ell_{\base}\ ,
\end{equation}
just as the characteristic length of a continuum is that of its domain. For a rigid body ($n=0$),
the base is a point and $\ell$ is the size of the body. This choice differs from the geometric
mean $(\ell_{\base}^{\,n}\ell_{\fiber}^{\,m})^{1/3}$ employed in~\cite{portillo2026cmame}, and it is
justified in Section~\ref{subs-ell}.

In the linear theory, the base moves with a displacement $\Sigma$ and each fiber rotates rigidly
with an infinitesimal rotation $\Theta=\skw{\theta}$, so that the displacement of the structure is
the generalized field
\begin{equation}
  \label{eq-general-psi}
  \gen{\Sigma}{\Theta}(\sigma,\xi) \defined \Sigma(\sigma) + \Theta(\sigma)\,\Xi(\xi)
  = \Sigma(\sigma) + \theta(\sigma)\times\Xi(\xi)\ ,
\end{equation}
where $\Xi=\xi^iE_i$ is the position vector in the fiber, measured from its centroid. A field of
this form is completely described by the pair $\gen{\Sigma}{\Theta}$, and these pairs belong to
the space
\begin{equation}
  \label{eq-struct-space}
  Y \defined
  \left\{
    \gen{\Sigma}{\Theta},\
    \Sigma \in [H^1(\base)]^3,\
    \theta\in [H^1(\base)]^{q}
  \right\} ,
\end{equation}
with $q\le3$ the number of admissible rotations, which depends on the model: $q=3$ for beams and
rigid bodies, and $q=2$ for Mindlin shells, which exclude the drilling rotation. The Timoshenko
beam has $\base=[0,L]$ and $\fiber$ the cross-section; the Mindlin shell has $\base$ the
mid-surface and $\fiber=[-t/2,t/2]$. As the continuum, structural models admit a variational
statement: their equilibrium displacements minimize a potential energy $V_{ST}:Y\to\mathbb{R}$,
which is quadratic in the linear theory and can be obtained from that of the continuum with the
simplifications of each model.

The bundle structure allows us to express fields on the structure either as functions on
$\solid$ or on $\base\times\fiber$. Crucially for the coupling, fields on the structure can then
be compared with the \emph{structural inner product}
\begin{equation}
  \label{eq-struct-inner}
  \structinner{U}{V}
  \defined
  \int_{\base}\int_{\fiber}
  \left( U\cdot V + \ell^2\, DU\cdot DV \right)
  \dF\, \dC\ ,
\end{equation}
where $U,V$ are defined on $\base\times\fiber$ and the gradient is taken with respect to the base
and fiber coordinates,
\begin{equation}
  \label{eq-general-grad}
  D\gen{\Sigma}{\Theta} =
  \pd{\gen{\Sigma}{\Theta}}{\sigma^\alpha}\otimes E^{\alpha} +
  \pd{\gen{\Sigma}{\Theta}}{\xi^i}\otimes E^i\ .
\end{equation}
In general, $\structinner{U}{V}\neq\langle U\circ\Pi,V\circ\Pi\rangle_{\solid}$, since the
product~\eqref{eq-struct-inner} does not contain the Jacobian~\eqref{eq-jacobian} of the
embedding. This is a common approximation in structural theories, one that simplifies their
equations. Integrating over the fiber, the structural inner product splits into translational
and rotational parts:
\begin{equation}
  \label{eq-general-inner}
  \begin{split}
    \structinner{\gen{\Sigma}{\Theta}}{\gen{\Gamma}{B}}
    =& \int_{\base}
       |\fiber|
       \left(
       \Sigma\cdot \Gamma + \ell^2\, \pd{\Sigma}{\sigma^\alpha}\cdot \pd{\Gamma}{\sigma^\alpha}
       \right) \dC
    \\
    &+
      \int_{\base}
      \left(
      \theta\cdot i_{\fiber}\,\beta +
      \ell^2\, \pd{\theta}{\sigma^\alpha}\cdot i_{\fiber}\, \pd{\beta}{\sigma^\alpha}
      \right) \dC
    \\
    &+
      \int_{\base}
      |\fiber|\,
      \ell^2\;
      \theta\cdot
      \left(m\,I - \textstyle\sum_{i=1}^m E_i\otimes E_i\right)\beta
      \; \dC
      \ ,
  \end{split}
\end{equation}
with $B=\skw{\beta}$, $|\fiber|$ the measure of the fiber and
$i_{\fiber}=\int_{\fiber}(\|\Xi\|^2I-\Xi\otimes\Xi)\dF$ its inertia, where $E_i$, $i=1,\ldots,m$,
span the fiber. The last tensor equals
$I+E_3\otimes E_3$ for a beam with axis $E_3$, $I-E_3\otimes E_3$ for a shell with normal $E_3$,
and $2I$ for a rigid body.

\subsection{Coupling solids and structures}
\label{subs-linear-coupling}

The coupling of~\cite{portillo2026cmame} extends the Arlequin method~\cite{dhia2001iu,dhia2005iu,Guidault2007},
which glues two continua by imposing the compatibility of their displacements weakly, in the $H^1$
sense, on their overlap. For a solid and a structure sharing the region
\begin{equation}
  \label{eq-btilde}
  \emptyset\neq\tilde{\solid} \defined \Omega \cap \solid\ ,
  \qquad
  \tilde{\base}\defined\Pi_{\base}(\tilde\solid)\ ,
  \qquad
  \tilde{\fiber}\defined\Pi_{\fiber}(\tilde\solid)\ ,
\end{equation}
compatibility is imposed with the structural inner product, the natural one for the structure:
\begin{equation}
  \label{eq-saddle}
  \inf_{u\in X,\, \gen{\Sigma}{\Theta}\in Y}\
  \sup_{\gen{\gamma}{\mu}\in Z}
  \left[
    V_{LE}(u) +
    V_{ST}(\Sigma,\Theta) +
    \structinner{\gen{\gamma}{\mu}}{\gen{\Sigma}{\Theta}-u\circ \Emb}
  \right] ,
\end{equation}
where the inner product is restricted to $\tilde\base\times\tilde\fiber$; without loss of
generality we take $\tilde\base=\base$. The solid displacement is evaluated at the points of the
structure through the embedding, so no trace of $u$ on a lower-dimensional manifold is needed.
The essential choice is the space of multipliers, $Z\equiv Y$, i.e.,
$\gen{\gamma}{\mu}=\gamma+\mu\times\Xi$. By~\eqref{eq-general-inner}, $\gamma$ and $\mu$ are
energetically conjugate to $\Sigma$ and $\theta$: they are the forces and moments that the solid
exerts on the structure. Without the rotational multipliers $\mu$, motions in which the base is
fixed and the fibers rotate (e.g., pure torsion of a beam) would receive no work from the solid.

Problem~\eqref{eq-saddle} is a mixed problem whose well-posedness is proved
in~\cite{portillo2026cmame} using the theory of mixed
problems~\cite{roberts1989vm,brezzi1991tn,auricchio:2005tt}. The choice $Z\equiv Y$ is what
makes it stable: since every multiplier is also an admissible displacement of the structure,
the inf-sup condition follows directly from the properties of the structural inner product. A
short proof in the norms employed in this work is given in Corollary~\ref{cor-linear}
of~\ref{app-linear}.

In contrast with elliptic problems, discretizations of saddle point problems do not inherit
stability in general. Here, however, the stability of the continuum problem carries over to
conforming finite element spaces $X_h\times Y_h\subset X\times Y$~\cite{portillo2026cmame},
provided that the discrete multipliers are interpolated like the structure, $Z_h=Y_h$, so that no compatibility condition between
the solid and structure meshes is required. The ellipticity constant, however, depends on the
relative mesh sizes through the quadrature of the coupling terms (Remark~\ref{rem-quadrature}),
and it is recommended in~\cite{portillo2026cmame} that the structural mesh be
at least as fine as the solid one, which is cheap because the structure is a reduced model.

\subsection{The characteristic length of the coupling}
\label{subs-ell}

The length $\ell$ in~\eqref{eq-struct-inner} makes the inner product dimensionally consistent and
sets the relative weight of the values and of the gradients of the fields in the coupling. Its
choice~\eqref{eq-ell} follows from the fiber integral~\eqref{eq-general-inner}. Let
$\rho^2\defined|\fiber|^{-1}\int_{\fiber}\|\Xi\|^2\dF$ be the squared radius of gyration of the fiber,
so that $i_{\fiber}\sim\rho^2|\fiber|$. The structural norm of a displacement $\gen{\Sigma}{\Theta}$
then contains four kinds of terms:
\begin{equation}
  \label{eq-ell-scaling}
  |||\gen{\Sigma}{\Theta}|||^2 \sim |\fiber|\int_{\base}\Big(
  \underbrace{|\Sigma|^2+\rho^2|\theta|^2}_{\text{values}}
  +\ell^2\big(
  \underbrace{|\partial_\sigma\Sigma|^2+\rho^2|\partial_\sigma\theta|^2}_{\text{base gradients}}
  +\underbrace{|\theta|^2}_{\text{fiber gradient}}\big)\Big)\dC\ .
\end{equation}
The last term arises from the derivative of $\theta\times\Xi$ along the fiber, and it is the only one
that controls the rotations with the same weight $|\fiber|$ as the translations.

Consider first the balance between values and base gradients. For fields that vary over the
base, $|\partial_\sigma\Sigma|\sim|\Sigma|/\ell_{\base}$, and the two contributions are of the same
order only if $\ell\sim\ell_{\base}$. This is the same argument that sets $\ell$ in the inner
product~\eqref{eq-inner-linearized} of the continuum to the size of its domain. If $\ell$ is
proportional to a power of $\ell_{\fiber}$, as with the geometric mean, the gradients carry a
relative weight $(\ell/\ell_{\base})^2\to0$ for thin structures, and the coupling degenerates
toward an $L^2$ coupling on the base. This limit is not well posed for beams, since the
displacements of a three-dimensional continuum have no traces on curves, and for shells it
requires mortar-type compatibility conditions between the meshes. The gradient term is precisely
what makes the formulation independent of them.

Consider next the rotations. Through the values of the displacement they are controlled only at
order $\rho^2|\fiber|$, which for a shell is $t^3/12$, while the fiber-gradient term controls them
at order $\ell^2|\fiber|$. With $\ell=\ell_{\base}$ the latter dominates, and translations and
rotations are controlled with the same power of the fiber size. The rotational multipliers $\mu$
are then as well controlled as the forces $\gamma$, for every thickness. With the geometric mean,
in contrast, the fiber-gradient term vanishes faster than $|\fiber|$ when $\ell_{\fiber}\to0$, and
the conditioning of the coupling degrades like $(\ell_{\base}/\ell)^2$. Moreover,
with $\ell=\ell_{\base}$ the gradient part of~\eqref{eq-ell-scaling} has the structure of the energy
of a Timoshenko beam or a Mindlin shell. It contains the base derivatives of the translations,
weighted with $|\fiber|$ (stretching), those of the rotations, weighted with $\rho^2|\fiber|\sim
i_{\fiber}$ (bending), and the rotations themselves, weighted with $|\fiber|$, which in those models
enter through the shear strains. Its value part plays the role of the lower-order term of an
$H^1$ norm on the base, as in the continuum. \ref{app-proof} shows that, with these weights,
the stability constants of the coupling do not depend on $\ell$, and they scale with $|\fiber|$,
so that their ratio does not depend on the size of the fiber.

Two consequences of this choice should be noted. First, at the continuous level, $\ell$ enters the
solution only through the projection of the part of the solid displacement that is not a rigid
motion of the fibers: rigid motions of the fibers are projected exactly for every $\ell$, and the
remaining part is small when the solid deforms nearly rigidly across the fibers, with an influence
that decreases as $\rho^2/\ell^2$ for $\ell\gg\rho$. Otherwise, $\ell$ only affects the constants of
the problem and, through them, the discrete solution and the conditioning, which scales as
$(\ell/h)^2$, with $h$ the size of the elements, as for any $H^1$ problem. In the beam and shell
examples of Sections~\ref{subs-ex-beam-bending}--\ref{subs-ex-multipliers}, the displacements change
by less than $0.1\%$ when $\ell$ is reduced from $\ell_{\base}$ to the size of the fiber, on meshes
that satisfy the conditions of Section~\ref{subs-discrete-analysis}. Second, the multipliers are the
Riesz representatives of the interaction forces in the inner product~\eqref{eq-struct-inner}, not
the forces themselves. They depend on $\ell$, and they become smoother and smaller as $\ell$ grows.
The physical interaction is the functional $\structinner{\gen{\gamma}{\mu}}{\cdot}$, whose value on
every variation of the structure is fixed by the equilibrium of the structure and is independent of
$\ell$; its values on the rigid motions are the resultant force and moment that the solid transmits
to the structure. For networks of structures, such as the airways of Section~\ref{subs-ex-lung}, the
length of each member is not a meaningful scale, and $\ell_{\base}$ is taken as the size of the
region spanned by the network.

\section{Nonlinear models for continuum bodies and structures}
\label{sec-nonlinear}
The framework presented so far accommodates couplings between solids and structural models
with linear kinematics. Its generalization to finite deformations demands a different
presentation because the configuration spaces of nonlinear structural models are nonlinear manifolds. We
review next the nonlinear models that will be employed, using the language of
Section~\ref{sec-model}.

\subsection{Nonlinear mechanics of continua}
\label{subs-nl-continuum}
We follow the standard presentation of nonlinear
elasticity~\cite{ball1977arma,ciarlet1988ux,holzapfel2000book,antman2005}. As in the linear case, a
deformable solid is identified with its reference configuration, a bounded open set
$\Omega\subset\mathbb{R}^3$ with smooth boundary and points denoted as $x$. Its motion is described
with a \emph{deformation}, an orientation-preserving injective map $\varphi:\Omega\to\mathbb{R}^3$,
whose gradient $F\defined D\varphi$ is the deformation gradient and satisfies $\det F>0$. The right
Cauchy--Green tensor $C\defined F^TF$ measures the change of metric and $C=I$ if and only if the
deformation is locally rigid.

Deformations must satisfy the Dirichlet boundary conditions on $\partial_D\Omega$ and have finite
energy. For hyperelastic materials, which we consider in this work, the latter requires
$\varphi\in[W^{1,p}(\Omega)]^3$ for some $p\ge2$ that depends on the growth of the stored energy
function~\cite{ball1977arma,ciarlet1988ux}. The set of admissible deformations is
\begin{equation}
  \label{eq-nl-config-solid}
  \mathcal{Q}_{\Omega} \defined
  \left\{
    \varphi\in[W^{1,p}(\Omega)]^3,\
    \det D\varphi>0,\
    \varphi|_{\partial_D\Omega}=\bar\varphi
  \right\} ,
\end{equation}
with $\bar\varphi$ the prescribed boundary deformation. This set is not a linear space, but its
variations, as well as the incremental displacements, belong to the linear space $X$ of
Section~\ref{sec-model}, and the inner product~\eqref{eq-inner-linearized} still applies to them.

As in the linear case, the equilibrium problem has a variational statement. A hyperelastic
material is characterized by a stored energy
function $W(F)$ that, by frame indifference, depends on the deformation only through $C$, i.e.,
$W(F)=\hat W(C)$. For example, the compressible neo-Hookean material has
$\hat W(C)=\frac{\mu_s}{2}(\mathrm{tr}\,C-3-2\log J)+\frac{\lambda_s}{2}(\log J)^2$, with
$J=\det F$ and Lam\'e constants $\lambda_s,\mu_s$. Given dead body forces $\bar b$ and surface
tractions $\bar t$ on $\partial_N\Omega$, the potential energy of the solid is
\begin{equation}
  \label{eq-nle-potential}
  V_{NLE}(\varphi) = \int_{\Omega} W(D\varphi)\; \dV
  - \int_{\Omega} \bar b \cdot \varphi\; \dV
  - \int_{\partial_N \Omega} \bar t \cdot \varphi\; \mathrm{d}A\ ,
\end{equation}
and the equilibrium deformations are its local minimizers in $\mathcal{Q}_{\Omega}$. If $W$ is
polyconvex and coercive, a global minimizer exists~\cite{ball1977arma}. Stationary points
satisfy the weak form of the equilibrium equations
\begin{equation}
  \label{eq-nle-weak}
  DV_{NLE}(\varphi)[v] =
  \int_{\Omega} P\cdot Dv\; \dV
  - \int_{\Omega} \bar b \cdot v\; \dV
  - \int_{\partial_N \Omega} \bar t \cdot v\; \mathrm{d}A = 0\ ,
\end{equation}
for all $v\in X$, where $P\defined\partial W/\partial F$ is the first Piola--Kirchhoff stress. The second variation,
which provides the tangent stiffness in Newton's method, is
$D^2V_{NLE}(\varphi)[u,v]=\int_{\Omega} Du\cdot\mathbb{A}\,Dv\,\dV$, with
$\mathbb{A}\defined\partial^2W/\partial F^2$ the first elasticity tensor. In the reference
configuration, $\mathbb{A}$ reduces to the tensor of linearized elasticity and $D^2V_{NLE}$ to
the energy of Section~\ref{sec-model}.

\subsection{Abstract nonlinear structural models}
\label{subs-nl-abstract}

In the linear theory, the fibers of a structure translate with the
base and rotate infinitesimally. In the nonlinear theory, they still move rigidly, but their
rotations are finite. Hence, the structures of Section~\ref{subs-reduced} are described with two
mappings $r:\base\to\mathbb{R}^3$, the position of the base, and $\Lambda:\base\to\mathcal{M}$,
the orientation of the fibers, where $\mathcal{M}$ is a manifold that depends on the model. The
configuration of the structure is
\begin{equation}
  \label{eq-nl-psi}
  \Psi\gen{r}{\Lambda}(\sigma,\xi) \defined r(\sigma) + \Lambda(\sigma)*\Xi(\xi)\ ,
\end{equation}
which, as in the linear case, we refer to simply as $\gen{r}{\Lambda}$. The operation $*$ places
the reference fiber vector $\Xi$ in its current orientation. The reference configuration
$\gen{r_0}{\Lambda_0}$ coincides with the embedding, i.e., $\gen{r_0}{\Lambda_0}=\Emb$, and the
linear displacement~\eqref{eq-general-psi} is the linearization of
$\gen{r}{\Lambda}-\gen{r_0}{\Lambda_0}$ about it. The set of admissible configurations is
\begin{equation}
  \label{eq-nl-config-space}
  \mathcal{Q}_{\solid} \defined
  \left\{ \gen{r}{\Lambda},\ r\in[H^1(\base)]^3,\ \Lambda\in H^1(\base;\mathcal{M}) \right\}.
\end{equation}

The key observation for the coupling is that, although $\mathcal{Q}_{\solid}$ is not a linear
space, its tangent spaces have the same form as the linear
space~\eqref{eq-struct-space}. Indeed, for the structural models of interest, a variation of the
orientation rotates the current fiber vector, i.e., $\delta\Lambda*\Xi = \beta\times(\Lambda*\Xi)$
for some spatial vector field $\beta:\base\to\mathbb{R}^3$, so the variation of the configuration is
\begin{equation}
  \label{eq-nl-variation}
  \delta\Psi\gen{r}{\Lambda}(\sigma,\xi) = \Gamma(\sigma) + \beta(\sigma)\times
  \left(\Lambda(\sigma)*\Xi(\xi)\right)
  \eqdef \gen{\Gamma}{\beta}_{\Lambda}(\sigma,\xi)\ ,
\end{equation}
with $\Gamma=\delta r$. Hence, the tangent space at $\gen{r}{\Lambda}$ is
\begin{equation}
  \label{eq-nl-tangent}
  Y_{\Lambda} \defined
  \left\{
    \gen{\Gamma}{\beta}_{\Lambda},\
    \Gamma \in [H^1(\base)]^3,\
    \beta\in [H^1(\base)]^{q}
  \right\} ,
\end{equation}
which is identical to the linear space $Y$ of~\eqref{eq-struct-space} except that the reference
fiber vector $\Xi$ is replaced by the current one, $\Lambda*\Xi$. In the reference configuration,
$Y_{\Lambda_0}=Y$. A tangent vector is, therefore, an infinitesimal displacement of the structure
superposed onto its current configuration.

The strains of nonlinear structures, as well as the coupling terms of
Section~\ref{sec-nl-coupling}, are conveniently expressed with bases convected with the
structure. We collect the base and fiber coordinates in a set of curvilinear coordinates
$\{\vartheta^i\}_{i=1}^3=(\sigma,\xi)$, ordered as indicated below for each model, and define,
for a configuration $\gen{r}{\Lambda}$, the covariant basis on the base manifold
\begin{equation}
  \label{eq-convected}
  a_i \defined \left.\pd{\Psi\gen{r}{\Lambda}}{\vartheta^i}\right|_{\Xi=0}\ ,
  \qquad i=1,2,3\ ,
\end{equation}
i.e., the tangent vectors to the deformed base and the current fiber directions at the point
$\sigma$. These vectors are transported along the fiber, i.e., they are independent of $\xi$. The
contravariant basis $\{a^i\}_{i=1}^3$ is defined by $a_i\cdot a^j=\delta_i^j$, and for the
reference configuration we write $A_i$ and $A^i$. The deformation gradient of the structure is the
tangent map
\begin{equation}
  \label{eq-deformation-gradient}
  G \defined \pd{\Psi\gen{r}{\Lambda}}{\vartheta^i}\otimes A^i\ ,
\end{equation}
which, on the base manifold ($\Xi=0$), pushes forward the reference basis to the current one,
$a_i=GA_i$. Since the fibers of a structural model are small compared with the dimensions of
the base and with its radii of curvature, the dependence of the bases on the fiber coordinates is
neglected, as in the derivation of the structural models themselves.
Given a configuration $\gen{r}{\Lambda}$, with contravariant basis $\{a^i\}$, the gradient of a
vector field $U$ defined on $\base\times\fiber$ with respect to that configuration is
\begin{equation}
  \label{eq-Dk}
  D_{\Lambda} U \defined \pd{U}{\vartheta^i}\otimes a^i\ ,
\end{equation}
which coincides with~\eqref{eq-general-grad} in the reference configuration when the reference
basis is orthonormal.

Like solids, nonlinear structural models are hyperelastic: there exist
strain measures $\varepsilon(r,\Lambda)$, defined on $\base$, that compare the convected basis
$\{a_i\}$ and its derivatives with those of the reference configuration, and a stored energy
density $W_{\solid}(\varepsilon)$ per unit measure of the base. The strains are invariant under
superposed rigid motions and vanish in the reference configuration. The potential energy of the
structure is
\begin{equation}
  \label{eq-nlst-potential}
  V_{NLST}(r,\Lambda) = \int_{\base} W_{\solid}\big(\varepsilon(r,\Lambda)\big)\;\dC
  - V_{ext}(r,\Lambda)\ ,
\end{equation}
where $V_{ext}$ is the potential of the external loads, and the equilibrium configurations are
its local minimizers in $\mathcal{Q}_{\solid}$. Formally, $W_{\solid}$ results from integrating
the stored energy of the three-dimensional body over the fiber, under the kinematic
assumption~\eqref{eq-nl-psi} and, possibly, with corrections such as shear factors or the plane
stress condition. Since $\mathcal{Q}_{\solid}$ is a manifold, the stationarity conditions are
written on the tangent space: the equilibrium configurations satisfy
\begin{equation}
  \label{eq-nlst-weak}
  DV_{NLST}(r,\Lambda)[\Gamma,\beta]
  =
  \int_{\base} \pd{W_{\solid}}{\varepsilon}\cdot\delta\varepsilon\;\dC
  - DV_{ext}(r,\Lambda)[\Gamma,\beta] = 0\ ,
\end{equation}
for all $\gen{\Gamma}{\beta}_{\Lambda}\in Y_{\Lambda}$, where $\delta\varepsilon$ is the variation of the strains in the direction
$\gen{\Gamma}{\beta}_{\Lambda}$ and $\partial W_{\solid}/\partial\varepsilon$ are the stress
resultants. Linearizing~\eqref{eq-nlst-potential} about the reference configuration yields the
quadratic potential $V_{ST}$ of the linear models of Section~\ref{subs-reduced}. We particularize
next these definitions for beams and shells.

\subsubsection{The geometrically exact beam}
\label{subs-nl-beam}

The nonlinear beam has base $\base=[0,L]$, and fiber $\fiber=A\subset\mathbb{R}^2$,
the cross-section, which is assumed constant. The orientation manifold is $\mathcal{M}=SO(3)$,
the Lie group of proper orthogonal tensors, and the configuration is
\begin{equation}
  \label{eq-beam-psi}
  \gen{r}{\Lambda}(\sigma,\xi) = r(\sigma) + \Lambda(\sigma)\,\Xi(\xi)\ ,
  \qquad
  \Xi(\xi)=\xi^\alpha E_\alpha\ .
\end{equation}
The curve $r:[0,L]\to\mathbb{R}^3$ gives the position of the centroids, $\sigma$ is the
arc-length of the reference curve $r_0$, and $\Lambda(\sigma)$ rotates the principal directions
$E_1,E_2$ of the cross-section and the normal $E_3$ to the current directors $d_i\defined\Lambda
E_i$. Admissible variations of the rotation are $\delta\Lambda=\skw{\beta}\Lambda$, so
$\delta(\Lambda\Xi)=\beta\times\Lambda\Xi$ and~\eqref{eq-nl-variation} holds with $q=3$.

With the ordering $(\vartheta^1,\vartheta^2,\vartheta^3)=(\xi^1,\xi^2,\sigma)$, the convected
basis~\eqref{eq-convected} and the deformation gradient~\eqref{eq-deformation-gradient} are
\begin{equation}
  \label{eq-beam-convected}
  a_\alpha = d_\alpha = \Lambda E_\alpha\ ,
  \qquad
  a_3 = r'\ ,
  \qquad
  G = \left( r' + \Lambda'\,\Xi \right)\otimes A^3 + \Lambda E_\alpha\otimes A^\alpha\ ,
\end{equation}
where $(\cdot)'$ denotes the derivative with respect to $\sigma$. The vector $a_3$ is not, in
general, orthogonal to the cross-section: the angles between $a_3$ and $a_\alpha$ measure the
shear deformation and its length the axial stretch.

The deformation of the beam is measured with the material strain and curvature
vectors~\cite{simo1985cmame}
\begin{equation}
  \label{eq-beam-strains}
  \Gamma_B \defined \Lambda^T r' - \Lambda_0^Tr_0'\ ,
  \qquad
  \skw{K_B} \defined \Lambda^T\Lambda' - \Lambda_0^T\Lambda_0'\ ,
\end{equation}
have components $\Gamma_B\cdot E_i=d_i\cdot a_3-d_{0i}\cdot A_3$, i.e., shear and axial strains
measured with the convected basis, and $K_B$ collects the torsion and bending curvatures. Both
are invariant under superposed rigid motions. For a linear elastic material, the stored energy is
\begin{equation}
  \label{eq-beam-energy}
  V_{NLST}(r,\Lambda) = \int_0^L \frac12\left(
    \Gamma_B\cdot\mathbb{C}_{\Gamma}\Gamma_B + K_B\cdot\mathbb{C}_K K_B
  \right)\mathrm{d}\sigma - V_{ext}(r,\Lambda)\ ,
\end{equation}
with $\mathbb{C}_{\Gamma}=\mathrm{diag}(k_sG_s|A|,k_sG_s|A|,E_s|A|)$ and
$\mathbb{C}_K=\mathrm{diag}(E_sI_1,E_sI_2,G_sJ)$, where $E_s,G_s$ are the Young and shear moduli,
$k_s$ the shear correction factor, $I_\alpha$ the principal moments of inertia of the cross
section, and $J$ its torsional constant. The material resultant forces and moments are
$N=\mathbb{C}_{\Gamma}\Gamma_B$ and $M=\mathbb{C}_KK_B$, and their spatial counterparts are
$n=\Lambda N$ and $m=\Lambda M$.

Finally, since $\delta\Gamma_B=\Lambda^T(\Gamma'-\beta\times r')$ and
$\delta K_B=\Lambda^T\beta'$, the stationarity condition~\eqref{eq-nlst-weak} is
\begin{equation}
  \label{eq-beam-weak}
  \int_0^L \left[ n\cdot\left(\Gamma'-\beta\times r'\right) + m\cdot\beta' \right]\mathrm{d}\sigma
  = DV_{ext}(r,\Lambda)[\Gamma,\beta]\ ,
\end{equation}
for all $\gen{\Gamma}{\beta}_{\Lambda}\in Y_{\Lambda}$, which is the weak form of the balance of forces and moments of the beam. For dead distributed
forces $\bar n$ the external potential is $\int_0^L\bar n\cdot r\,\mathrm{d}\sigma$; distributed
moments are, in general, not conservative on $SO(3)$, and are not considered in this work. In the
embedded problem, the beam is loaded mainly through the multipliers.

\subsubsection{The shell}
\label{subs-nl-shell}

The nonlinear shell has base manifold $\base=A\subset\mathbb{R}^2$, an open,
connected, and bounded set of coordinates $\sigma=(\sigma^1,\sigma^2)$, and fiber
$\fiber=[-t/2,t/2]$. The orientation manifold is $\mathcal{M}=S^2$, the unit sphere in $\mathbb{R}^3$, and the
orientation map is denoted $d:\base\to S^2$, the director. The configuration is
\begin{equation}
  \label{eq-shell-psi}
  \gen{r}{d}(\sigma,\xi) = r(\sigma) + \xi\, d(\sigma)\ ,
\end{equation}
i.e., $\Lambda*\Xi=\xi\,d$. The function $r$ gives the deformed mid-surface and $d$ the
orientation of the fiber, with $d_0$ the unit normal to the reference mid-surface. Admissible variations of
the director are $\delta d=\beta\times d$ with $\beta\cdot d=0$ (no drilling rotation),
so~\eqref{eq-nl-variation} holds with $q=2$.

With the ordering $(\vartheta^1,\vartheta^2,\vartheta^3)=(\sigma^1,\sigma^2,\xi)$, the convected
basis~\eqref{eq-convected}
and the deformation gradient~\eqref{eq-deformation-gradient} are
\begin{equation}
  \label{eq-shell-convected}
  a_\alpha = \pd{r}{\sigma^\alpha}\ ,
  \qquad
  a_3 = d\ ,
  \qquad
  G = \left( \pd{r}{\sigma^\alpha} + \xi\pd{d}{\sigma^\alpha} \right)\otimes A^\alpha + d\otimes A^3\ .
\end{equation}
The vectors $a_\alpha$ are tangent to the deformed mid-surface, and the director $a_3$ is not, in
general, normal to it, the difference measuring the transverse shear.

The deformation of the shell is measured with its membrane, transverse shear, and bending
strains~\cite{simo1989cmame}
\begin{equation}
  \label{eq-shell-strains}
  \begin{split}
  &\varepsilon_{\alpha\beta} \defined \frac12\left(a_\alpha\cdot a_\beta - A_\alpha\cdot A_\beta\right),
  \qquad
  \gamma_\alpha \defined a_\alpha\cdot d - A_\alpha\cdot d_0\ ,
  \\
  &\kappa_{\alpha\beta} \defined
  \frac12\left( a_\alpha\cdot\pd{d}{\sigma^\beta} + a_\beta\cdot\pd{d}{\sigma^\alpha}\right)
  - (\cdot)_0\ ,
  \end{split}
\end{equation}
where $(\cdot)_0$ denotes the same expression in the reference configuration. They are the
changes of the components of the convected metric $a_i\cdot a_j$ and of the derivatives of the
director, and are thus invariant under superposed rigid motions. For a linear elastic material
under the plane stress assumption, the energy is
\begin{equation}
  \label{eq-shell-energy}
  \begin{split}
  V_{NLST}(r,d) =
  &\int_A \frac12\left(
    t\, \varepsilon\cdot\mathbb{C}_S\,\varepsilon
    + \frac{t^3}{12}\, \kappa\cdot\mathbb{C}_S\,\kappa
    + k_s G_s t\, A^{\alpha\beta}\gamma_\alpha\gamma_\beta
  \right)\mathrm{d}A
  \\
  &- V_{ext}(r,d)\ ,
  \end{split}
\end{equation}
with $A^{\alpha\beta}=A^\alpha\cdot A^\beta$ and the plane stress elasticity tensor
\begin{equation}
  \label{eq-shell-elasticity}
  \mathbb{C}_S^{\alpha\beta\gamma\delta}=\frac{E_s}{2(1+\nu_s)}\left(A^{\alpha\gamma}A^{\beta\delta}
    +A^{\alpha\delta}A^{\beta\gamma}
    +\frac{2\nu_s}{1-\nu_s}A^{\alpha\beta}A^{\gamma\delta}\right) ,
\end{equation}
where $\nu_s$ is the Poisson ratio.
The resultant membrane forces, shear forces, and bending moments are
$n^{\alpha\beta}=t\,(\mathbb{C}_S\varepsilon)^{\alpha\beta}$, $Q^\alpha=k_sG_st\,A^{\alpha\beta}\gamma_\beta$,
and $m^{\alpha\beta}=\frac{t^3}{12}(\mathbb{C}_S\kappa)^{\alpha\beta}$.

To write the weak form of the equilibrium equations, we need the variations of the strains in
the direction $\gen{\Gamma}{\beta}_{d}$, which are
\begin{equation}
  \label{eq-shell-strain-variations}
  \begin{split}
  &\delta\varepsilon_{\alpha\beta}=\tfrac12\left(a_\alpha\cdot\Gamma_{,\beta}+a_\beta\cdot\Gamma_{,\alpha}\right),
  \qquad
  \delta\gamma_\alpha=\Gamma_{,\alpha}\cdot d+a_\alpha\cdot(\beta\times d)\ ,
  \\
  &\delta\kappa_{\alpha\beta}=\tfrac12\left(\Gamma_{,\alpha}\cdot d_{,\beta}+a_\alpha\cdot(\beta\times d)_{,\beta}
  +\Gamma_{,\beta}\cdot d_{,\alpha}+a_\beta\cdot(\beta\times d)_{,\alpha}\right),
  \end{split}
\end{equation}
where $(\cdot)_{,\alpha}$ denotes the derivative with respect to $\sigma^\alpha$. The stationarity
condition~\eqref{eq-nlst-weak} is then
\begin{equation}
  \label{eq-shell-weak}
  \int_A \left(
    n^{\alpha\beta}\,\delta\varepsilon_{\alpha\beta}
    + Q^\alpha\,\delta\gamma_\alpha
    + m^{\alpha\beta}\,\delta\kappa_{\alpha\beta}
  \right)\mathrm{d}A
  = DV_{ext}(r,d)[\Gamma,\beta]\ ,
\end{equation}
for all $\gen{\Gamma}{\beta}_{d}\in Y_{d}$. As for the beam, dead forces on the mid-surface are conservative, and the shell is loaded mainly
through the multipliers in the embedded problem.

\section{Coupling nonlinear models}
\label{sec-nl-coupling}

\subsection{The nonlinear embedded problem and its multipliers}
\label{subs-nl-problem}

Consider a solid with deformation $\varphi\in\mathcal{Q}_\Omega$ and a structure with
configuration $\gen{r}{\Lambda}\in\mathcal{Q}_{\solid}$ that share the region $\tilde\solid$
defined in~\eqref{eq-btilde}. In the reference configuration both bodies occupy $\tilde\solid$.
We define the \emph{gap} between their configurations as the vector field
\begin{equation}
  \label{eq-nl-gap}
  g(\varphi,r,\Lambda) \defined \gen{r}{\Lambda} - \varphi\circ\Emb
  \qquad \text{on}\ \tilde\base\times\fiber\ .
\end{equation}
Since the overlap $\tilde\solid$ has nonzero volume, $g$ is well-defined for all
$\varphi\in[H^1(\Omega)]^3$ without the need of traces on lower-dimensional manifolds.

In finite deformations, the natural way to compare two fields on the structure is the
structural inner product computed on its \emph{deformed} configuration. For a configuration
$\gen{r}{\Lambda}$ with convected basis $\{a_i\}$, see~\eqref{eq-convected}, we define
\begin{equation}
  \label{eq-struct-inner-current}
  \structinner{U}{V}_{\Lambda}
  \defined
  \int_{\tilde\base}\int_{\fiber}
  \left(
    U\cdot V
    +
    \ell^2\;
    D_{\Lambda}U\cdot D_{\Lambda}V
  \right)
  j_{\Lambda}\;
  \dF\, \dC\ ,
\end{equation}
where $D_{\Lambda}$ is the gradient~\eqref{eq-Dk} with respect to the deformed configuration
and
$j_{\Lambda}\defined(a_1\times a_2)\cdot a_3/((A_1\times A_2)\cdot A_3)$ is the ratio of
volumes of the convected bases on the base manifold. As in
Section~\ref{subs-nl-abstract}, the variation of $j_{\Lambda}$ along the fiber is neglected
because the fibers are small. In the reference configuration,
$j_{\Lambda_0}=1$ and~\eqref{eq-struct-inner-current} coincides with~\eqref{eq-struct-inner}.

The method does \emph{not} impose $g=0$. Such a condition would force the solid to deform, in the
overlap, as the structure does, i.e., with rigid fibers, and it is not the goal of the coupling.
Instead, as in the linear case, only the projection of the gap onto the space of multipliers
$Z$ is required to vanish:
\begin{equation}
  \label{eq-nl-constraint}
  \structinner{\gen{\eta}{\zeta}}{g(\varphi,r,\Lambda)}_{\Lambda} = 0
  \qquad\text{for all } \gen{\eta}{\zeta}\in Z\ .
\end{equation}
The structure thus follows the solid in a weak, energetic sense, the multipliers being the
forces and moments that the bodies exchange. Note that the constraint depends on the choice of
$Z$ and of the inner product, and that the latter depends on the unknown configuration. In the linear limit, $\varphi=\mathrm{id}+u$, $r=r_0+\Sigma$, and
$\Lambda\approx(I+\Theta)\Lambda_0$; with straight beams or flat shells ($\Lambda_0=I$), $g$
reduces to $\gen{\Sigma}{\Theta}-u\circ\Emb$ and~\eqref{eq-nl-constraint} to the constraint
of~\eqref{eq-saddle}.

Generalizing~\eqref{eq-saddle}, the embedded problem is
\begin{equation}
  \label{eq-saddle-nl}
  \inf_{\varphi\in \mathcal{Q}_\Omega,\, \gen{r}{\Lambda}\in \mathcal{Q}_{\solid}}\
  \sup_{\gen{\gamma}{\mu}\in Z}
  \left[
    V_{NLE}(\varphi) +
    V_{NLST}(r,\Lambda) +
    \structinner{\gen{\gamma}{\mu}}{g(\varphi,r,\Lambda)}_{\Lambda}
  \right] ,
\end{equation}
and the question is how to choose the space of multipliers $Z$. Problem~\eqref{eq-saddle-nl} is
nonlinear and, as such, an inf-sup condition is not meaningful for it. It is, however, for its
linearizations, which are mixed problems of the type of Section~\ref{subs-linear-coupling}. In them,
the constraint pairs the multipliers with the variations of the structure, which belong to the
tangent space $Y_{\Lambda}$ of~\eqref{eq-nl-tangent}, and, as in the linear case, stability is
obtained if the multipliers can be tested with these variations, i.e., if $Z$ is (close to)
$Y_\Lambda$. The tangent space depends on the unknown configuration, and the choice $Z=Y$ (the
linear space, built with the reference fiber vectors $\Xi$) is not adequate for large rotations: for
example, if the cross-sections of a beam rotate an angle $\pi/2$ about the axis $E_3$, the fiber
fields $\mu\times\Xi$ and $\beta\times\Lambda\Xi$ may become orthogonal and the inf-sup constant of
the linearized problem vanishes. Hence, the multipliers should be of the form
\begin{equation}
  \label{eq-nl-multiplier}
  \gen{\gamma}{\mu}_{\Lambda}(\sigma,\xi) = \gamma(\sigma) + \mu(\sigma)\times
  \left(\Lambda(\sigma)*\Xi(\xi)\right)\ ,
\end{equation}
with $\gamma$ a force per unit volume and $\mu$ a moment density, such that $\mu\times(\Lambda*\Xi)$ is
a force per unit volume, the latter satisfying the same
constraints as the rotation variations (for shells, $\mu\cdot d=0$). That is,
$\gamma\in T^*_{r}\mathbb{R}^3\cong\mathbb{R}^3$ and $\mu$ belongs to the cotangent space of
$\mathcal{M}$ at $\Lambda$: $T^*_\Lambda SO(3)\cong\mathbb{R}^3$ for beams and
$T^*_dS^2\cong\{\mu\in\mathbb{R}^3,\ \mu\cdot d=0\}$ for shells. Both the space of
multipliers and the inner product~\eqref{eq-struct-inner-current} thus depend on the unknown
configuration of the structure. We show next that this dependence can be treated exactly.

\subsection{Lagrangian and equilibrium equations}
\label{subs-nl-lagrangian}

Although the multipliers~\eqref{eq-nl-multiplier} depend on the configuration, they are
determined by the pair of fields $(\gamma,\mu)$, which belong to the fixed linear space
\begin{equation}
  \label{eq-M}
  M \defined
  \left\{
    (\gamma,\mu),\
    \gamma \in [H^1(\tilde\base)]^3,\
    \mu\in [H^1(\tilde\base)]^{q}
  \right\} ,
\end{equation}
where, for shells, $\mu=\mu^\alpha t_\alpha$ is expressed in an orthonormal basis
$\{t_1,t_2\}$ of the plane orthogonal to the director, which rotates with it, and $(\mu^1,\mu^2)$
are the unknowns. The variation of the multiplier field~\eqref{eq-nl-multiplier} with respect to
the orientation, at fixed $(\gamma,\mu)$, is then
\begin{equation}
  \label{eq-multiplier-variation}
  \delta_\beta\gen{\gamma}{\mu}_{\Lambda} =
  \begin{cases}
    \mu\times(\beta\times\Lambda\Xi) & \text{(beams)}\ ,\\
    \beta\times(\mu\times\xi\,d) & \text{(shells)}\ ,
  \end{cases}
\end{equation}
since, for shells, $\delta t_\alpha=\beta\times t_\alpha$. The configuration enters the coupling only through the fiber vectors
$\Lambda*\Xi$ in~\eqref{eq-nl-multiplier} and through the geometry of the inner
product~\eqref{eq-struct-inner-current}. Hence, the embedded problem at the load level $t$ is
the search for the stationary points of the Lagrangian
\begin{equation}
  \label{eq-lagrangian}
  L(\varphi, r, \Lambda, \gamma, \mu;t)
  \defined
  V_{NLE}(\varphi;t) + V_{NLST}(r,\Lambda;t)
  + C(\varphi,r,\Lambda,\gamma,\mu)\ ,
\end{equation}
in $\mathcal{Q}_\Omega\times\mathcal{Q}_{\solid}\times M$, where the dependence of the potential
energies on the loads has been made explicit and
\begin{equation}
  \label{eq-coupling-functional}
  C(\varphi,r,\Lambda,\gamma,\mu)
  \defined
  \structinner{\gen{\gamma}{\mu}_{\Lambda}}{g(\varphi,r,\Lambda)}_{\Lambda}
\end{equation}
is the coupling functional. The Lagrangian is a function of the current state only: the
solution at a given load level does not depend on the loading history, and the pseudo-time
partition $0=t_0<t_1<\ldots<t_N=T$ is employed only as a continuation strategy, the solution at
$t_k$ being the initial guess for Newton's method at $t_{k+1}$.

To write the stationarity conditions, we need the variation of the inner
product~\eqref{eq-struct-inner-current} with respect to the configuration of the structure, for
fixed fields $U,V$. Writing the integrand in terms of the convected basis, the variation in the
direction $\gen{\Gamma}{\beta}_{\Lambda}$ is
\begin{equation}
  \label{eq-inner-variation}
  \mathcal{I}_{\Lambda}(U,V)[\Gamma,\beta]
  \defined
  \int_{\tilde\base}\int_{\fiber}
  \left(
    U\cdot V\; \delta j_{\Lambda}
    +
    \ell^2\;
    \pd{U}{\vartheta^i}\cdot\pd{V}{\vartheta^l}\;
    \delta\!\left(j_{\Lambda}\,a^i\cdot a^l\right)
  \right)
  \dF\, \dC\ ,
\end{equation}
where $\delta a^i=-(a^i\cdot\delta a_l)\,a^l$, $\delta j_{\Lambda}=j_{\Lambda}\,a^i\cdot\delta a_i$,
and the variations of the covariant basis follow from~\eqref{eq-beam-convected}
and~\eqref{eq-shell-convected}: $\delta a_\alpha=\beta\times a_\alpha$, $\delta a_3=\Gamma'$ for
beams, and $\delta a_\alpha=\Gamma_{,\alpha}$, $\delta a_3=\beta\times d$ for shells. The
stationarity conditions of~\eqref{eq-lagrangian} are then
\begin{equation}
  \label{eq-nl-euler-lagrange}
  \begin{split}
    DV_{NLE}(\varphi)[v] - \structinner{\gen{\gamma}{\mu}_{\Lambda}}{v\circ\Emb}_{\Lambda} &= 0\ ,\\
    DV_{NLST}(r,\Lambda)[\Gamma,\beta]
    + \structinner{\gen{\gamma}{\mu}_{\Lambda}}{\gen{\Gamma}{\beta}_{\Lambda}}_{\Lambda}
    \qquad\qquad&\\
    + \structinner{\delta_\beta\gen{\gamma}{\mu}_{\Lambda}}{g}_{\Lambda}
    + \mathcal{I}_{\Lambda}(\gen{\gamma}{\mu}_{\Lambda},g)[\Gamma,\beta] &= 0\ ,\\
    \structinner{\gen{\eta}{\zeta}_{\Lambda}}{g(\varphi,r,\Lambda)}_{\Lambda} &= 0\ ,
  \end{split}
\end{equation}
for all $v\in X$, $\gen{\Gamma}{\beta}_\Lambda\in Y_\Lambda$, and $(\eta,\zeta)\in M$. Some
remarks:

\begin{enumerate}
\item The first two equations are the equilibrium of the solid and of the structure under the
  interaction forces and moments $\gen{\gamma}{\mu}_{\Lambda}$, and the third one is the
  constraint~\eqref{eq-nl-constraint}. The latter involves the \emph{total} gap and the current
  geometry, so it is satisfied exactly at every converged load level, irrespective of the size
  of the load steps.
\item The last two terms of the second equation are proportional to the gap. They arise from the
  dependence of the multiplier basis and of the inner product on the configuration of the
  structure and are absent in the linear theory. They vanish if the solid deforms locally as the
  structure does, i.e., with rigid fibers.
\item The coupling functional is objective (see~\cite{crisfield1999prsa} for the importance of
  this property in the discretization of geometrically exact beams): if a rigid rotation $Q$ is superposed to
  $\varphi,r,\gamma,\mu$ and $\Lambda$ (i.e., $\Lambda*\Xi\mapsto Q\,\Lambda*\Xi$), the gap, the
  multipliers (with $\gamma,\mu$ for beams and $\gamma$ for shells rotated as well), and the
  convected basis rotate with $Q$, whereas $j_{\Lambda}$ and the scalar
  products in~\eqref{eq-struct-inner-current} are unchanged. Together with the
  constraint~\eqref{eq-nl-euler-lagrange}$_3$, this implies that the interaction forces and
  moments that the solid and the structure exert on each other have zero resultant force and
  moment, i.e., the coupling satisfies the action--reaction principle. The invariance under
  translations is immediate, since neither $g$ nor the basis change.
\item In the reference configuration, $\Lambda=\Lambda_0$, $j_{\Lambda}=1$, and $D_{\Lambda}=D$,
  and the linearization of~\eqref{eq-nl-euler-lagrange} about it is the linear embedded problem
  of Section~\ref{subs-linear-coupling}.
\end{enumerate}

\subsection{Linearization and stability}
\label{subs-nl-stability}

Problem~\eqref{eq-nl-euler-lagrange} is nonlinear, and its linearization can be used to understand
better its structure and guide the numerical method presented in Section~\ref{sec-fem}. For that,
let us define $(\varphi^o,r^o,\Lambda^o,\gamma^o,\mu^o)$ be a configuration around which the
linearized equations are obtained and, similarly, let $g^0$ the corresponding gap. The unknowns of
the linearized equations are the increments $u=\Delta\varphi$, $\Sigma=\Delta r$, $\theta$ (with
$\Lambda=\exp(\skw{\theta})\Lambda^o$ for beams and $d=\exp(\skw{\theta})d^o$,
$\theta\cdot d^o=0$, for shells), and $(\Delta\gamma,\Delta\mu)$. These increments solve the linear mixed problem
\begin{equation}
  \label{eq-newton}
  \begin{split}
    a^o(u,\Sigma,\theta;v,\Gamma,\beta) + b^o(v,\Gamma,\beta;\Delta\gamma,\Delta\mu)
    &= -R^o(v,\Gamma,\beta)\ ,\\
    b^o(u,\Sigma,\theta;\eta,\zeta) &= -\structinner{\gen{\eta}{\zeta}_{\Lambda^o}}{g^o}_{\Lambda^o}\ ,
  \end{split}
\end{equation}
for all $v\in X$, $\gen{\Gamma}{\beta}_{\Lambda^o}\in Y_{\Lambda^o}$, and $(\eta,\zeta)\in M$,
where $R^o$ is the residual of~\eqref{eq-nl-euler-lagrange}$_{1,2}$. The form $b^o$ is the second
derivative of the Lagrangian with respect to the multipliers and the configuration,
\begin{equation}
  \label{eq-newton-forms}
  \begin{split}
  b^o(v,\Gamma,\beta;\eta,\zeta) \defined&\
  \underbrace{\structinner{\gen{\eta}{\zeta}_{\Lambda^o}}{\gen{\Gamma}{\beta}_{\Lambda^o}-v\circ\Emb}_{\Lambda^o}}_{b^o_0}
  \\
  &+ \structinner{\delta_\beta\gen{\eta}{\zeta}_{\Lambda^o}}{g^o}_{\Lambda^o}
  + \mathcal{I}_{\Lambda^o}(\gen{\eta}{\zeta}_{\Lambda^o},g^o)[\Gamma,\beta]\ ,
  \end{split}
\end{equation}
and it appears in both equations, so the coupling blocks of the system are transposes of each
other. The form $a^o$ is the second
derivative of the Lagrangian with respect to the configurations of both bodies, at fixed
multipliers. It contains the bilinear forms $D^2V_{NLE}(\varphi^o)$ and
$D^2V_{NLST}(r^o,\Lambda^o)$, and geometric terms, proportional to $(\gamma^o,\mu^o)$, that arise
from the dependence of the multiplier basis and of the inner product on the configuration of the
structure. For instance, the second variation of the fiber vectors in the gap gives, for beams,
the term
$\frac12\structinner{\gen{\gamma^o}{\mu^o}_{\Lambda^o}}{\beta\times(\theta\times\Lambda^o*\Xi) +
\theta\times(\beta\times\Lambda^o*\Xi)}_{\Lambda^o}$.

The nonlinear problem~\eqref{eq-nl-euler-lagrange} does not admit an inf-sup analysis, but its
linearization~\eqref{eq-newton} does. Its leading part $b^o_0$ is exactly the coupling form of the
linear embedded problem of Section~\ref{subs-linear-coupling}, with the configuration of the
iterate playing the role of the reference one: the multipliers are built with the fiber vectors
$\Lambda^o*\Xi$, as the linear ones with $\Xi$, and they are tested with variations of the
structure in the same space $Y_{\Lambda^o}$. The remaining terms of $b^o$ are proportional to the
gap. We use the structural norm $|||\cdot|||_{\Lambda^o}\defined\structinner{\cdot}{\cdot}_{\Lambda^o}^{1/2}$,
the norm on the structure and the multipliers with the weights of~\eqref{eq-ell-scaling},
\begin{equation}
  \label{eq-Y-norm}
  \|(\eta,\zeta)\|_Y^2\defined\int_{\base}\left(|\eta|^2+\ell^2|\partial_\sigma\eta|^2
  +\ell^2|\zeta|^2+\ell^2\rho^2|\partial_\sigma\zeta|^2\right)\dC\ ,
\end{equation}
and, for the gap, the scaled norm
$\|g\|_{\ell}\defined\ell^{-1}\|g\|_{L^\infty}+\|Dg\|_{L^\infty}$, where $D$ is the gradient with
respect to the base and fiber coordinates on $\tilde\base\times\fiber$. We have:

\begin{proposition}
  \label{prop-nl-stability}
  For every $\sigma\in\tilde\base$, let $R_{\Lambda}(\sigma)\subseteq\mathbb{R}^3$ be the subspace of
  admissible rotations of the structure, where the variations $\beta$ and the moments $\mu$ take
  their values, and let $P_{\Lambda}(\sigma)$ be the orthogonal projection onto it. Assume, as for
  all the models of Section~\ref{subs-nl-abstract}, that the fiber vectors $\Lambda*\Xi$ are linear
  in $\Xi$ and have the length of $\Xi$, that the gap $g^o$ belongs to
  $[W^{1,\infty}(\tilde\base\times\fiber)]^3$, as it does for finite element deformations, and that the iterate $\gen{r^o}{\Lambda^o}$ satisfies the
  following conditions on $\tilde\base$:
  \begin{enumerate}
  \item[(i)] its convected basis~\eqref{eq-convected} is uniformly non-degenerate, i.e.,
    $0<j_{min}\le j_{\Lambda^o}\le j_{max}$ and the eigenvalues of the metric $a_i\cdot a_l$ lie in
    an interval $[\lambda_{min},\lambda_{max}]$ with $\lambda_{min}>0$;
  \item[(ii)] its curvature is bounded, i.e., there is $\kappa\ge0$ such that
    $|\partial_\sigma(\Lambda^o*\Xi)|\le\kappa\,|\Xi|$ and $|(\partial_\sigma P_{\Lambda^o})a|\le\kappa|a|$
    for all $a\in R_{\Lambda^o}$, with $\kappa\rho\le1/\sqrt3$, where $\rho$ is the radius of
    gyration of the fiber of Section~\ref{subs-ell} and $\partial_\sigma$ is the gradient with
    respect to the base coordinates, i.e.,
    $|\partial_\sigma f|^2\defined\sum_{\alpha=1}^n|\partial f/\partial\sigma^\alpha|^2$;
  \item[(iii)] its fiber is non-degenerate on the admissible rotations, i.e., there is $i_{min}>0$
    such that, for all $a\in\mathbb{R}^3$,
    \begin{equation*}
      \int_{\fiber}|a\times(\Lambda^o*\Xi)|^2\,\dF\ \ge\ i_{min}\,|P_{\Lambda^o}a|^2
      \qquad\text{and}\qquad
      \sum_{i=1}^m|a\times(\Lambda^o*E_i)|^2\ \ge\ |P_{\Lambda^o}a|^2\ .
    \end{equation*}
  \end{enumerate}
  Then, if $\ell\ge\rho$, there exist constants $c,C>0$, proportional to $|\fiber|$ and otherwise
  dependent only on $j_{min}$, $j_{max}$, $\lambda_{min}$, $\lambda_{max}$, $\kappa\rho$, $m$, and
  $i_{min}/(\rho^2|\fiber|)$, such that
  \begin{equation}
    \label{eq-nl-infsup}
    \sup_{(v,\Gamma,\beta)\neq0}
    \frac{b^o(v,\Gamma,\beta;\eta,\zeta)}{\left(\|v\|_X^2+\|(\Gamma,\beta)\|_Y^2\right)^{1/2}}
    \ \ge\
    \left(c-C\,\|g^o\|_{\ell}\right)\|(\eta,\zeta)\|_Y
    \qquad\text{for all } (\eta,\zeta)\in M\ .
  \end{equation}
  Hence, the inf-sup condition holds if the gap is small enough. If, additionally, $a^o$ is
  continuous on $X\times Y_{\Lambda^o}$ and elliptic in $\ker b^o$, problem~\eqref{eq-newton} is
  well-posed.
\end{proposition}

The proof is given in \ref{app-proof}. The hypotheses do not refer to a particular structural
model. Condition (i) excludes the degeneration of the structure, and condition (ii) is the usual
assumption of structural theories, namely, that the fibers are small compared with the radii of
curvature of the structure, now in the deformed configuration. Condition (iii) requires that the admissible rotations form a
smoothly varying subspace on which the fiber has positive inertia, so that every admissible
rotation moves the fiber. The beams and the shells of Sections~\ref{subs-nl-beam}
and~\ref{subs-nl-shell} satisfy it, as well as the other structural assumptions of the
proposition, as shown in Propositions~\ref{prop-app-beam} and~\ref{prop-app-shell} of
\ref{app-proof}.

In contrast with the linear theory, the stability condition of
Proposition~\ref{prop-nl-stability} involves the size of the gap. The gap measures how much
the deformation of the solid in the overlap departs from the rigid motion of the fibers, and it
is small when the fibers are thin compared with the length over which the deformation gradient
of the solid varies, which is the regime in which structural models are employed. The constants
$c$ and $C$ are both proportional to $|\fiber|$ and do not depend on $\ell$, a consequence of the
weights~\eqref{eq-ell-scaling}, so the admissible gap does not degrade for thin structures. The
length $\ell$ enters the condition only through $\|g\|_\ell$, which compares the values of the gap
with $\ell$. With $\ell=\ell_{\base}$, the condition is essentially one on the gradient of the gap.
If $\ell$ is proportional to a power of the size of the fiber, the values of the gap must also be
small compared with that length, which vanishes for thin structures. No condition on the size of the load steps is
needed.

The ellipticity of $a^o$ in $\ker b^o$ is not guaranteed in general: it holds in the vicinity of
stable equilibrium configurations, where the second variation of the total energy is positive
definite, and it fails, as for any nonlinear problem, at limit and bifurcation points.

\section{Finite element discretization}
\label{sec-fem}

\subsection{Discrete problem}
\label{subs-discrete}

The finite element discretization of~\eqref{eq-nl-euler-lagrange} follows the one of the linear
problem~\cite{portillo2026cmame}: two independent, possibly incompatible, interpolation spaces are
defined, one for the deformation of the solid and a second one for the configuration of the
structure and the multipliers.

Let $\Omega_h$ and $\base_h$ be triangulations of the solid and of the base manifold of the
structure, respectively. A node set $\mathcal{N}_{\Omega}$ is selected on the solid, with shape
functions $N_a:\Omega_h\to[0,1]$, $a\in\mathcal{N}_\Omega$, and a node set $\mathcal{N}_{\base}$ on
the structure, with shape functions $M_b:\base_h\to[0,1]$, $b\in\mathcal{N}_{\base}$. Let
$\tilde\base_h\subset\base_h$ be the part of the structure inside the solid and
$\tilde{\mathcal{N}}_{\base}\defined\mathcal{N}_{\base}\cap\tilde\base_h$; the shape functions of
the multipliers are the same as those of the structure restricted to this set, i.e.,
$M_c:\tilde\base_h\to[0,1]$, $c\in\tilde{\mathcal{N}}_{\base}$. The discrete solution at $t_{k+1}$
consists of the fields
\begin{subequations}
  \label{eq-disc-var}
  \begin{align}
    \varphi_h(x) &= \sum_{a\in\mathcal{N}_\Omega} N_{a}(x)\, \varphi_{a}\ ,
    \label{eq-disc-var1}
    \\
    r_h(\sigma) &= \sum_{b\in\mathcal{N}_{\base}} M_{b}(\sigma)\, r_{b}\ ,
    \label{eq-disc-var2}
    \\
    \gamma_h(\sigma) &= \sum_{c\in\tilde{\mathcal{N}}_{\base}} M_{c}(\sigma)\, \gamma_{c}\ ,
    \label{eq-disc-var4}
    \\
    \mu_h(\sigma) &= \sum_{c\in\tilde{\mathcal{N}}_{\base}} M_{c}(\sigma)\, \mu_{c}\ ,
    \label{eq-disc-var5}
  \end{align}
\end{subequations}
and the nodal orientations $\Lambda_b\in SO(3)$ (beams) or $d_b\in S^2$ (shells). The
orientations are updated multiplicatively, $\Lambda_b\leftarrow\exp(\skw{\theta}_b)\Lambda_b$ and
$d_b\leftarrow\exp(\skw{\theta}_b)d_b$, and interpolated within the elements following standard
procedures for geometrically exact beams~\cite{simo1986cmame,romero2004cm} and shells~\cite{simo1989cmame}.
Variations and increments of the rotations are interpolated as
$\theta_h=\sum_bM_b\,\theta_b$. For shells, the rotation increments and the moment multipliers are expressed, at each node,
in the basis $\{t_{1,b},t_{2,b}\}$ orthogonal to $d_b$, so that $\theta_b\cdot d_b=0$ and
$\mu_c\cdot d_c=0$ hold at the nodes, accepting that the interpolation does not preserve them
exactly. The discrete problem consists in finding the stationary points of
$L(\cdot;t_{k+1})$ restricted to these fields, i.e., with multipliers of the form
\begin{equation}
  \label{eq-Zkh}
  \gen{\gamma_h}{\mu_h}_{\Lambda_h}(\sigma,\xi) =
    \gamma_h(\sigma)+\mu_h(\sigma)\times\left(\Lambda_{h}(\sigma)*\Xi(\xi)\right) ,
\end{equation}
built with the current discrete orientation $\Lambda_h$.

The analysis assumes Dirichlet boundary conditions on the solid. When the structure is also
constrained, for instance when a structure and the solid that contains it are clamped on the same
face, the multipliers of the constrained degrees of freedom of the structure are removed, i.e., the
nodal values $\gamma_c$ and $\mu_c$ conjugate to the prescribed components of the displacement and
of the rotation of the node $c$ are set to zero. Otherwise they would duplicate the reactions,
since the coupling would then impose the same constraint a second time, and they would not be unique.
With this choice, the discrete multipliers belong to the space of variations of the structure,
which vanish on its Dirichlet boundary, the inf-sup argument of Proposition~\ref{prop-nl-stability}
applies with test functions in that space, and the ellipticity of $a^j$ holds on the whole space,
since both bodies are constrained.

\subsection{Numerical evaluation of the integrals}
\label{subs-integrals}

The terms that arise from the energies of the solid and the structure are integrated with
standard quadratures on their respective domains. The coupling terms are integrals over the
\emph{current} configuration of the structure, see~\eqref{eq-struct-inner-current}. Consider an
integrable function $f$ defined on the deformed structure $\Psi\gen{r}{\Lambda}(\solid)$.
Consistently with the structural inner product, its integral is approximated as
\begin{equation}
  \label{eq-integral-structure}
  \int_{\Psi\gen{r}{\Lambda}(\solid)} f\; \mathrm{d}v
  \approx
  \int_{\base}\int_{\fiber} (f\circ \Psi\gen{r}{\Lambda})(\sigma,\xi)\;
  j_{\Lambda}(\sigma)\; \dF\, \dC\ ,
\end{equation}
where the variation of the Jacobian along the fiber has been ignored and $j_{\Lambda}$ accounts
for the change of volume of the structure with respect to the reference configuration. At the
beginning of the computation, and only then, $Q$ quadrature points and weights
$(\sigma_q,W_q)\in\base\times\mathbb{R}$ are selected on the base; for each of them, a quadrature
on the fiber with points $\xi_{q,p}$ and weights $w_p$, $p=1,\ldots,P$, is defined. For shells,
the fiber is first divided into the pieces that lie inside single elements of the solid, and a
Gauss rule is used on each piece, so that $P$ depends on $q$, as in the segment-based integration
of partially embedded structures~\cite{rossi2026partial}. The fields of the solid are smooth
only inside each element: a single rule across the thickness, with points on both sides of a face
of the solid elements, does not integrate the coupling terms exactly, and its error grows as the
solid is refined with respect to the thickness of the shell. These points
are fixed in the parametric domain $\base\times\fiber$ and are transported with the structure,
so the integral~\eqref{eq-integral-structure} is evaluated as
\begin{equation}
  \label{eq-integral-discrete}
  \int_{\Psi\gen{r}{\Lambda}(\solid)} f\; \mathrm{d}v
  \approx \sum_{q=1}^{Q} \sum_{p=1}^{P} (f\circ\Psi\gen{r}{\Lambda})(\sigma_q,\xi_{q,p})\;
  j_{\Lambda}(\sigma_q)\, W_{q}\, w_{p}\ .
\end{equation}
In particular, the coupling terms~\eqref{eq-struct-inner-current} become
\begin{equation}
  \label{eq-integral-coupling}
  \structinner{U}{V}_{\Lambda}
  \approx \sum_{q=1}^{Q} \sum_{p=1}^{P}
  \left( U\cdot V + \ell^2\, D_{\Lambda}U\cdot D_{\Lambda}V \right)(\sigma_q,\xi_{q,p})\;
  j_{\Lambda}(\sigma_q)\, W_{q}\, w_{p}\ ,
\end{equation}
where the gradients are computed with the current contravariant basis $a^i(\sigma_q)$. For the
solid term of the gap, the chain rule gives
$\partial(\varphi\circ\Emb)/\partial\vartheta^i=F\,A_i$ on the base manifold, so that
$D_{\Lambda}(\varphi\circ\Emb)=F A_i\otimes a^i$, with $F$ the deformation gradient of the solid
evaluated at the quadrature point. Hence, the current configuration enters the quadrature
through three quantities evaluated at the base quadrature points and updated in every Newton
iteration: the fiber vectors $\Lambda_h*\Xi$, which define the multipliers and the configuration
of the structure, the contravariant basis $a^i$, and the volume ratio $j_{\Lambda}$. The
quadrature points on the base are the same ones employed to evaluate the energy of the
structure, and the mesh of the structure must be at least as fine as the mesh of the solid, and
the fiber quadrature dense enough, so that every solid element in the overlap region is sampled
by some quadrature point~\cite{portillo2026cmame}.

A distinctive feature of the nonlinear problem is worth noting: since the deformation of the solid
is described in its reference configuration, the term $\varphi\circ\Emb$ is evaluated at the
\emph{reference} points $\Emb(\sigma_q,\xi_{q,p})$, which are fixed, even though the integral is
computed on the deformed configuration. Hence, the search of the solid elements containing the
quadrature points and the evaluation of the solid shape functions and their reference gradients
at them are performed only once, at the beginning of the simulation, regardless of the magnitude
of the deformation.

\subsection{Analysis of the discrete problem}
\label{subs-discrete-analysis}

As for the continuum problem, the stability analysis of the discrete problem is restricted to its
linearizations, i.e., to the linear mixed problem solved in every Newton
iteration, restricted to the finite element spaces; the existence and uniqueness of solutions of
the discrete nonlinear problem are not addressed. For these linearized problems, the discrete
inf-sup condition follows as in the continuum case provided that $X_h\times Y_h$ is a closed
subspace of $X\times Y$ and the discrete multipliers are contained in the discrete tangent space
of the structure at the iterate. Since the multipliers and the increments of the configuration
of the structure are interpolated with the same shape functions and built with the same fiber
vectors $\Lambda_h*\Xi$, Proposition~\ref{prop-nl-stability} applies to every discrete Newton
iteration, with the same proof and with the gap, the basis, and the volume ratio evaluated with
the quadrature~\eqref{eq-integral-coupling}. For shells, this holds up to the drilling
components of the interpolated rotation increments and moment multipliers: these are orthogonal
to the director only at the nodes (Section~\ref{subs-discrete}), so between the nodes they have a
normal component of the order of the element size times the curvature of the director, which
vanishes with mesh refinement. This is the usual consistency error of shell elements with
interpolated directors~\cite{simo1989cmame}. Moreover, since the leading part of the coupling form
of each linearization is the linear one, the mesh-size recommendations
of~\cite{portillo2026cmame} also apply to it.

\paragraph{Consistency with the continuum}
The embedded problem is not a discretization of the three-dimensional problem in which the
structure is resolved, but a model of it, and its discretization converges to the solution of the
model. Two differences remain as $h\to0$. First, the structure only represents the deformations of
its fibers allowed by its kinematic hypothesis, for instance without the warping of the cross
sections of a beam. Second, the solid is not removed from the overlap, which is therefore stiffer
than the material of the structure by the modulus of the solid, a small relative amount when the
structure is much stiffer. The difference between the embedded and the resolved solutions
therefore decreases with the mesh size until it reaches this modeling error, and then stays
constant, as observed in~\cite{portillo2026cmame} for the linear problem and in
Sections~\ref{subs-ex-beam-bending}--\ref{subs-ex-shell-bending} for the nonlinear one.

\paragraph{Loss of stability of the discrete problem}
The discrete inf-sup condition holds for any pair of meshes, but the discrete problem may still
lose stability, in the sense that the constraint is not resolved by the discrete spaces and the
multipliers or the solid develop spurious oscillations. This happens in two situations, which bound
the size of the elements of the structure relative to those of the solid in the overlap. When the
elements of the structure are larger than those of the solid, the trace of the solid on the
structure, which has a kink at every element face, has gradients that the multipliers, interpolated
on the structure, cannot represent. Since the gradient terms of the constraint are weighted with
$\ell^2$, part of the gap escapes the constraint, the coercivity on the discrete kernel degrades,
and the multipliers oscillate along the whole structure (Figure~\ref{fig-mult-beamref}). The
values of the gap, moreover, are only controlled with a relative weight $(h/\ell)^2$. A larger
$\ell$ improves the inf-sup constant, but it ties more strongly the gradient of the solid to the
rigid-fiber kinematics of the structure, and when the elements of the solid are much larger than
the fibers this constraint acts over whole elements and may lock them. The first condition is
therefore that, in the overlap, the elements of the structure are not larger than those of the
solid, which is also required for every solid element in the overlap to be sampled by the
quadrature of Section~\ref{subs-integrals}~\cite{portillo2026cmame}. Conversely, when many fibers
lie in the same few elements of the solid, as where several branches of a network start close to
each other, the solid cannot follow all of them: the constraints outnumber the degrees of freedom
of the solid that they act on, the displacement of the solid there departs from that of the
structures, and a local, mesh-dependent distortion appears (Section~\ref{subs-ex-lung}). The
structure should therefore be finer than the solid, but its members should not be denser than the
solid elements can resolve.

\section{Numerical examples}
\label{sec-examples}
In this section, we present various tests to demonstrate the capabilities of the proposed framework
for structures embedded within solids undergoing finite deformations. Results are provided for both
beams and shells. The solids are discretized with tetrahedra or trilinear hexahedra and Saint
Venant--Kirchhoff or neo-Hookean stored energy functions, the beams with two-node geometrically
exact rods~\cite{simo1985cmame,romero2004cm}, and the shells with four-node geometrically exact
shells~\cite{simo1989cmame}. The coupling term~\eqref{eq-coupling-functional} is evaluated with the
quadrature~\eqref{eq-integral-coupling} on the current configuration of the structure, and the loads
are applied in equal pseudo-time steps. The discretizations of all the examples are summarized in
Table~\ref{tab-meshes}. In all of them, the Dirichlet boundary conditions are imposed on the solid,
as assumed in the analysis, except in the M\"obius band and the lung, where the structures are also
constrained and the multipliers of their constrained degrees of freedom are removed as explained in
Section~\ref{subs-discrete}. The characteristic length of the coupling is that of the base manifold,
$\ell=\ell_{\base}$, as discussed in Section~\ref{subs-ell}: the length of the beams, the square
root of the area of the mid-surface of the shells, and the size of the region spanned by the network
for the airway tree.

\begin{table}[htbp!]
  \centering
  \small
  \setlength{\tabcolsep}{5pt}
  \begin{tabular}{l c c c r c r}
    \hline
    \textbf{Example} & \textbf{Solid} & \textbf{Structure} & \textbf{Fiber} &
    \textbf{Total} & \textbf{Steps} & \textbf{Unknowns} \\
     & & & \textbf{points} & \textbf{fiber points} & & \\
    \hline
    Beam, bending   & $4\times4\times20$ H & $20$ R & $16$ & $320$ & $10$ & $1\,752$ \\
    Beam, torsion   & $4\times4\times20$ H & $20$ R & $16$ & $320$ & $10$ & $1\,752$ \\
    Shell, bending  & $20\times4\times4$ H & $20\times4$ Q & $3$ & $1\,920$ & $10$ & $2\,550$ \\
    M\"obius band   & $28\,800$ T & $20\times60$ Q & $3$ & $147\,517$ & $35$ & $31\,815$ \\
    Arterial walls  & $192\,000$ T & $80\times80$ Q & $3$ & $76\,800$ & $20$ & $413\,129$ \\
                    &            & $100\times100$ Q & $3$ & $120\,000$ & & \\
                    &            & $120\times120$ Q & $3$ & $172\,800$ & & \\
    Lung and tree   & $16\times12\times24$ H & $1\,262$ R & $4$ & $5\,048$ & $20$ & $31\,033$ \\
    Lung, tree,     & $16\times12\times24$ H & $1\,262$ R & $4$ & $5\,048$ & $20$ & $55\,053$ \\
    \quad and pleura &                       & $6\times(20\times20)$ Q & $3$ & $29\,565$ & & \\
    \hline
  \end{tabular}
  \caption{Discretization of the numerical examples: elements of the solid (H: trilinear
    hexahedra, T: linear tetrahedra) and of the structures (R: two-node rods, Q: four-node
    shells), fiber points per cross-section of the beams or across the thickness of the shells (on
    each piece of the fiber inside one element of the solid),
    total number of fiber points of each structure, load steps, and total number of unknowns. The three shells of
    the arterial wall are listed from the outermost to the innermost, and the pleura consists of the images of the
    six faces of a cube, each with $20\times20$ elements.}
  \label{tab-meshes}
\end{table}

\subsection{Beam subjected to bending}
\label{subs-ex-beam-bending}

This first example is a bending beam problem. This simple benchmark has been studied in the
literature~\cite{Steinbrecher2020} and with the linear embedded formulation
of~\cite{portillo2026cmame}, and it allows us to compare the solution with a finite element solid
solution and with the small strain theory.

The problem consists of a prismatic solid with a square base of dimensions $1\times 1$ and length
$5$. The solid is clamped on one of the faces perpendicular to its longest side. Embedded within
the solid is a beam with a square cross-section of side $0.25$ whose center coincides with that
of the solid's cross-section. Under these conditions, the solid is subjected to a bending moment
at the free end by applying a surface traction of the form
\begin{equation}
  \label{eq-ex-bending-load}
  \bar t(x_1,x_2,x_3) = - 12 M x_1 \; E_3\ ,
\end{equation}
where $M=-0.025$. The problem is the same as in the linear case~\cite{portillo2026cmame}: the solid
is modeled with a Saint Venant--Kirchhoff material of parameters $E_\Omega=10$ and $\nu=0$, and the beam has $\nu=0$ and
a Young's modulus $E_{\solid}=2560$, chosen so that the contributions of the solid and the beam
to the bending stiffness are the same.

Figure~\ref{fig-nl-beam-bending} shows the deformed configuration, with the solid and the beam
drawn side by side in the same view and with the same color scale: the displacement of the beam
reproduces that of the solid along its axis. The results are compared with those
of~\cite{portillo2026cmame}, where a reference solution was obtained with a solid composed of two
different materials in the beam region, with a maximum displacement of $0.191$, and the
linearized coupling gave $0.185$ with a coarser mesh. With the discretization of
Table~\ref{tab-meshes} and the load $M=-0.025$ applied in $10$ steps, the maximum displacement of
the solid in the direction $E_1$ is $0.188$, between the two values of the linear case.

\begin{figure}[th]
  \centering
  \includegraphics[width=0.4\textwidth]{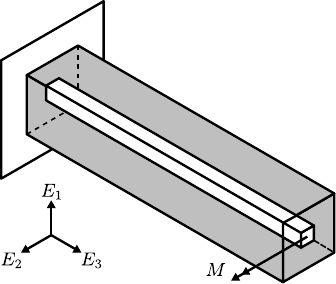}
  \caption{Beam subjected to bending: problem scheme. The bending moment $M$ is drawn at the free
    end for clarity; it is imposed as the surface traction~\eqref{eq-ex-bending-load} on the end
    face, whose resultant is the moment $M$.}
  \label{fig-bending-beam}
\end{figure}

\begin{figure}[th]
  \begin{subfigure}{0.48\textwidth}
    \centering
    \includegraphics[width=\linewidth]{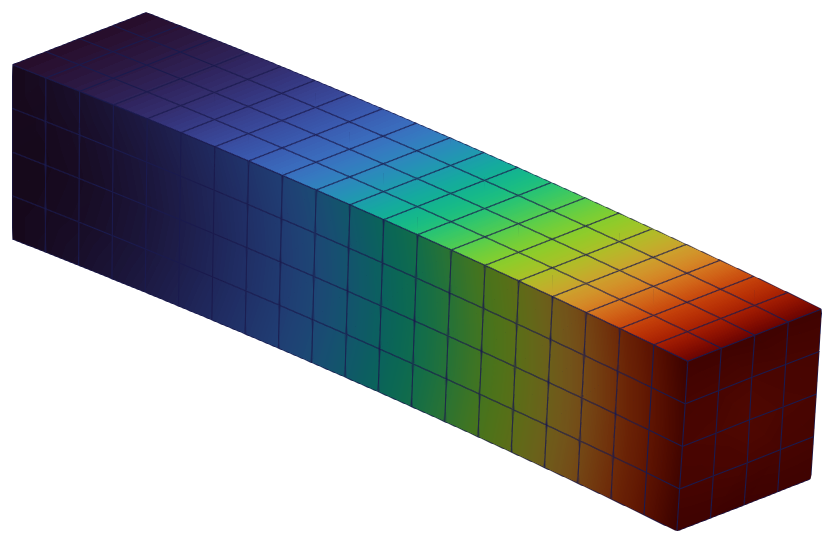}
  \end{subfigure}\hfill
  \begin{subfigure}{0.48\textwidth}
    \centering
    \includegraphics[width=\linewidth]{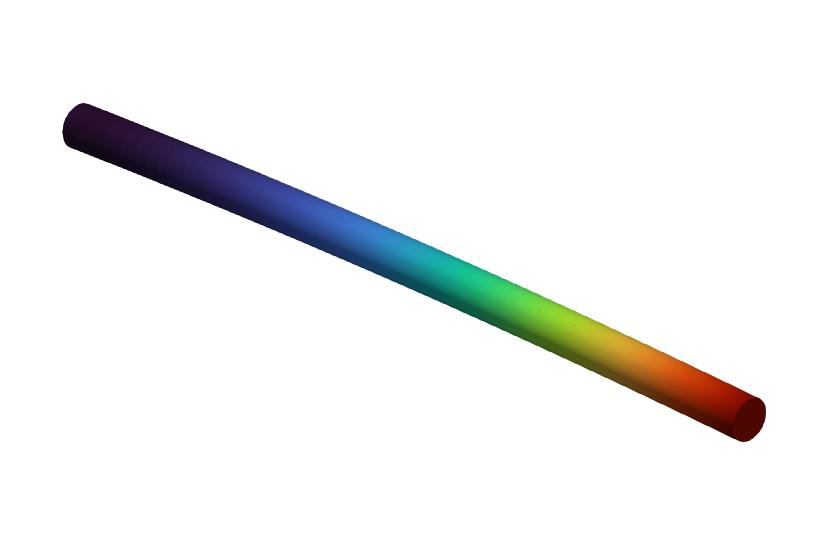}
  \end{subfigure}
  \vspace{2mm}
  \includegraphics[width=0.55\textwidth]{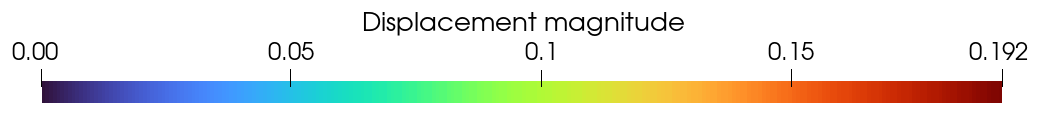}
  \caption{Beam subjected to bending ($M=-0.025$): magnitude of the displacement in the deformed solid (left) and in the deformed beam (right), in the orientation of Figure~\ref{fig-bending-beam}. The beam is
    drawn as a tube of circular cross-section for visualization only; the simulation uses the
    square cross-section of side $0.25$ described in the text.}
  \label{fig-nl-beam-bending}
\end{figure}

\begin{figure}[htbp!]
  \centering
  \includegraphics{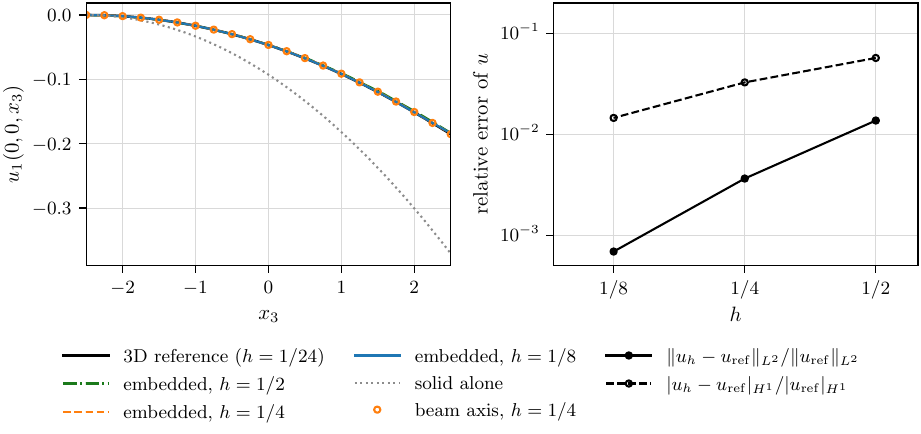}
  \caption{Beam subjected to bending: displacement $u_1$ along the axis of the prism (left), for
    the embedded model with three meshes, the 3D reference with the beam resolved by hexahedra,
    and the prism without the beam (open markers: displacement of the axis of the beam, $h=1/4$);
    relative error of the displacement of the solid of the embedded model with respect to the 3D
    reference, in the $L^2$ norm and the $H^1$ seminorm over the prism (right).}
  \label{fig-profiles-bending}
\end{figure}

To assess the consistency of the embedded model with the continuum, the problem has also been
solved with the beam resolved by trilinear hexahedra with its own modulus, $E_{\solid}=2560$, and
the same Saint Venant--Kirchhoff material, on meshes of size $h=1/16$ and $1/24$, whose results
differ by less than $0.5\%$. Figure~\ref{fig-profiles-bending} compares the displacement of the
solid along the axis of the prism with this reference ($h=1/24$), for embedded models with
$h=1/2$, $1/4$, and $1/8$ and for the prism without the beam, together with the relative error of
the displacement of the solid over the whole prism, $\|u_h-u_{\mathrm{ref}}\|_{L^2(\Omega)}/
\|u_{\mathrm{ref}}\|_{L^2(\Omega)}$ and $|u_h-u_{\mathrm{ref}}|_{H^1(\Omega)}/
|u_{\mathrm{ref}}|_{H^1(\Omega)}$. Only the displacement of the solid enters these errors; the
structure is not compared. The embedded solutions are indistinguishable from the reference along
the axis, and the axis of the beam follows them. The deflection of the free end differs from the
reference by $-1.1\%$, $-0.6\%$, and $-0.8\%$ for the three meshes, whereas the prism alone
deflects twice as much. Over the prism, the error keeps decreasing with the mesh: it is $1.4\%$,
$0.36\%$, and $0.07\%$ in the $L^2$ norm and $5.7\%$, $3.3\%$, and $1.5\%$ in the $H^1$ seminorm,
close to the rates $h^2$ and $h$ of trilinear elements.

\subsection{Beam under torsion}
\label{subs-ex-beam-torsion}

Similar to the previous one, this is also a simple test, a torsion beam problem, that can be
compared directly with the literature~\cite{Steinbrecher2020,khristenko2021cma} and with the
linear embedded formulation of~\cite{portillo2026cmame}, i.e., with the small strain theory.

The geometry, the materials and the beam are the same as in the previous example, and coincide
with those of a linear example~\cite{portillo2026cmame}. The free end of the prism is loaded with the torsional traction
$\bar t = T\,(-x_2E_1 + x_1E_2)$, with $T=0.05$ as in the linear case, applied in $10$ steps, and
the same discretization as in the bending example is employed. Figure~\ref{fig-nl-beam-torsion}
shows the twisted prism next to the beam. Since the axis of the beam does not move, the beam is
colored by the angle of rotation of its cross-sections.

This example is the one that best exposes the role of the rotational multipliers: the axis of the
beam does not move (its maximum displacement is below $10^{-6}$), and the beam is loaded
exclusively through the moments $\mu$ that the solid exerts on the rotating cross-sections. The
displacement of the corners of the free end obtained with the present formulation differs by
less than $0.1\%$ from the one obtained with the linearized coupling
of~\cite{portillo2026cmame}. The rotation angle of the cross-sections of the beam grows
linearly from the clamped end to $1.59^\circ$ at the free end, as in the linear
case~\cite{portillo2026cmame}, while the corners of the end face of the solid rotate $1.75^\circ$;
the difference is the warping of the solid cross-section, which the rigid cross-sections of the
beam do not follow, together with the discretization error of the solid, which is studied in
Section~\ref{subs-ex-multipliers}.

\begin{figure}[tb]
  \centering
  \includegraphics[width=0.4\textwidth]{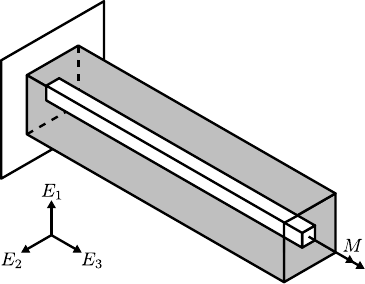}
  \caption{Beam under torsion: problem scheme. The torque $M$ is drawn at the free end for clarity;
    it is imposed as the surface traction $\bar t=T(-x_2E_1+x_1E_2)$ on the end face, whose resultant
    is the torque $M=T/6=8.33\cdot10^{-3}$ about $E_3$.}
  \label{fig-torsion-beam}
\end{figure}

\begin{figure}[tb]
  \begin{subfigure}{0.48\textwidth}
    \centering
    \includegraphics[width=\linewidth]{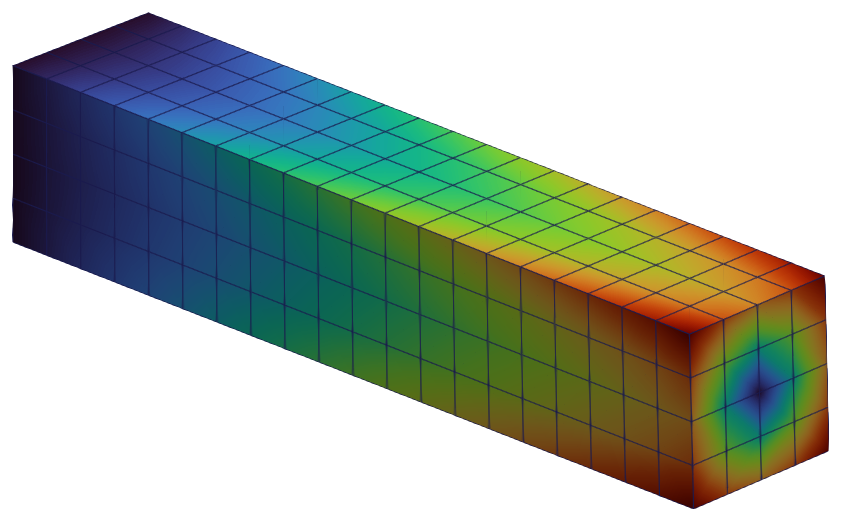}
  \end{subfigure}\hfill
  \begin{subfigure}{0.48\textwidth}
    \centering
    \includegraphics[width=\linewidth]{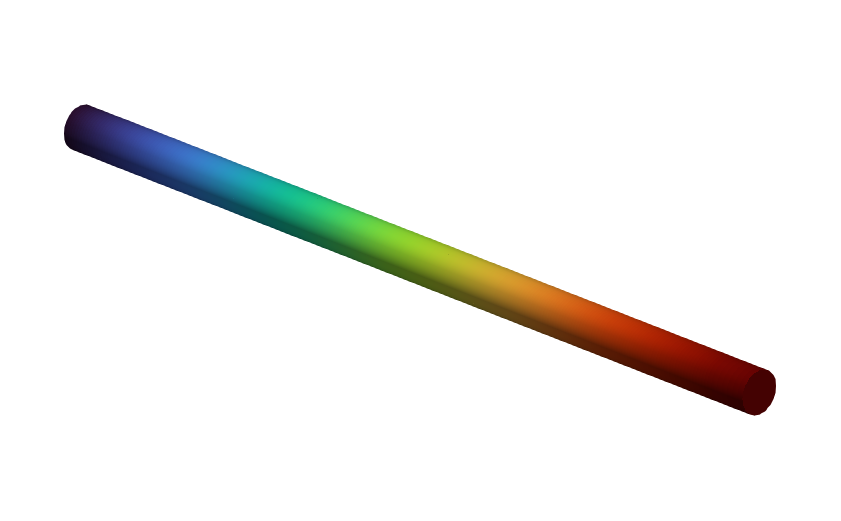}
  \end{subfigure}

  \vspace{2mm}

  \begin{subfigure}{0.48\textwidth}
    \centering
    \includegraphics[width=\linewidth]{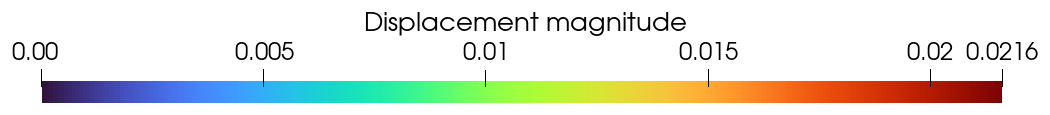}
  \end{subfigure}\hfill
  \begin{subfigure}{0.48\textwidth}
    \centering
    \includegraphics[width=\linewidth]{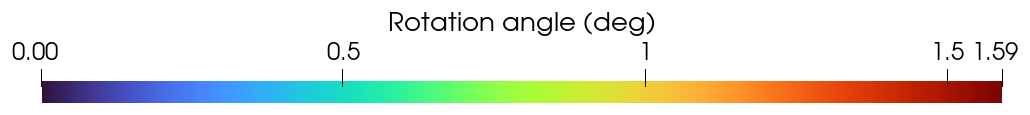}
  \end{subfigure}
  \caption{Beam under torsion ($T=0.05$), in the orientation of Figure~\ref{fig-torsion-beam}: magnitude of the displacement in the deformed solid (left) and angle of rotation of the cross-sections of the beam (right), whose axis remains fixed. The beam
    is drawn as a tube of circular cross-section for visualization only; the simulation uses the
    square cross-section of side $0.25$ described in the text.}
  \label{fig-nl-beam-torsion}
\end{figure}

\begin{figure}[htbp!]
  \centering
  \includegraphics{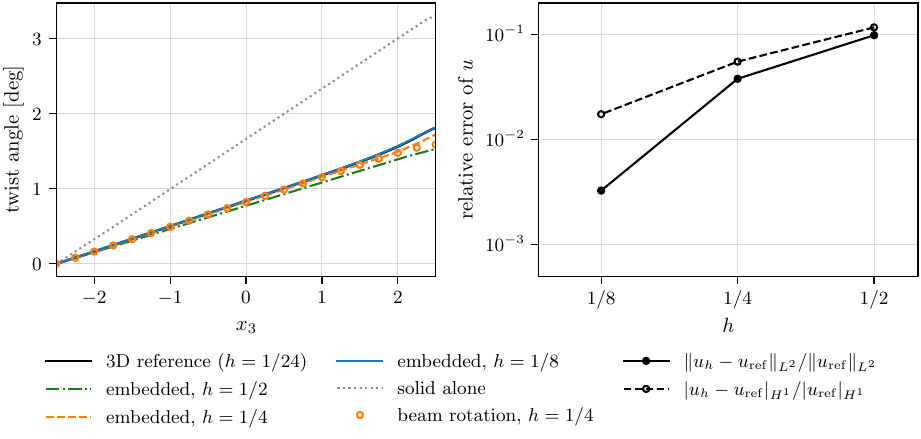}
  \caption{Beam under torsion: twist angle of the solid along the prism (left), for the embedded
    model with three meshes, the 3D reference with the beam resolved by hexahedra, and the prism
    without the beam (open markers: rotation of the cross-sections of the beam, $h=1/4$); relative
    error of the displacement of the solid of the embedded model with respect to the 3D reference,
    in the $L^2$ norm and the $H^1$ seminorm over the prism (right).}
  \label{fig-profiles-torsion}
\end{figure}

Figure~\ref{fig-profiles-torsion} compares the twist of the solid, measured with the points
$(\pm0.5,0,x_3)$, with the 3D reference, computed as in the bending example ($h=1/24$; $1.3\%$
difference with $h=1/16$), and shows the relative errors of the displacement of the solid defined
in that example. The
coarsest mesh, with two elements across the prism, cannot represent the deformation of the
section, and it underestimates the twist of the free end by $15.5\%$. With $h=1/4$ and $1/8$ the
difference is $-4.9\%$ and $+0.3\%$, and the displacement of the corner of the free end differs by
$-8.9\%$ and $-1.2\%$. The rotation of the cross-sections of the beam follows the twist of the
solid along most of the prism and falls slightly below it near the loaded end, where the section
of the solid warps and the rigid cross-sections of the beam do not. The prism alone twists
$83\%$ more. Over the prism, the error of the solid decreases from $9.9\%$ to $3.8\%$ and $0.33\%$
in the $L^2$ norm and from $11.7\%$ to $5.5\%$ and $1.8\%$ in the $H^1$ seminorm; the last value is
of the order of the difference between the references with $h=1/16$ and $h=1/24$ in that seminorm,
$1.7\%$.

\subsection{Shell subjected to bending}
\label{subs-ex-shell-bending}

The first example of an embedded shell is a bending problem. As in the beam case, this simple
benchmark allows us to compare the solution with a finite element solid solution and check the
validity of the shell formulation.

\begin{figure}[th]
  \centering
  \includegraphics[width=0.4\textwidth]{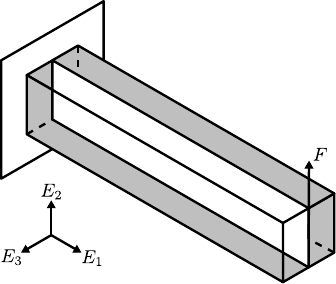}
  \caption{Shell subjected to bending: problem scheme. The force $F$ is drawn at the free end for
    clarity; it is imposed as a uniform surface traction on the end face, whose resultant is the
    force $F$.}
  \label{fig-bending-shell}
\end{figure}

The problem is the same as in the linear case~\cite{portillo2026cmame}. The solid is a prism of
dimensions $5\times1\times1$ whose longest side is aligned with $E_1$, made of the same material
as in the beam examples and clamped at $x_1=-2.5$. A shell of thickness $t=0.25$, with
$E_{\solid}=640$ and $\nu=0$, is embedded in the plane $x_2=0$, spanned by $E_1$ and $E_3$, so
that it contains the axis of the prism and covers its whole length and width (see
Figure~\ref{fig-bending-shell}). The free end $x_1=2.5$ is loaded with a uniform traction
$\bar t = F E_2$, normal to the shell, so that the shell bends as a plate. The discretization is
given in Table~\ref{tab-meshes}.

\begin{figure}
  \begin{subfigure}{0.48\textwidth}
    \centering
    \includegraphics[width=\linewidth]{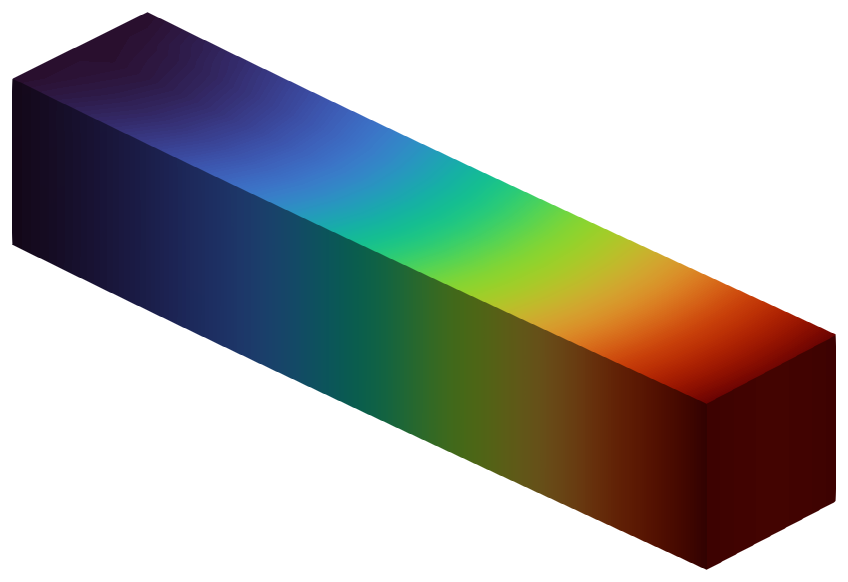}
  \end{subfigure}\hfill
  \begin{subfigure}{0.48\textwidth}
    \centering
    \includegraphics[width=\linewidth]{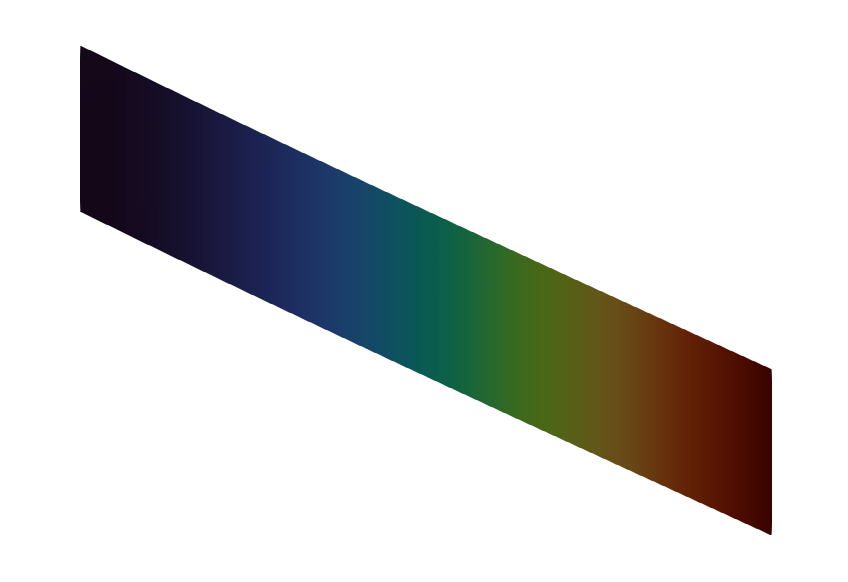}
  \end{subfigure}

  \vspace{2mm}

  \includegraphics[width=0.55\textwidth]{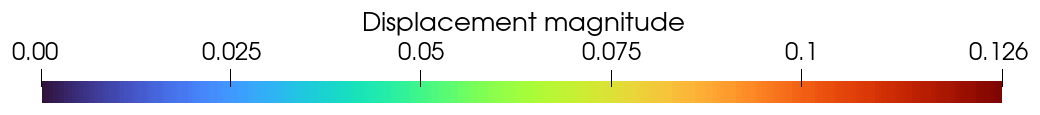}
  \caption{Shell subjected to bending ($F=5\cdot10^{-3}$), in the orientation of Figure~\ref{fig-bending-shell}: magnitude of the displacement in the deformed solid (left) and in the deformed shell (right).}
  \label{fig-nl-shell-bending}
\end{figure}

The traction is applied in $10$ steps, with a total force $F=5\cdot10^{-3}$ as in the linear
case. Figure~\ref{fig-nl-shell-bending} shows the displacements of the solid and of the shell:
the shell bends as a plate, and the solid follows it. The deflection of the corners of the free
end is $0.1245$, against $0.124$ reported in~\cite{portillo2026cmame}, and it is the same with
$\ell$ equal to the thickness of the shell. As in the beam examples, the displacements hardly depend on
$\ell$, in agreement with Section~\ref{subs-ell}.

\begin{figure}[htbp!]
  \centering
  \includegraphics{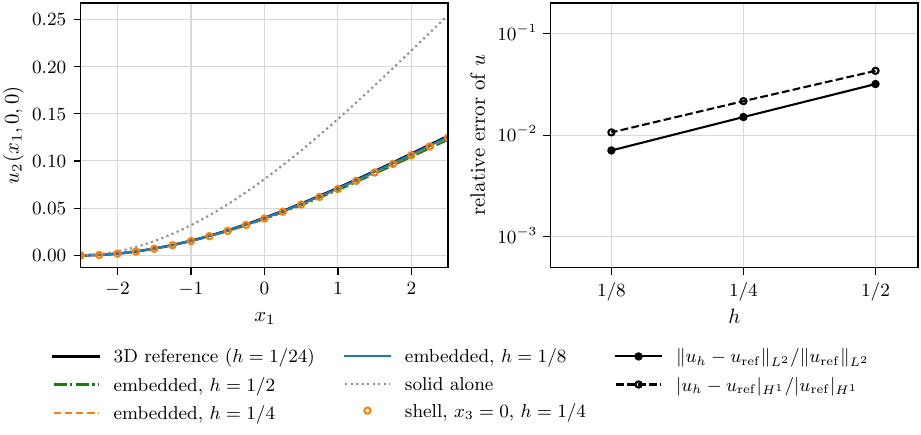}
  \caption{Shell subjected to bending: deflection $u_2$ along the midline of the shell (left), for
    the embedded model with three meshes, the 3D reference with the shell resolved by hexahedra,
    and the prism without the shell (open markers: deflection of the shell along $x_3=0$, $h=1/4$);
    relative error of the displacement of the solid of the embedded model with respect to the 3D
    reference, in the $L^2$ norm and the $H^1$ seminorm over the prism (right).}
  \label{fig-profiles-shell}
\end{figure}

Figure~\ref{fig-profiles-shell} compares the deflection along the midline of the shell with the 3D
reference, in which the shell is resolved with hexahedra with $E_{\solid}=640$ ($h=1/24$; $0.3\%$
difference with $h=1/16$), and shows the relative errors of the displacement of the solid defined
in Section~\ref{subs-ex-beam-bending}. The deflection of the free end differs from the reference by
$-3.2\%$, $-1.5\%$, and $-0.7\%$ for $h=1/2$, $1/4$, and $1/8$. The embedded model is slightly
stiffer than the reference, since the solid is not removed from the overlap: in this example, the
solid in the overlap adds about $1\%$ to the bending stiffness of the cross-section. Without the
shell, the prism deflects twice as much. The error of the solid over the prism decreases from
$3.2\%$ to $1.5\%$ and $0.71\%$ in the $L^2$ norm and from $4.3\%$ to $2.2\%$ and $1.1\%$ in the
$H^1$ seminorm. The error of the solid decreases approximately as $h$ because it combines the
discretization error of the solid, which carries about half of the bending stiffness of the
section and converges as $h^2$, with the modeling error of about $1\%$ due to the solid that
remains in the overlap, which dominates on the finest mesh.

\subsection{Multipliers: stability, convergence, and large rotations}
\label{subs-ex-multipliers}

The previous examples were solved on a single discretization. We now return to the two beam
examples to study the multipliers, which are the unknowns most sensitive to a lack of stability,
under mesh refinement and for two characteristic lengths: the length of the beam, $\ell=5$, as
in the rest of the article, and the size of the cross-section, $\ell=0.25$. The solid is
discretized with $n\times n\times5n$ hexahedra, $n=2,4,8$ (i.e., $h=1/n$), and the beam with
$5n$ elements, so that both meshes have the same size along the axis. As explained in
Section~\ref{subs-ell}, the multipliers are the representatives of the interaction in the
inner product~\eqref{eq-struct-inner}, and they depend on $\ell$. We show their nodal values.

\begin{figure}[htbp!]
  \centering
  \includegraphics{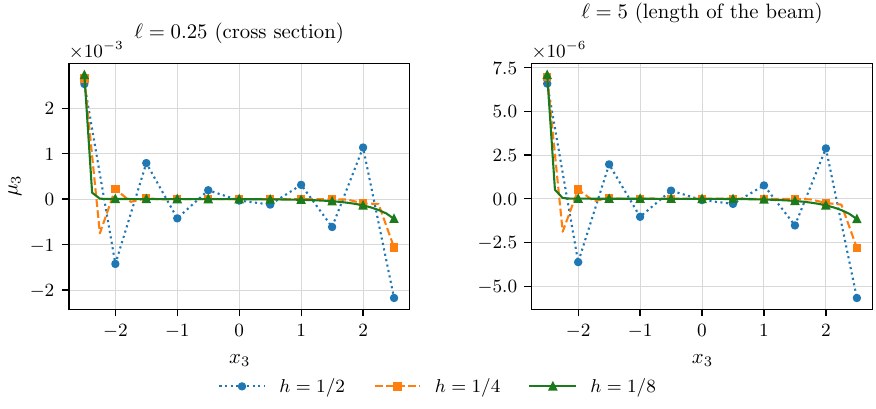}
  \caption{Beam under torsion: moment multiplier $\mu_3$ along the axis of the beam for three
    meshes and two characteristic lengths. Note the different scales.}
  \label{fig-mult-torsion}
\end{figure}

\begin{figure}[htbp!]
  \centering
  \includegraphics{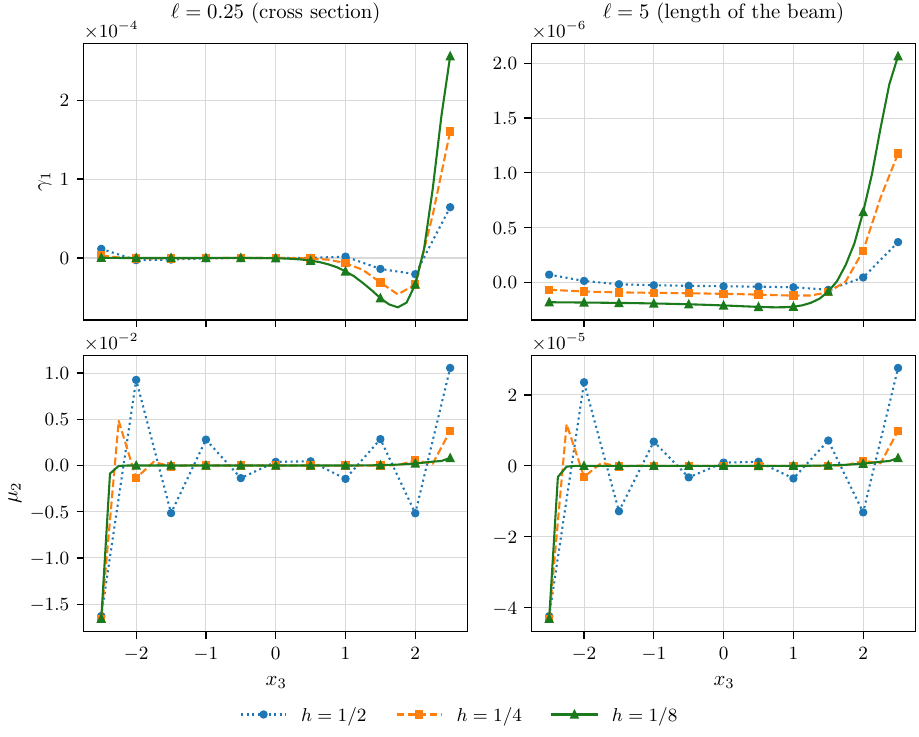}
  \caption{Beam subjected to bending: force multiplier $\gamma_1$ (top) and moment multiplier
    $\mu_2$ (bottom) along the axis of the beam for three meshes and two characteristic lengths.
    Note the different scales.}
  \label{fig-mult-bending}
\end{figure}

Figures~\ref{fig-mult-torsion} and~\ref{fig-mult-bending} show the multipliers along the axis of
the beam. Away from the ends of the beam, where the solid and the beam deform compatibly, the
moments vanish and the forces are smooth, and both converge as the meshes are refined. The
interaction concentrates at the ends: at the clamped end, where the beam transfers its load to
the solid, and at the loaded end. There, the nodal values of the moments alternate in sign and
decay geometrically away from the end, by a factor close to $-0.27$ per node for $h=1/4$. This
is the pattern of the projection of a concentrated load onto piecewise linear functions, whose
mass matrix has the decay factor $-(2-\sqrt3)$. It is confined to fewer elements as the mesh is
refined, and it does not spread into the interior, so there is no spurious mode. The reason is
the weight of the rotational multipliers in~\eqref{eq-Y-norm}: their gradients are weighted
with $\ell^2\rho^2$ and their values with $\ell^2$, so the length over which they are smoothed is
the radius of gyration $\rho\approx0.10$ of the section, whatever the value of $\ell$. Since
$h\gg\rho$, they behave as $L^2$ fields on the base. In agreement with this, the moments
obtained with the two values of $\ell$ have the same shape and differ by a factor of $385$, close
to $(5/0.25)^2=400$. The forces, whose gradients are weighted with $\ell^2$, are instead smoothed
over $\ell$, and their profiles do change with $\ell$. The displacements, in contrast, hardly
depend on $\ell$. The maximum displacement of the solid in bending is $0.18511$, $0.18845$, and
$0.18840$ for $h=1/2,1/4,1/8$ with $\ell=0.25$, and $0.18511$, $0.18847$, and $0.18849$ with
$\ell=5$. In torsion, the rotation of the end section of the beam differs by less than
$10^{-4}$ degrees between the two lengths on every mesh (it is $1.540^\circ$, $1.590^\circ$, and
$1.531^\circ$ for $h=1/2,1/4,1/8$).

\begin{figure}[htbp!]
  \centering
  \includegraphics{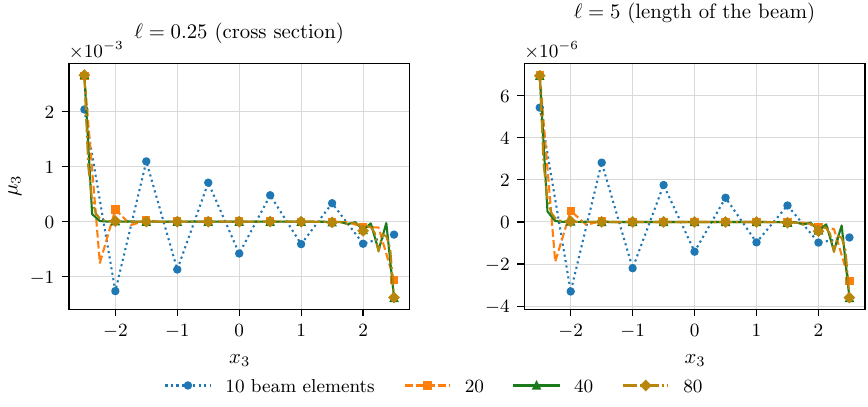}
  \caption{Beam under torsion: moment multiplier $\mu_3$ for a fixed solid mesh ($h=1/4$, $20$
    elements along the axis) and beam meshes of $10$ to $80$ elements.}
  \label{fig-mult-beamref}
\end{figure}

Figure~\ref{fig-mult-beamref} illustrates the first condition of Section~\ref{subs-discrete-analysis}. The
solid is fixed ($h=1/4$, $20$ elements along the axis) and the beam is discretized with $10$,
$20$, $40$, and $80$ elements. When the beam mesh is coarser than the solid one, the
multipliers oscillate along the whole beam and the rotation of the end section is $1.607^\circ$
($\ell=0.25$) and $1.605^\circ$ ($\ell=5$). When it is at least as fine, the oscillations are
confined to the ends, and the rotation is $1.590^\circ$, $1.590^\circ$, and $1.589^\circ$ for
$20$, $40$, and $80$ elements, for both values of $\ell$.

\begin{figure}[ht]
  \centering
  \includegraphics{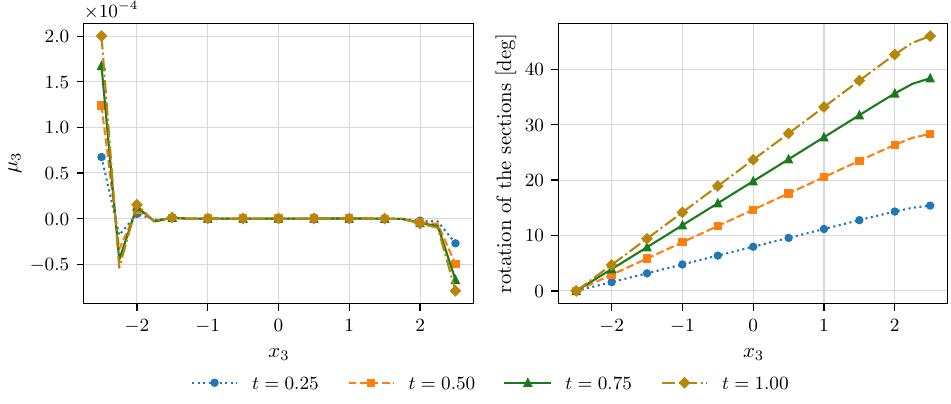}
  \caption{Beam under torsion with a torque forty times larger ($h=1/4$, $\ell=5$): moment
    multiplier $\mu_3$ (left) and rotation of the cross-sections of the beam (right) along the
    axis, at four load levels.}
  \label{fig-mult-twist}
\end{figure}

Finally, the torsion example is repeated with a torque forty times larger, applied in $40$ steps,
with $h=1/4$ and $\ell=5$. The cross-sections of the beam rotate up to $46.0^\circ$, and the corners
of the end face of the solid $49.3^\circ$. Rotations of this size are well beyond the range of the
linearized coupling: for multipliers built with the reference fibers, the stability of the
linearized problem would degrade with the angle between $\mu\times\Xi$ and $\beta\times\Lambda\Xi$,
and vanish at $90^\circ$ (Section~\ref{subs-nl-problem}). Figure~\ref{fig-mult-twist} shows that the
multipliers built with the current fibers keep their distribution along the whole load history,
while the rotation of the sections grows linearly along the axis.

\subsection{Cut M\"obius band}
\label{subs-ex-moebius}

This example, inspired by the cut M\"obius band of~\cite{canton2023ejm}, involves the largest
displacements and rotations of all the examples, and it showcases the update of the space of
multipliers with the configuration of the structure.

\begin{figure}[htbp!]
  \centering
  \begin{subfigure}{0.45\textwidth}
    \centering
    \includegraphics[width=\linewidth]{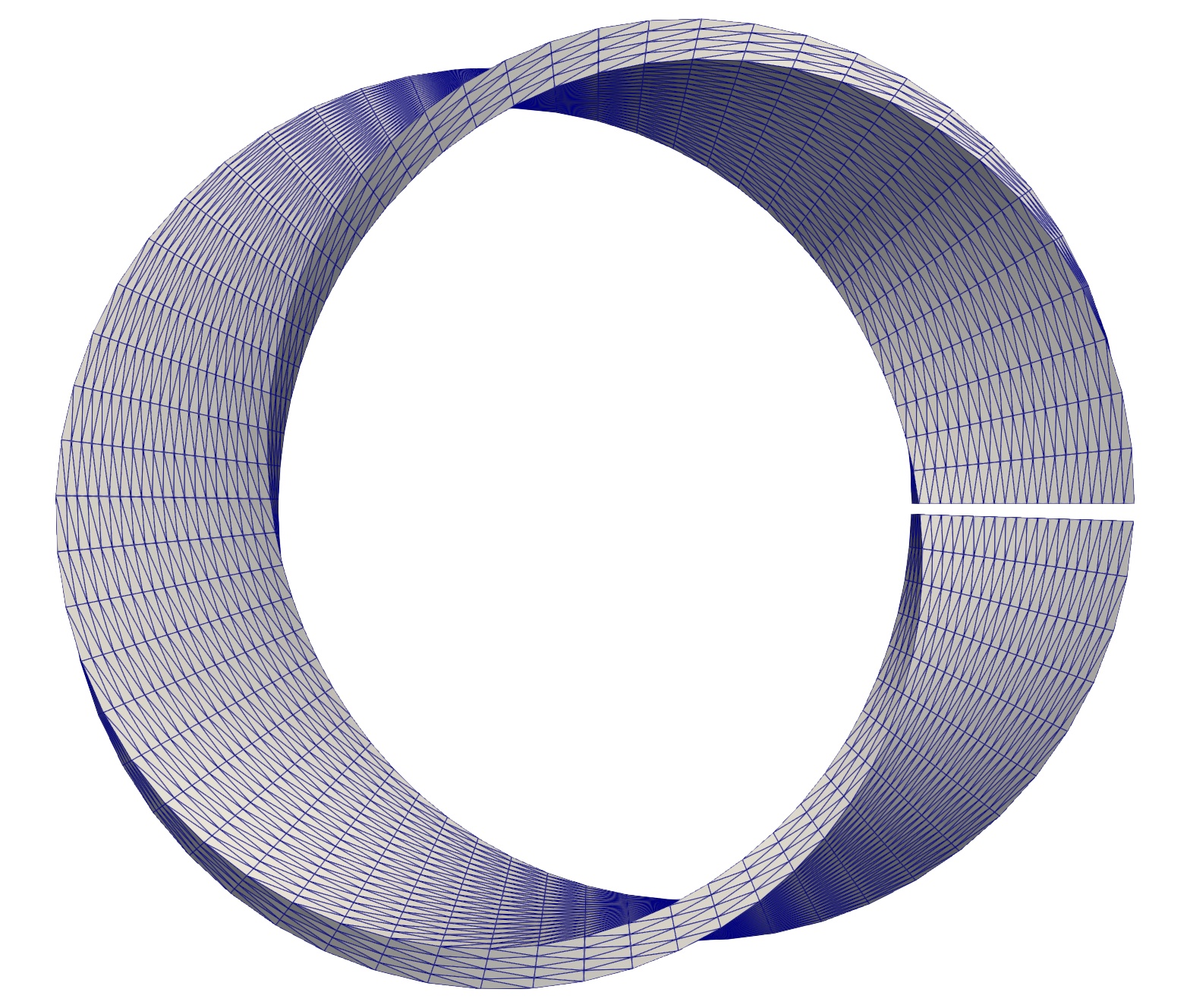}
  \end{subfigure}
  \begin{subfigure}{0.45\textwidth}
    \centering
    \includegraphics[width=\linewidth]{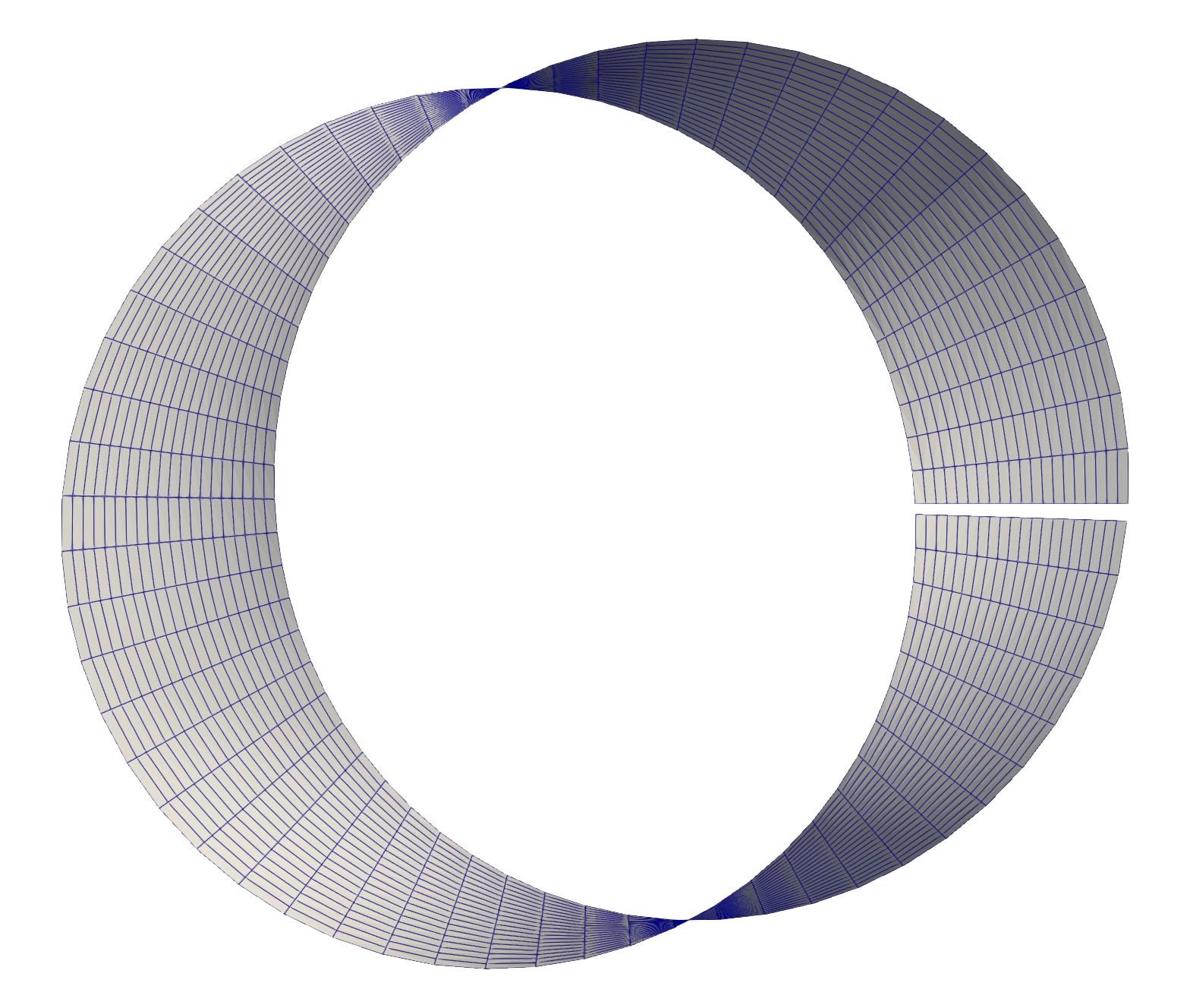}
  \end{subfigure}
  \caption{Cut M\"obius band: meshes of the solid (left) and of the shell (right).}
  \label{fig-moebius-mesh}
\end{figure}

The mid surface of the shell is a twisted band of center
radius $4$ and width $2$,
\begin{equation*}
  \bar X(u,\theta) = \big(4 + u\cos\theta\big)\big(\cos\theta\, E_1 + \sin\theta\, E_2\big)
  + u \sin\theta\, E_3\ , \qquad u\in[-1,1]\ ,\ \theta\in[0,1.99\pi]\ ,
\end{equation*}
whose cross-section rotates around the center line by the same angle $\theta$ that the center
line turns around $E_3$. The band is cut at $\theta=0$, so its two ends face each other across a
narrow gap. The shell has thickness $0.4$ and consists of a elastic material with
$E_{\solid}=21\cdot10^6$ and $\nu=0.3$. It is embedded in a solid band of the same thickness,
obtained by offsetting the mid surface in the normal direction, made of a Saint
Venant--Kirchhoff material with $E_\Omega=10^3$ and $\nu=0.3$. The meshes of the solid and of the
shell are shown in Figure~\ref{fig-moebius-mesh}, and their sizes are given in
Table~\ref{tab-meshes}.

As in~\cite{canton2023ejm}, the shell is clamped along the edge of the cut at $\theta=0$, and the
solid is supported only through its coupling with the shell. The multipliers of the clamped nodes
of the shell are removed (Section~\ref{subs-discrete}), since the displacements and rotations of
these nodes are prescribed. The middle point of the opposite edge,
$\theta=1.99\pi$, is loaded with the point force $F=(0,F_2,F_3)$, with $F_2=10^3\,t$ and
$F_3=10^3\min(t,0.7)$, up to the pseudo-time $t=7$, in $35$ steps. The force therefore pulls the
free end mostly in the direction $E_2$, perpendicular to the cut, and slightly out of the plane
of the ring.

\begin{figure}[ht]
\begin{subfigure}{0.45\textwidth}
    \centering
    \includegraphics[width=\linewidth]{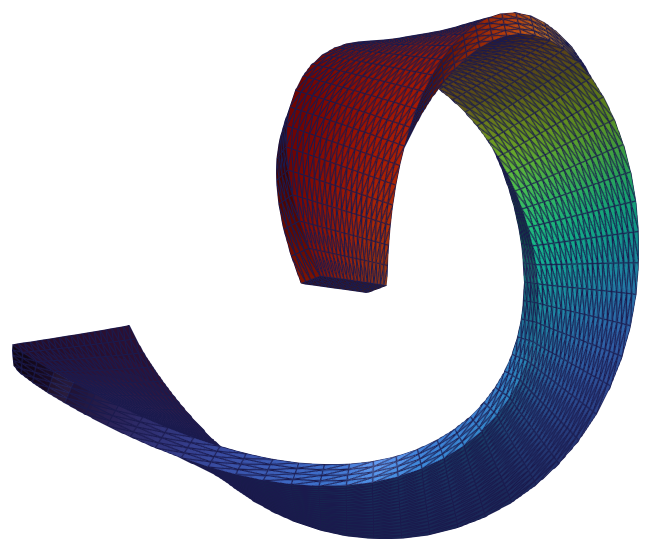}
  \end{subfigure}\hfill
  \begin{subfigure}{0.45\textwidth}
    \centering
    \includegraphics[width=\linewidth]{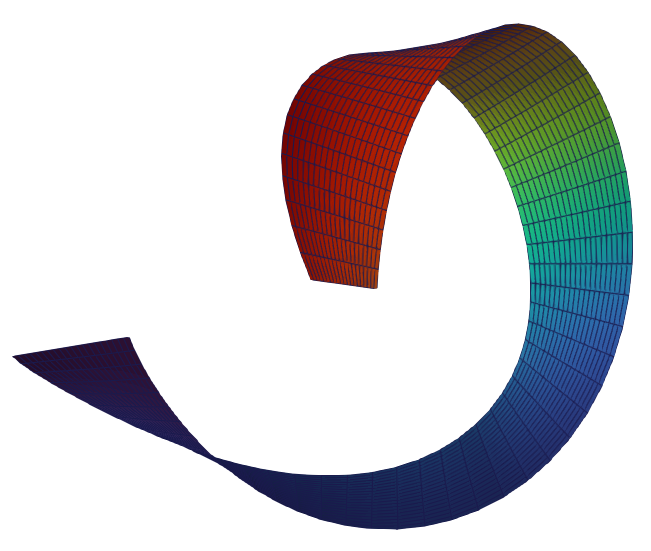}
  \end{subfigure}

  \vspace{2mm}

  \includegraphics[width=0.55\textwidth]{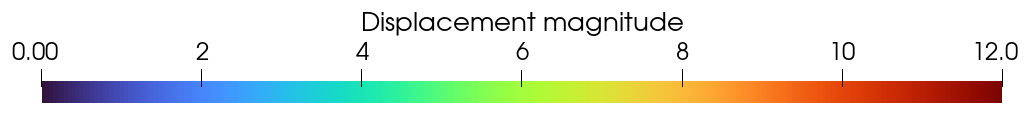}
  \caption{Cut M\"obius band: magnitude of the displacement in the deformed solid (left) and in the deformed shell (right) at pseudo-times $t=3.4$ (top) and $t=7.0$ (bottom), with the same view and color scale, the view of
    the corresponding figure of~\cite{canton2023ejm}.}
  \label{fig-moebius-deformed}
\end{figure}

Figure~\ref{fig-moebius-deformed} shows the deformed solid and shell at
$t=3.4$ and at the end of the loading. At $t=3.4$ the loaded point has moved $3.5$, and the
largest displacement, at a corner of the free end, is $4.1$, about the radius of the band. At
$t=7$ the loaded point has moved $10.3$ and the largest displacement is $12.0$, three times the
radius of the band: the ring is opened up and the band bends and twists along its whole length,
and the free edge has turned $50^\circ$ with respect to its reference direction. The solid follows
the shell without any visible gap even though it is supported only through the coupling. This is
possible because the multipliers are built with the current directors of the shell at every
iteration, so that the forces and moments that the solid exerts on the shell remain consistent
with its configuration throughout the deformation. With the linearized coupling, the multipliers
would act along the reference directors, which in this example rotate by tens of degrees, and
the coupling would introduce spurious forces that grow with the rotations.

\begin{figure}[ht]
  \centering
  \begin{subfigure}{0.45\textwidth}
    \centering
    \includegraphics[width=\linewidth]{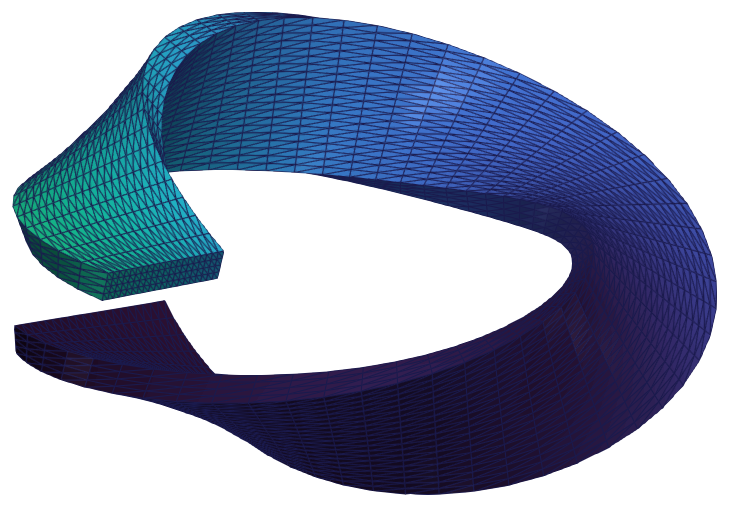}
  \end{subfigure}\hfill
  \begin{subfigure}{0.45\textwidth}
    \centering
    \includegraphics[width=\linewidth]{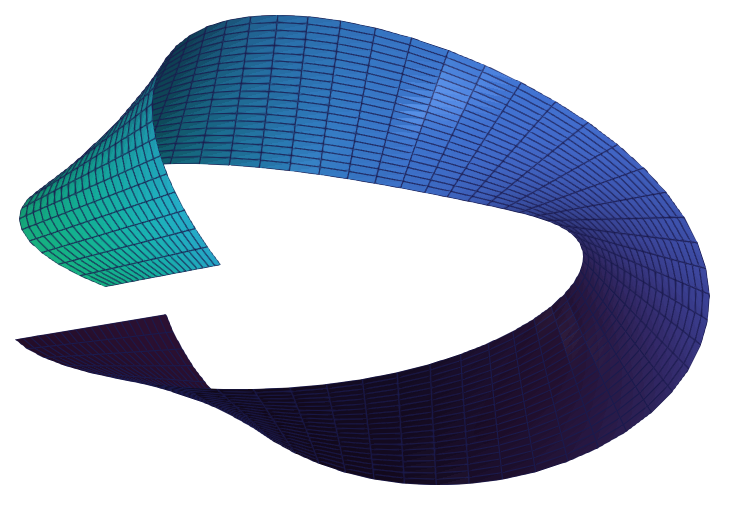}
  \end{subfigure}
\end{figure}

\subsection{Arterial walls}
\label{subs-ex-artery}

The following problem is a simplified model of the wall of a small artery that is pinched at
its ends and inflated by the blood pressure. The wall is made of a soft matrix of elastin,
smooth muscle cells and ground substance that contains layers of collagen, which provide its
structural stiffness and whose waviness is responsible for much of the characteristic response
of arteries~\cite{holzapfel2000je,fung1993}.

\begin{figure}[htbp!]
  \centering
  \includegraphics[width=0.6\textwidth]{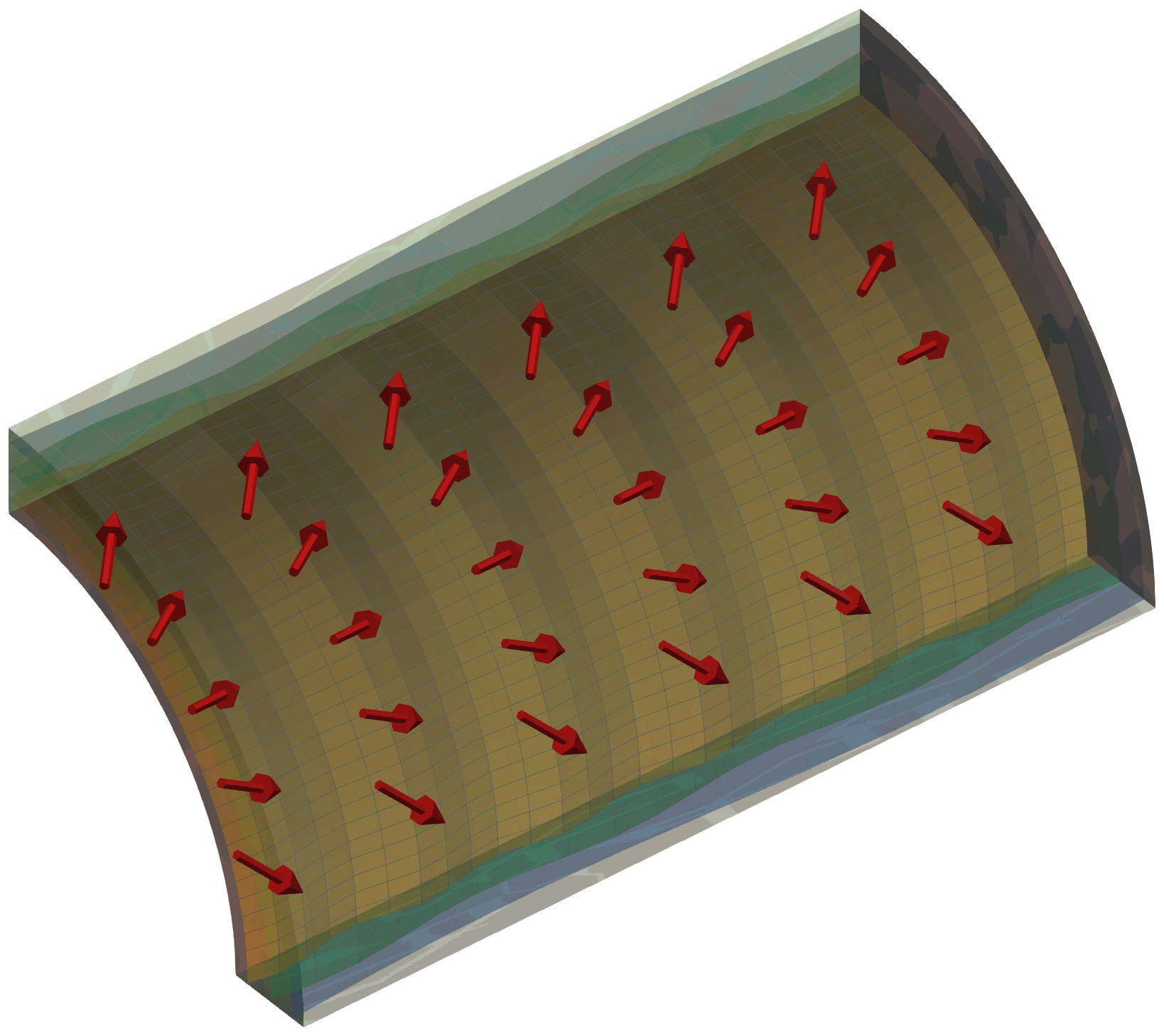}
  \caption{Arterial walls: problem scheme, seen from the inside. Tissue (translucent red), and
    innermost (orange), middle (green) and outermost (blue) collagen layers. The inner wall is
    loaded by the pressure (arrows), the ends of the segment are clamped (dark), and the straight
    lateral faces have symmetry conditions (green).}
  \label{fig-artery-scheme}
\end{figure}

The arterial tissue is a quarter of a hollow cylinder with its axis along $E_1$, of length
$3$~mm, inner radius $1$~mm and thickness $0.3$~mm. The matrix is modeled as a compressible
neo-Hookean material with shear modulus $3$~kPa, the value of the non-collagenous matrix of the
media in~\cite{holzapfel2000je}, i.e., $E_\Omega=8.4$~kPa and $\nu=0.4$. Three wavy cylindrical
shells of thickness $10~\mu$m represent the collagen layers. They are made of a linear elastic
material with $E_{\solid}=100$~MPa and $\nu=0.4$, an order of magnitude below the modulus of
collagen fibers, about $1$~GPa~\cite{fung1993}, to account for the fraction of collagen in the
layers; they are thus four orders of magnitude stiffer than the matrix. Their radius oscillates
sinusoidally along the axis with the parameters of Table~\ref{tab-shell-parameters}: the
outermost shell has a single undulation along the segment, the middle one three and the
innermost one six. Both ends of the wall are clamped, the straight lateral faces are subject to
symmetry conditions (zero displacement in the normal direction), and the inner wall is loaded
with a radial pressure that grows linearly up to the systolic pressure $p=16$~kPa
($120$~mmHg), applied in $20$ steps; see the scheme of Figure~\ref{fig-artery-scheme}. Since the
pressure is twice the modulus of the matrix, the matrix that lies between the lumen and the
collagen layers undergoes large strains.

The solid is discretized with $192\,000$ tetrahedra ($40\times20\times40$ bricks of six
tetrahedra, $20$ across the thickness of the wall), while the shells are discretized with
structured quadrilateral meshes that are finer than the solid, as required in
Section~\ref{subs-integrals}, and that capture the undulations accurately: the outermost, middle, and innermost
shells have $80\times 80$, $100\times 100$, and $120\times 120$ elements, respectively, i.e., they are
$2$, $2.5$, and $3$ times finer than the solid along its surface (see
Table~\ref{tab-meshes}). The solid must resolve the layer of matrix between the lumen and the
innermost shell, between $0.03$ and $0.07$~mm thick: with meshes four and two times coarser in each
direction, and shells refined in the same proportion, the largest displacement of the tissue is $22.9$ and $38.9~\mu$m, against $41.9~\mu$m
with the present one, whereas that of the innermost shell, $15.3$, $17.8$ and $18.2~\mu$m, varies
much less. The thickness of the shells is sampled with $3$ fiber points on each piece inside one element of
the solid. The
characteristic lengths are the square roots of the areas of the lamellae, $\ell=2.43$, $2.33$,
and $2.22$~mm, from the outermost to the innermost.

\begin{table}[htbp!]
  \centering
  \begin{tabular}{l c c c c }
    \hline
    \textbf{Shell}   & \textbf{Baseline radius} & \textbf{Amplitude} & \textbf{Undulations} & \textbf{Phase shift} \\
    \hline
    Outermost   & $1.25$ & $0.03$ & $1$  & $\pi$ \\
    Middle      & $1.15$ & $0.02$ & $3$  & $0$   \\
    Innermost   & $1.05$ & $0.02$ & $6$ & $0$   \\
    \hline
  \end{tabular}
  \caption{Arterial walls: geometrical parameters of the three wavy shells (lengths in mm). The number of undulations refers to the length of the segment.}
  \label{tab-shell-parameters}
\end{table}

\begin{figure}[htbp!]
  \centering
  \textit{View from the outside}\\[1mm]
  \begin{subfigure}{0.24\textwidth}
    \centering
    \includegraphics[width=\linewidth]{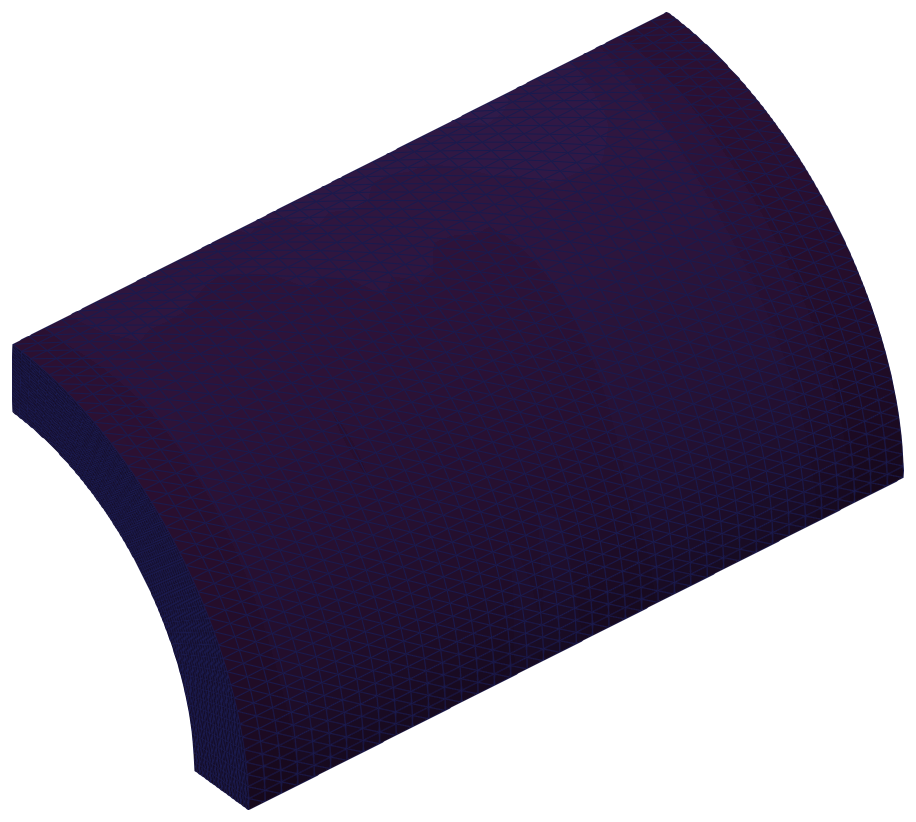}
  \end{subfigure}\hfill
  \begin{subfigure}{0.24\textwidth}
    \centering
    \includegraphics[width=\linewidth]{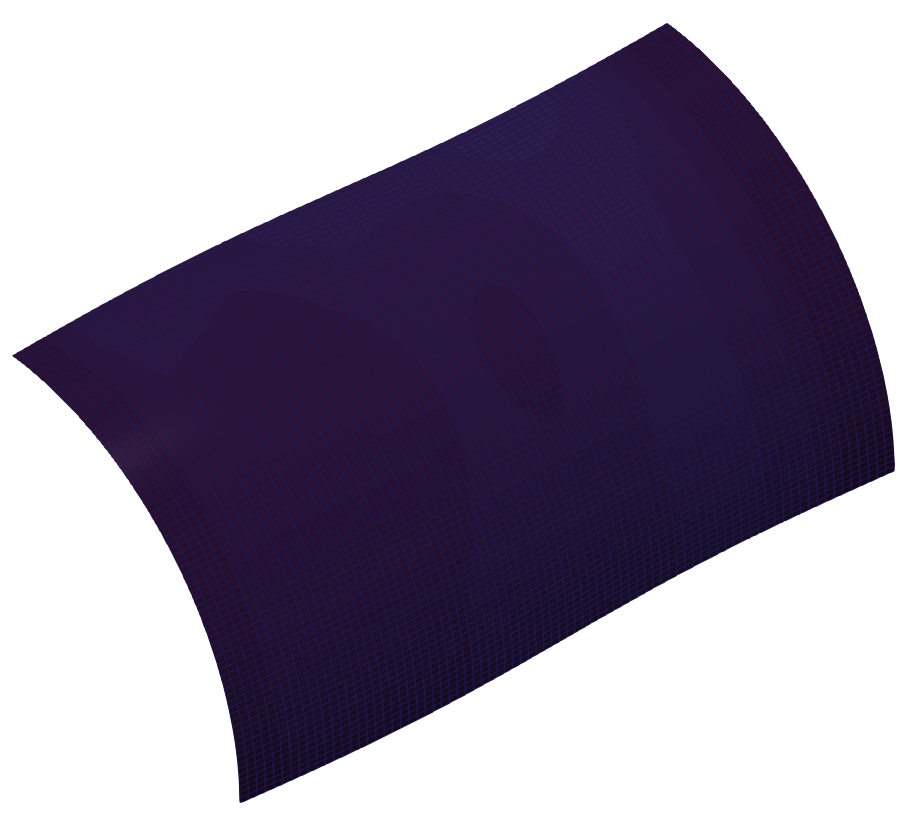}
  \end{subfigure}\hfill
  \begin{subfigure}{0.24\textwidth}
    \centering
    \includegraphics[width=\linewidth]{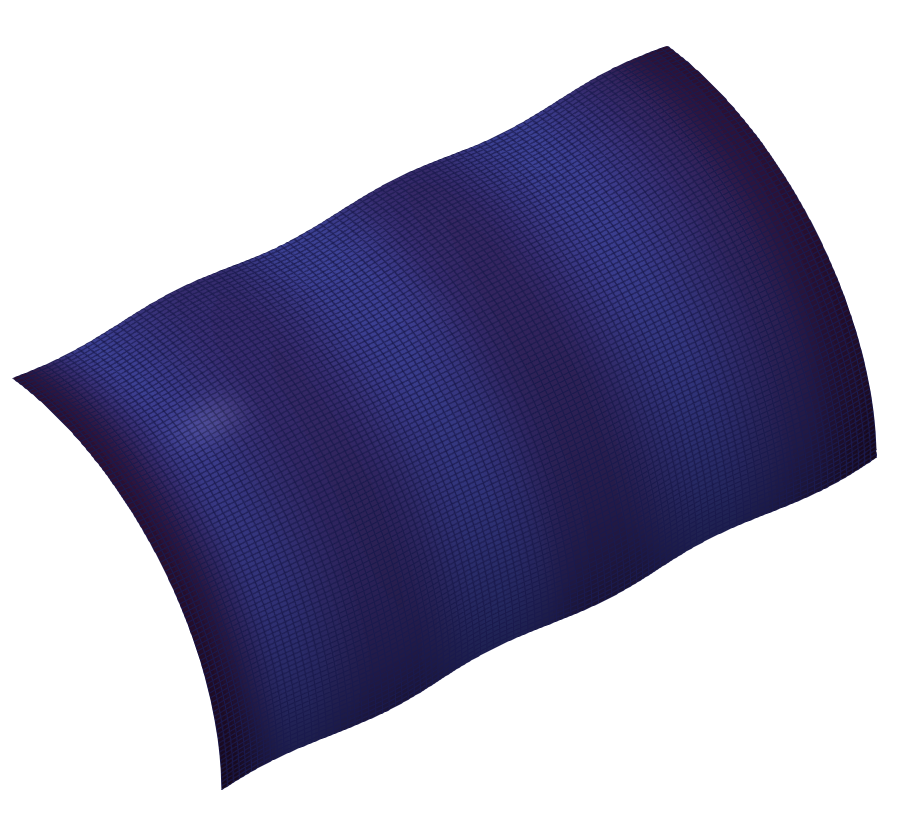}
  \end{subfigure}\hfill
  \begin{subfigure}{0.24\textwidth}
    \centering
    \includegraphics[width=\linewidth]{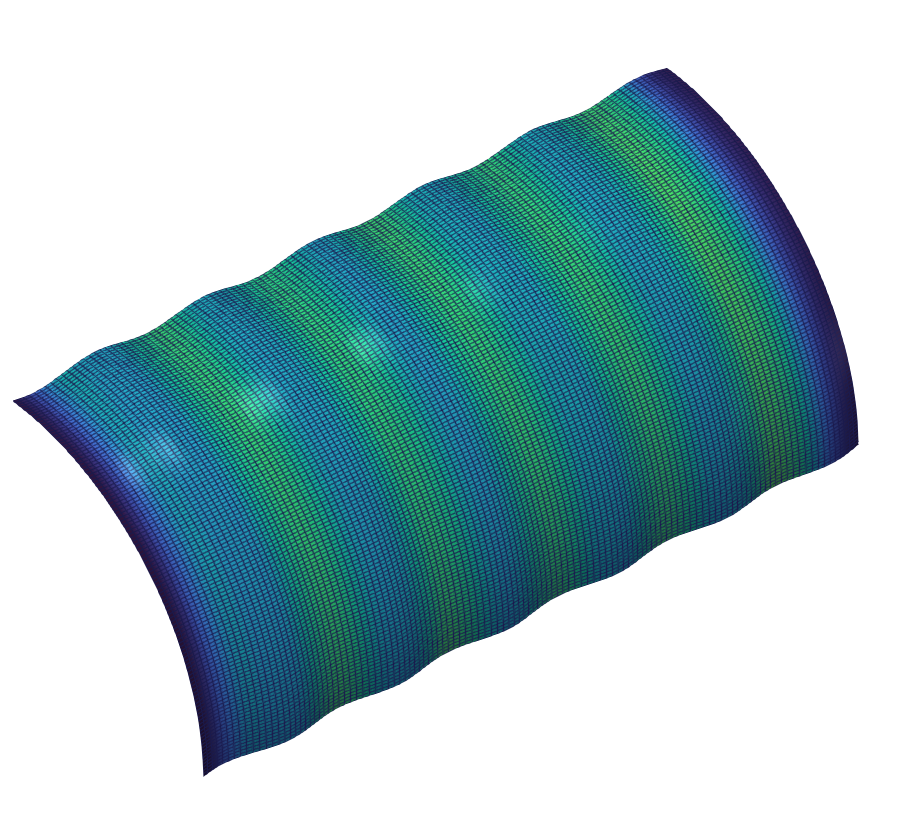}
  \end{subfigure}

  \vspace{3mm}

  \textit{View from the inside}\\[1mm]
  \begin{subfigure}{0.24\textwidth}
    \centering
    \includegraphics[width=\linewidth]{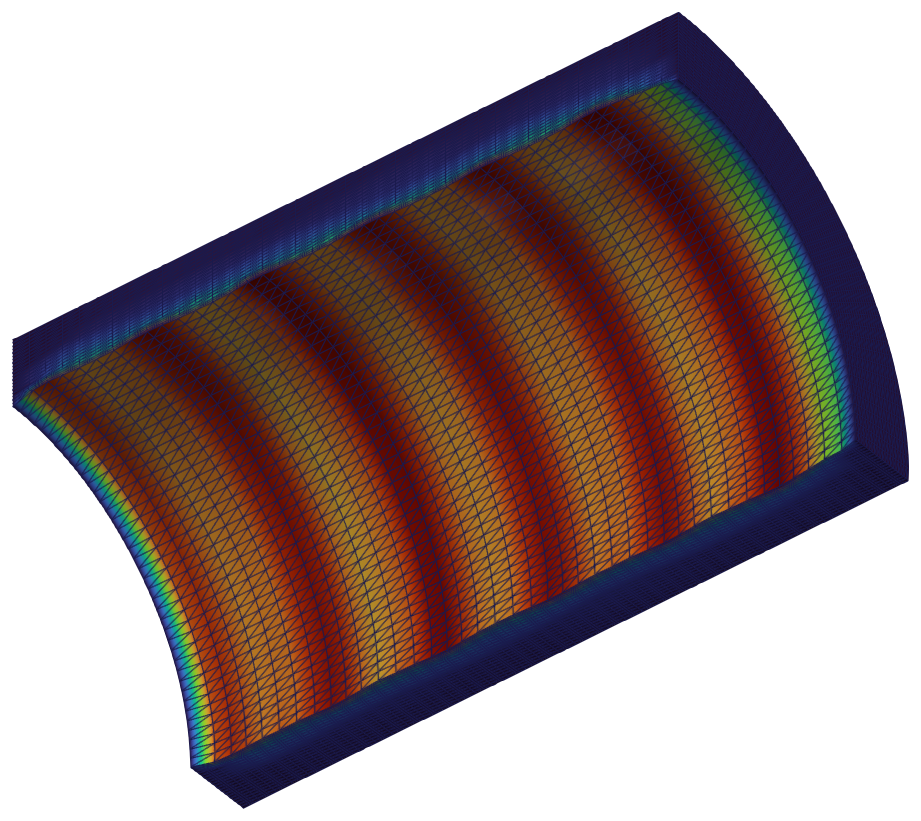}
  \end{subfigure}\hfill
  \begin{subfigure}{0.24\textwidth}
    \centering
    \includegraphics[width=\linewidth]{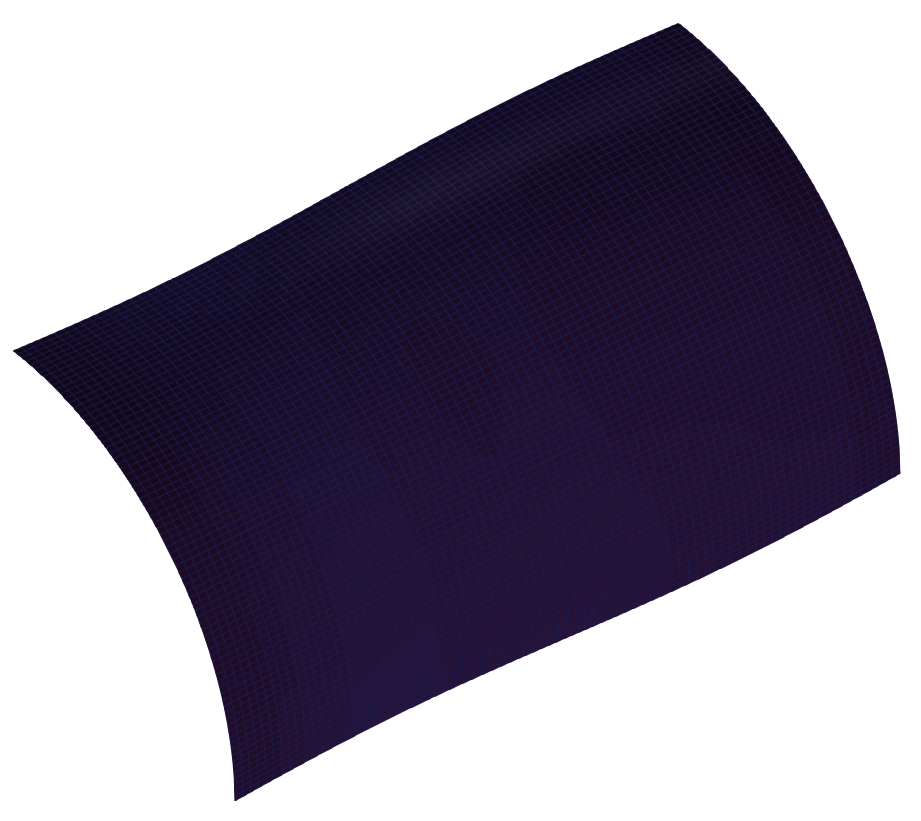}
  \end{subfigure}\hfill
  \begin{subfigure}{0.24\textwidth}
    \centering
    \includegraphics[width=\linewidth]{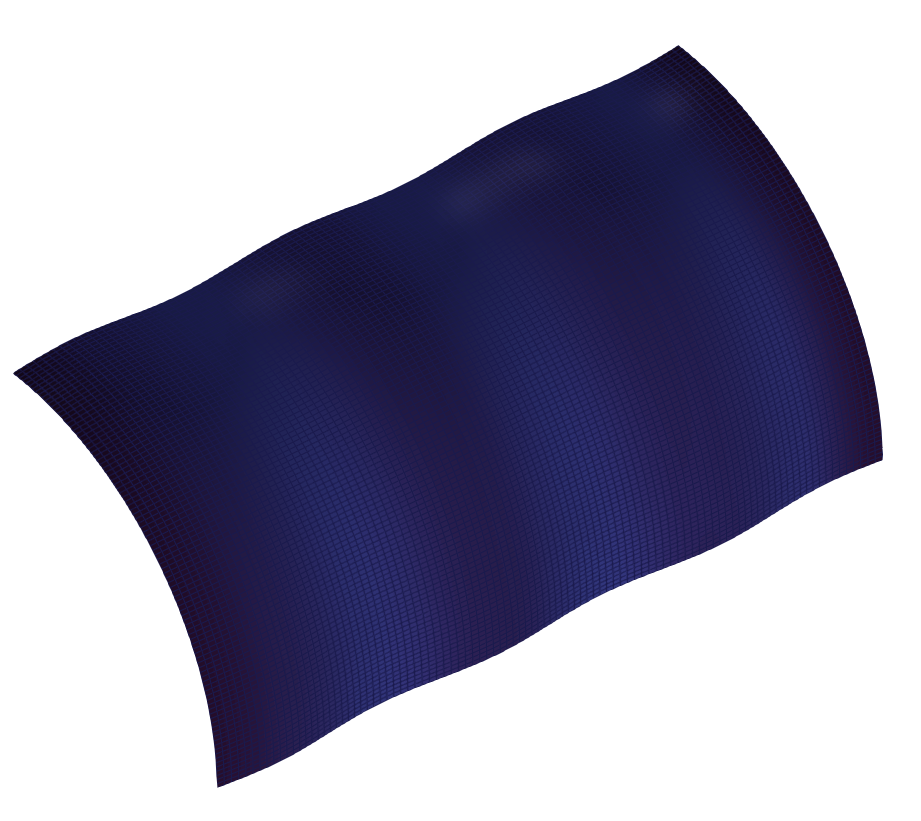}
  \end{subfigure}\hfill
  \begin{subfigure}{0.24\textwidth}
    \centering
    \includegraphics[width=\linewidth]{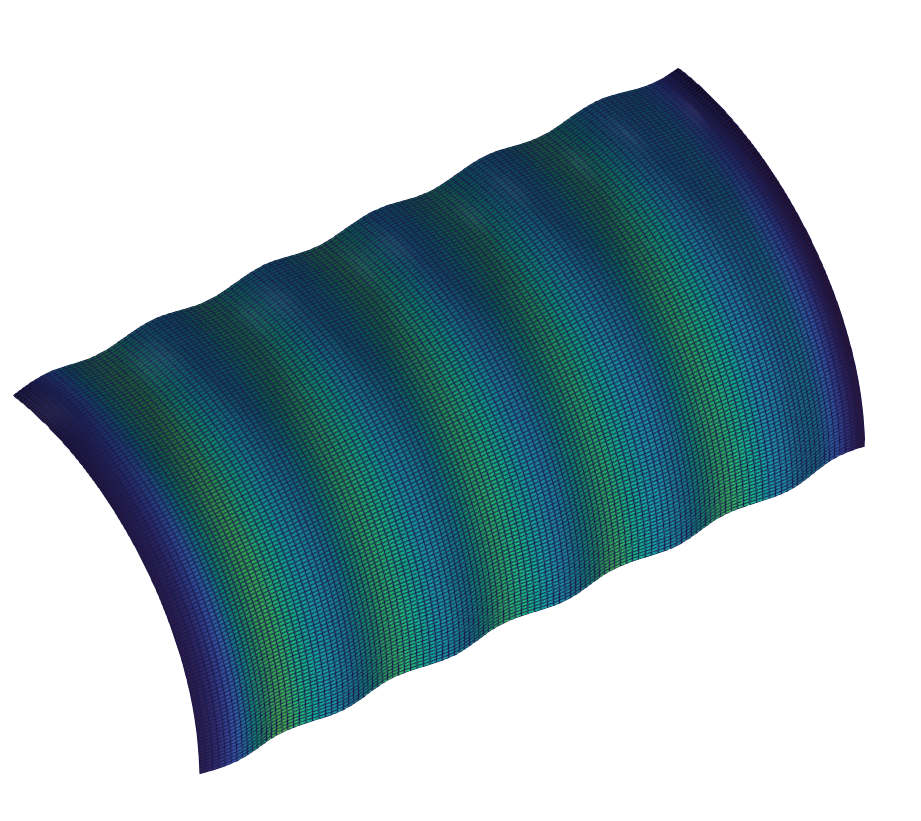}
  \end{subfigure}

  \vspace{2mm}

  \includegraphics[width=0.55\textwidth]{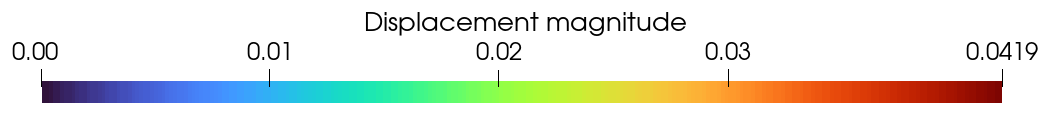}
  \caption{Arterial walls, inner pressure $p=16$~kPa: magnitude of the displacement (mm) in the deformed tissue and in the outermost, middle and innermost collagen shells (from left to right), seen from the outside (top) and from the inside (bottom). Deformations are drawn at their true scale and with the same color scale in all the plots.}
  \label{fig-artery-u}
\end{figure}

Figure~\ref{fig-artery-u} shows the magnitude of the displacement in the tissue and in the three
shells, from an outer and an inner point of view, drawn at their true scale. The largest
displacement, $41.9~\mu$m, i.e., $4.2\%$ of the inner radius, takes place at the inner wall,
between the crests of the innermost shell. The collagen layers carry the hoop stress and shield each
other: the innermost one, which stretches $1.8\%$, displaces $18.2~\mu$m, the middle one
$3.3~\mu$m, and the outermost one only $0.8~\mu$m. The pressure is transmitted to them through
the thin layer of matrix that lies between the lumen and the innermost shell, which is strongly
compressed: its volume decreases locally by up to $55\%$. The undulations of the innermost shell
are imprinted on the deformation of the inner wall, which shows circumferential bands of large
displacement separated by narrow bands where the crests of the shell, closer to the lumen,
restrain it, whereas the outer surface of the tissue barely moves. These features of the
response are captured with structure meshes that are completely independent of the tetrahedral
mesh of the tissue. Let us
note that the collagen layers are modeled here as linear elastic shells; the stiffening of
arteries with the progressive recruitment of wavy collagen fibers, which leads to larger
distensions at low pressures~\cite{holzapfel2000je}, would require a nonlinear constitutive model
of the layers.

\subsection{Lung with airway tree and visceral pleura}
\label{subs-ex-lung}

\begin{figure}[htbp!]
  \centering
  \includegraphics[width=0.55\textwidth]{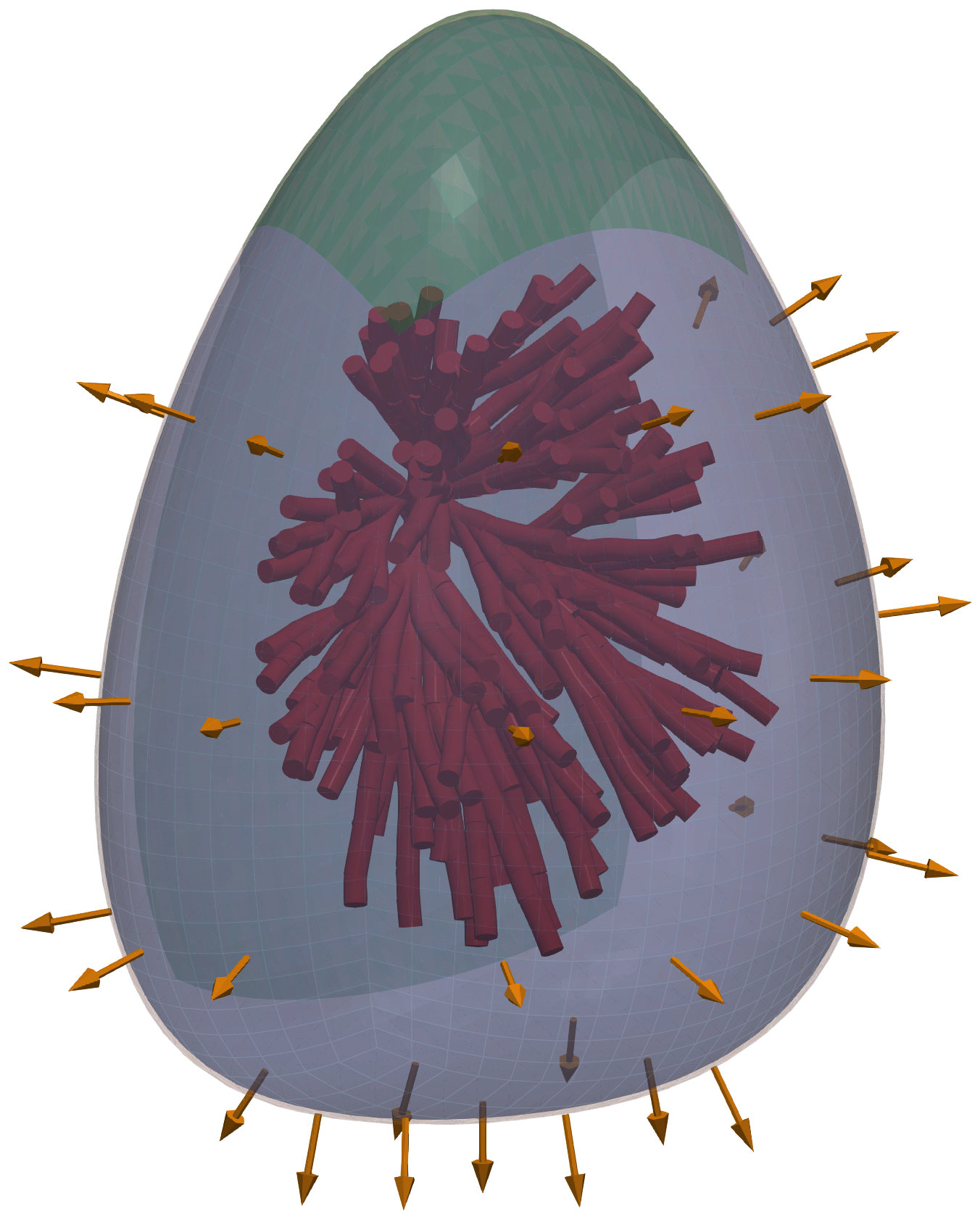}
  \caption{Lung with airway tree and visceral pleura: problem scheme. Reference configuration of
    the lung (translucent red), the airway tree ($1\,262$ rods, dark red) and the closed visceral
    pleura (translucent blue), seen from the front and the costal side. Arrows: suction on the
    surface of the lung (transpulmonary pressure). Green: supported parts of the surface, the
    mediastinal side (zero latero-medial displacement) and the apex (zero vertical
    displacement). The airways are drawn as tubes of circular cross-section of radius $0.2$~cm;
    the simulation uses the hollow cross-section described in the text.}
  \label{fig-lung-sketch}
\end{figure}

The last example illustrates the main practical advantage of the formulation: complex networks
of slender structures, \emph{of different kinds}, can be embedded in a soft solid undergoing large
deformations without meshing them in the solid. We consider a simplified model of a right lung
during an inspiration, with its airway tree, made of geometrically exact rods, and its
visceral pleura, made of shells (Figure~\ref{fig-lung-sketch}).

The lung is the image of a cube under an analytical mapping
that first maps the cube onto a ball and then deforms the ball smoothly into the shape of the
organ, with a base raised by the dome of the diaphragm, a tapered apex, a convex costal (lateral)
surface and a flatter mediastinal (medial) surface, where the hilum is. Its surface is smooth,
its dimensions are about $15$~cm in the antero-posterior direction ($E_1$), $10$~cm in the
latero-medial direction ($E_2$), and $19$~cm in the cranio-caudal direction ($E_3$), and its
volume is $1.39$~L, close to the volume of a human right lung at the end of a normal
expiration~\cite{west2012}. The parenchyma is modeled as a compressible neo-Hookean material
with $E_\Omega=5$~kPa and $\nu=0.3$, values commonly used in finite element models of the
respiratory motion of the lung~\cite{brock2005mp,werner2009mp} and of the order of the elastic
moduli measured in human lungs~\cite{laifook2000jap}. It is discretized with trilinear
hexahedra that follow the curved boundary of the lung (Table~\ref{tab-meshes}). Since the
hexahedra are curved, the points of the fibers of the structures are located in the solid mesh
by inverting the isoparametric map of the elements.

The human airway tree is a network of about $23$ generations
of airways whose diameter decreases from the trachea to the alveolar
ducts~\cite{weibel1963}. Here, a tree of conducting airways is grown from the hilum with a space
colonization algorithm~\cite{runions2007}, which fills an ellipsoid inscribed in the lung with an
organic, branched network of $1\,262$ geometrically exact rods with a total length of $631$~cm.
All the branches belong to a single body and share their nodes at the bifurcations. For
simplicity, all the airways have the same cross-section, representative of subsegmental
bronchi: a tube of outer radius $0.2$~cm and wall thickness $0.07$~cm, with a Young's modulus
$E_{\solid}=1$~MPa, within the range measured for human bronchial walls and their
cartilage~\cite{wang2011arxiv}. The coupling is integrated on circular fibers of radius $0.2$~cm
with $4$ points per cross-section. Since the tree is a network of short segments, $\ell$ is the
size of the region that it spans, $\ell=10$~cm.

The surface of the lung is covered by the visceral pleura, a thin membrane, a few tens of
micrometers thick, of elastin and collagen~\cite{lu2022fbb}. We model it as a closed shell of
thickness $50~\mu$m and Young's modulus $400$~kPa, of the order of the moduli measured for porcine
and bovine pleura~\cite{lu2022fbb}. Let us remark that the visceral pleura lies on the surface of
the lung and is therefore not, strictly speaking, an embedded structure. The present formulation
requires the fibers of the structure to lie inside the solid, so the pleura is idealized as a closed
surface placed about $1$~mm beneath the surface of the lung: the image, under the same mapping, of a
sphere slightly smaller than the ball. It is a single closed surface of geometrically exact shells,
discretized with $2\,400$ quadrilaterals (the images of the faces of a cube on the sphere, with
shared nodes along their seams), independently of the hexahedra of the lung, whose boundary faces it
does not match, and of the rods of the tree. Its mesh is generated by an external script and
imported, with the unit normals of the surface as directors. The pleura is coupled to the parenchyma
with $3$ fiber points across the thickness on each piece inside one element of the solid and
$\ell=25.3$~cm, the square root of its area.

The lung is inflated by the transpulmonary pressure, the difference between the
pressure in the alveoli and the pressure in the pleural space. During the inspiration the chest
wall and the diaphragm expand the thoracic cavity, the pleural pressure drops and the lung
expands. Here, the transpulmonary pressure increases by $1$~kPa, the
increase of a deep breath~\cite{west2012}, applied as a follower suction on the surface of the lung.
The load is applied linearly in $20$ steps.

\begin{figure}[htbp!]
  \centering
  \begin{subfigure}{0.32\textwidth}
    \centering
    \includegraphics[width=\linewidth]{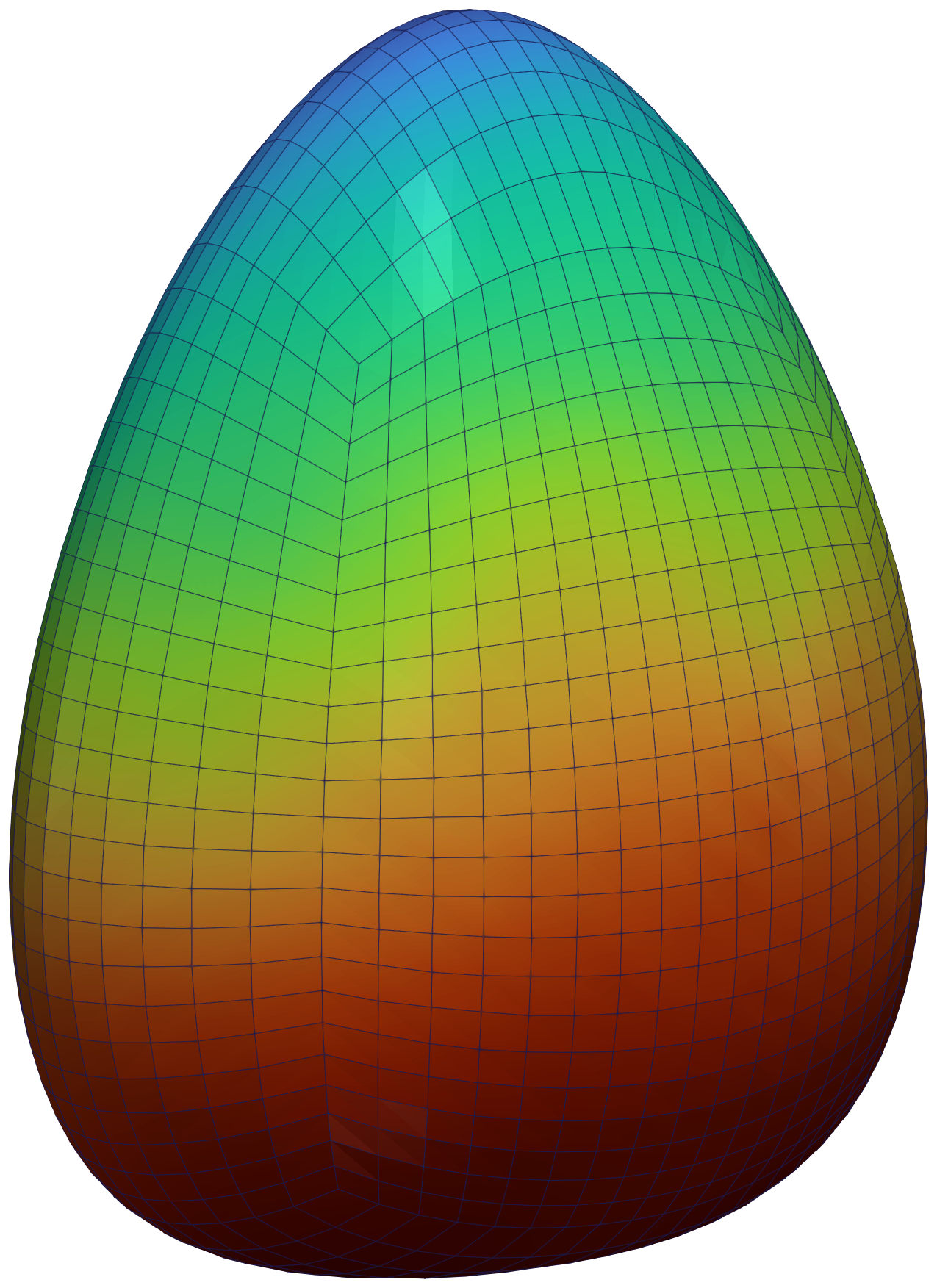}
  \end{subfigure}\hfill
  \begin{subfigure}{0.32\textwidth}
    \centering
    \includegraphics[width=\linewidth]{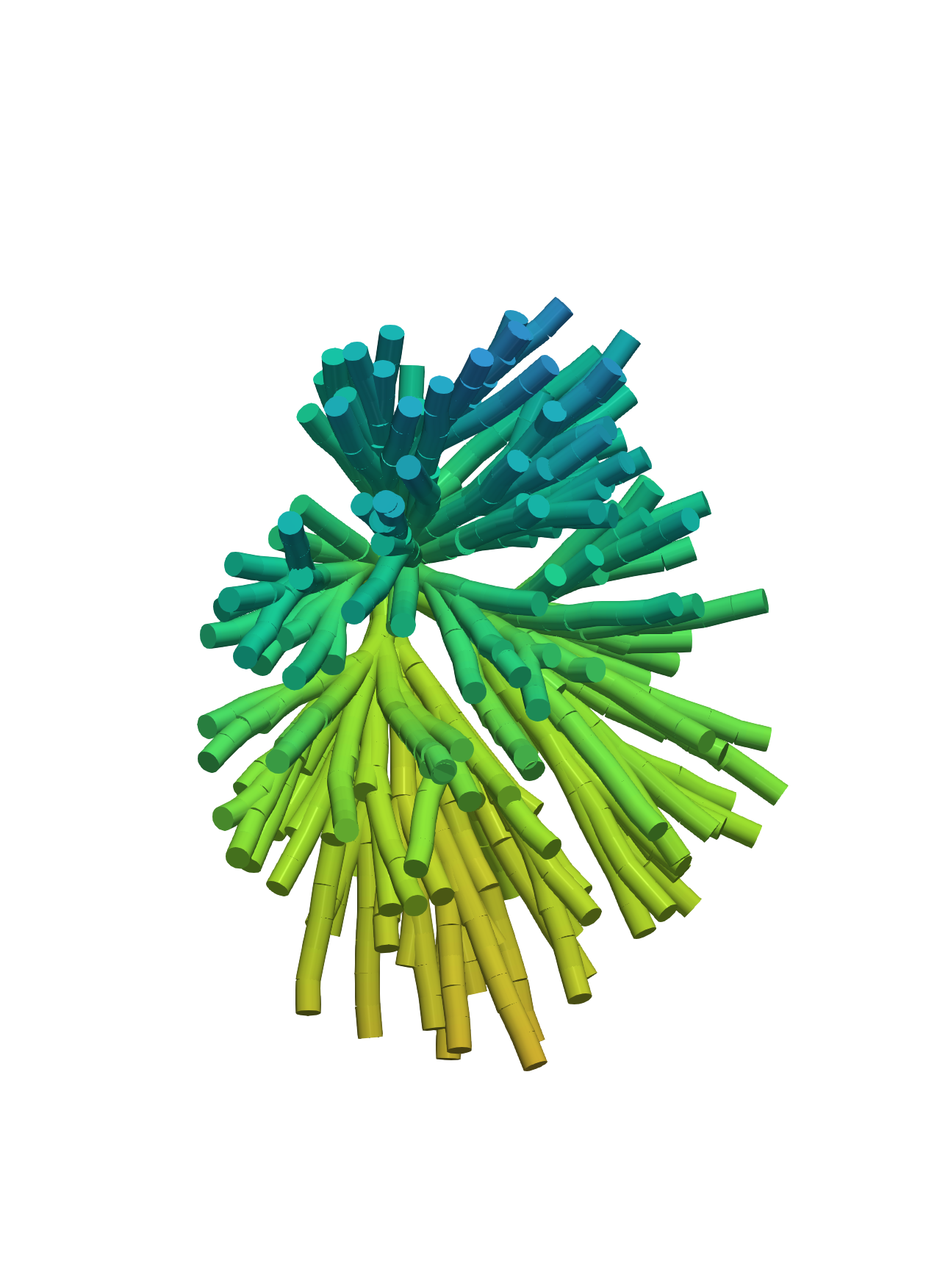}
  \end{subfigure}\hfill
  \begin{subfigure}{0.32\textwidth}
    \centering
    \includegraphics[width=\linewidth]{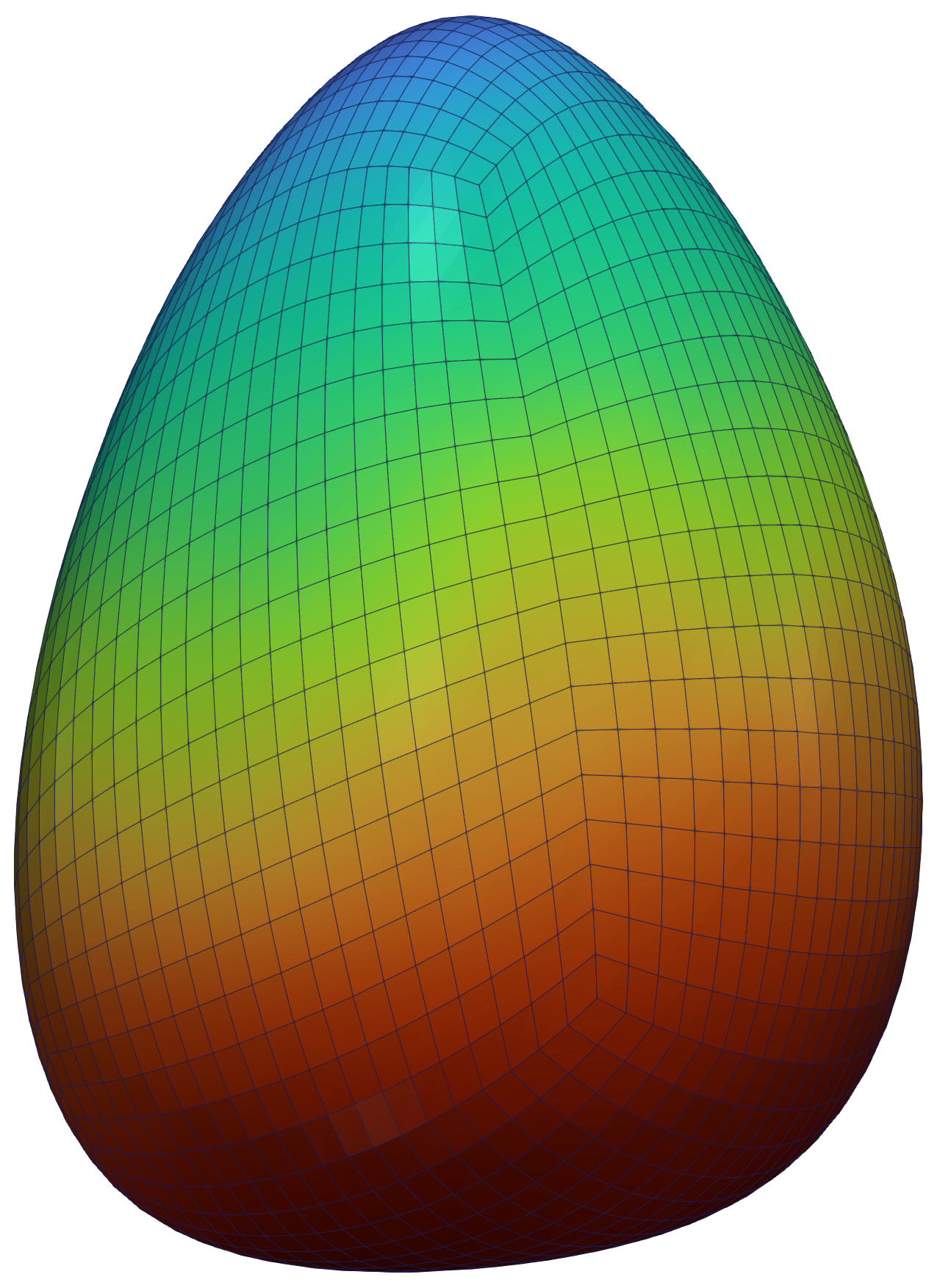}
  \end{subfigure}

  \vspace{2mm}

  \includegraphics[width=0.55\textwidth]{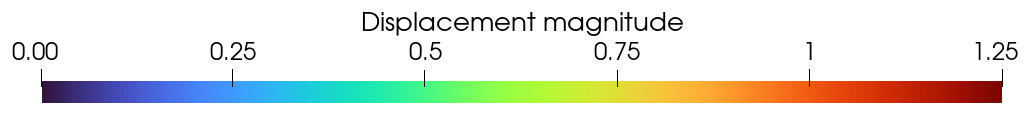}
  \caption{Lung with airway tree and visceral pleura, inspiration: magnitude of the
    displacement (cm) in the deformed lung (left), airway tree (center) and pleura (right), in
    the view of Figure~\ref{fig-lung-sketch} and with the same color scale. The airways are drawn
    as tubes of circular cross-section of radius $0.2$~cm; the simulation uses the hollow
    cross-section described in the text.}
  \label{fig-lung-deformed}
\end{figure}

Under this load, the volume of the lung increases from $1.39$ to $1.74$~L, and the parenchyma undergoes
large deformations: its maximum displacement is $1.25$~cm, at the base, which descends as the
diaphragm would. Figure~\ref{fig-lung-deformed} shows the deformed lung, airway tree and pleura
with the same color scale. The airways, whose maximum displacement is $0.79$~cm, bend, stretch and
rotate to follow the parenchyma, and the pleura, whose area increases by $16\%$, follows the
surface of the lung. For comparison, a conforming mesh of the lung that resolved the airways
with a few elements across their diameter would require millions of elements, and its
generation for such an intricate geometry would be a challenge in itself.

To assess the effect of the embedded structures, the same problem has been solved for the lung
alone and for the lung with the airway tree but without the pleura. Since the lung is loaded by
a pressure, the structures change its global response: under the same transpulmonary pressure,
the lung alone gains $0.50$~L, the lung with the tree $0.39$~L, and the complete model $0.35$~L.
The airway tree thus reduces the compliance of the lung by $22\%$, and the pleura reduces it by
a further $10\%$: although its membrane stiffness, $E t=0.02$~kPa\,m, is small, it is stretched
over the whole surface of the lung. The compliance of the lung alone, $0.50$~L/kPa, is of the order
of the compliance of a human lung~\cite{west2012}.

\begin{figure}[htbp!]
  \centering
  \begin{subfigure}{0.4\textwidth}
    \centering
    \includegraphics[width=\linewidth]{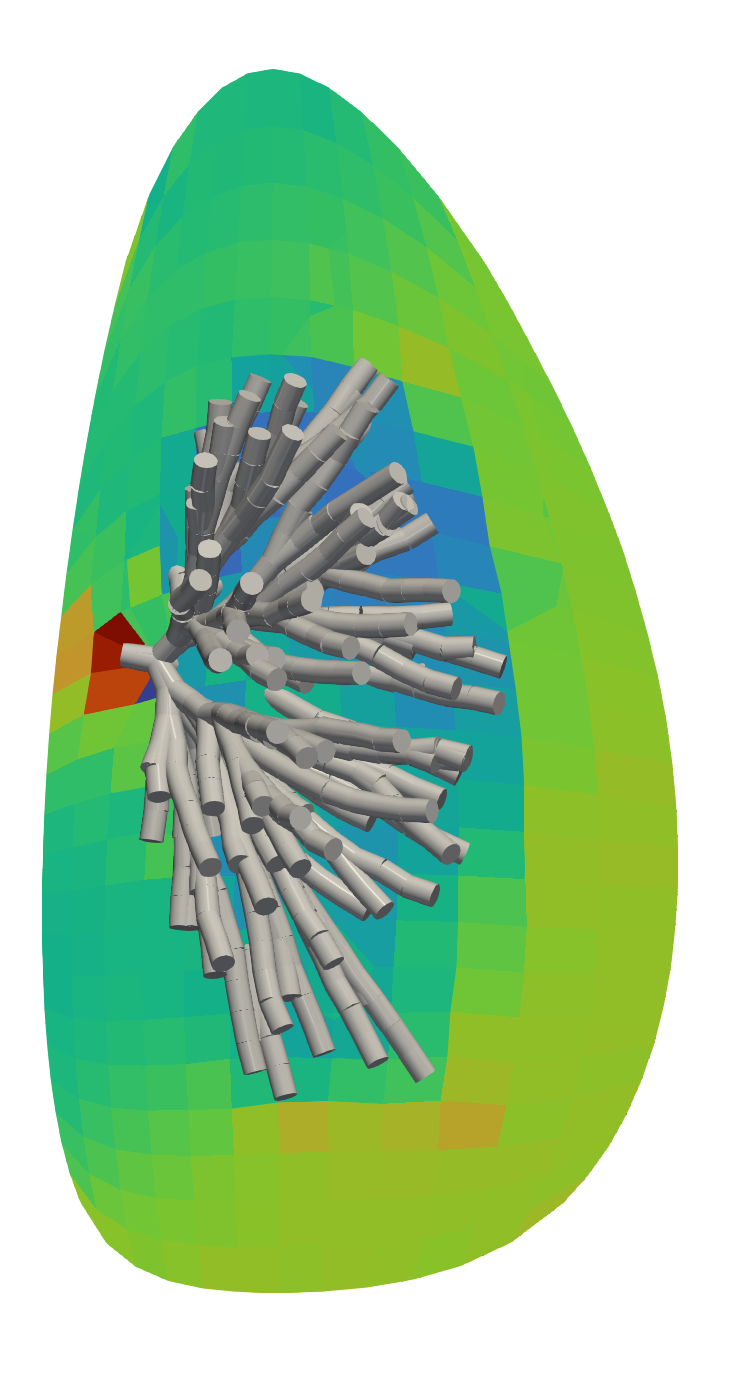}
  \end{subfigure}\hspace{8mm}
  \begin{subfigure}{0.4\textwidth}
    \centering
    \includegraphics[width=\linewidth]{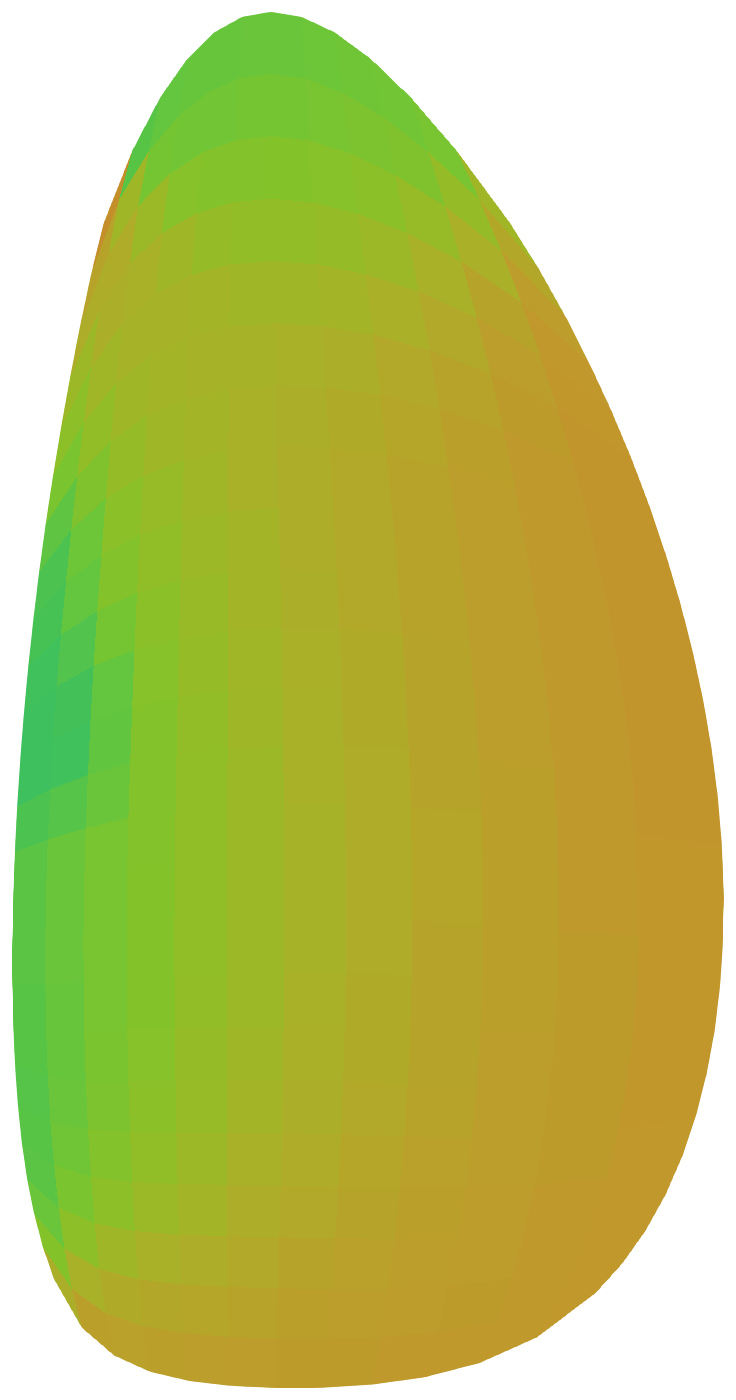}
  \end{subfigure}

  \vspace{2mm}

  \includegraphics[width=0.55\textwidth]{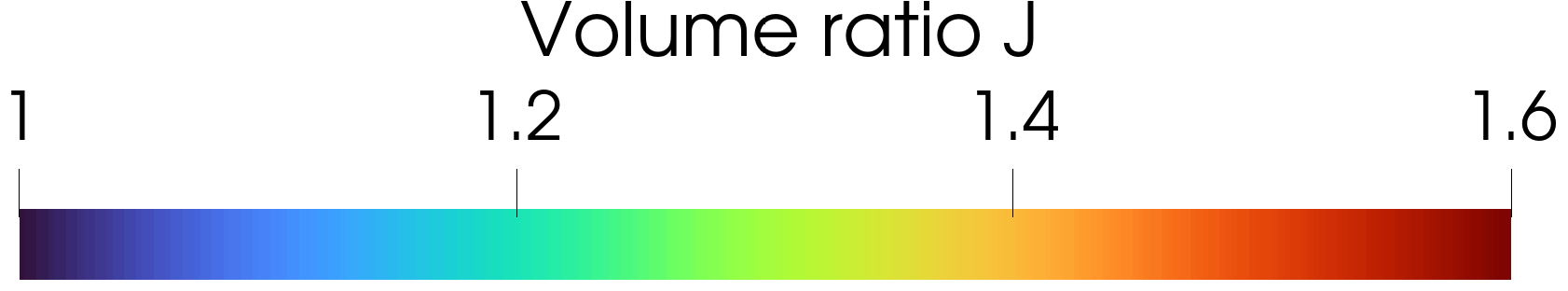}
  \caption{Lung with airway tree and visceral pleura, inspiration: local volume ratio
    $J=\det F$ of the parenchyma on the deformed lung cut by the plane $x_1=0$ (posterior half),
    with the embedded structures (left, with the deformed airway tree) and for the lung alone
    (right), with the same color scale. The airways are drawn as tubes of circular cross-section
    of radius $0.2$~cm; the simulation uses the hollow cross-section described in the text.}
  \label{fig-lung-J}
\end{figure}

The structures also modify the local deformation of the parenchyma. Figure~\ref{fig-lung-J} shows
the local volume ratio $J=\det F$ on a section of the lung. In the lung alone, the expansion
varies smoothly over the section. With the embedded structures, the parenchyma within
$0.7$~cm of the airways expands with a mean volume ratio of $1.19$, against $1.36$ in the lung
alone, i.e., $47\%$ less volume increase, and it is distorted, with maximum principal stretches
up to $1.26$, against $1.16$. Far from the airways, more than $3$~cm away, the volume increase is
only $18\%$ smaller ($J=1.29$ against $1.35$), and most of this reduction is due to the pleura:
with the tree alone it is $6\%$. The airways therefore restrain the expansion of the tissue that
surrounds them, an effect that results from the combination of a branched network of more than a
thousand stiff, slender structures with a soft solid, and that is captured here without any
compatibility requirement between the meshes.

The only exception to the smooth distribution of $J$ is the patch of four hexahedra next to the
root of the main bronchus (red in Figure~\ref{fig-lung-J}), where $J$ reaches $1.57$ and the
principal stretch $1.66$, against $J\approx1.25$ there in the lung alone. It is a local
discretization effect, not a physical one, of the second kind described in
Section~\ref{subs-discrete-analysis}. The first generations of the tree branch close to the
root: about fifty rods start within $1.5$~cm of it, i.e., within two hexahedra of the solid, so
that, there, the airway mesh is much finer than the solid one and the few hexahedra around the
root cannot follow all the branches. The solid next to the root does not follow the airways: one
of its nodes moves $0.84$~cm in the latero-medial direction, while the airways within $1$~cm of the
root move less than $0.2$~cm. The patch does not depend on the boundary condition of the root: it is
the same when its displacement is prescribed or when it is only held in the antero-posterior
direction. Elsewhere, the solid resolves the deformation induced by the tree, and the maximum stretch
quoted above excludes the $1$~cm around the root.

\section{Summary and conclusions}
\label{sec-summary}
We have extended to finite deformations the framework for embedding structures in continua
introduced in~\cite{portillo2026cmame}. The formulation couples a hyperelastic solid with
geometrically exact beams and shells, which may be arbitrarily oriented, curved, branched, and
discretized with meshes that are completely independent of the mesh of the solid. As in the
linear theory, the compatibility between the bodies is not imposed pointwise but in the sense of
a structural inner product of $H^1$ type.

The key observation of this work is that the tangent spaces of the configuration manifolds of
nonlinear beams and shells have exactly the structure of the spaces of generalized displacements
of their linear counterparts, with the reference fiber vectors replaced by the current ones. This
identifies the correct space of multipliers in the nonlinear regime: fields of forces and moments
built with the current fibers. Combined with an inner product computed on the deformed
configuration of the structure, it yields a formulation with the following properties:
\begin{itemize}
\item The coupled problem is the stationarity condition of a single Lagrangian that depends only on
  the current state. Hence, the constraint is satisfied exactly at every load level, the
  solution does not depend on the loading path or on the size of the load steps, and no drift
  accumulates.
\item The coupling is objective. As a consequence, at every converged solution, the forces and
  moments that the solid and the structure exert on each other have zero resultant force and
  moment, even under large rotations.
\item In the reference configuration, and for small deformations, the formulation reduces to the
  linear one of~\cite{portillo2026cmame}.
\item The linearized problems solved by Newton's method have, as their leading part, the coupling
  form of the linear problem with the current configuration as reference. Their stability follows
  from the same inf-sup argument as in the linear case, with a perturbation that depends only on
  the size of the gap between the deformation of the solid and the rigid-fiber kinematics of the
  structure, and not on the size of the load steps or of the rotations.
\end{itemize}

From the computational point of view, the method retains the simplicity of the linear one. The
deformation of the solid is evaluated at fixed reference points, so the search of the solid
elements that contain the fibers is performed only once, regardless of the magnitude of the
deformation. No conforming meshes, no projections between surfaces, and no
contact searches are needed.

The numerical examples confirm these properties. For the benchmarks of the linear case, beams and
shells embedded in prisms reproduce the results of the linear formulation, and the rotational
multipliers transmit the torsion of the solid to a beam whose axis does not move. A cut M\"obius
band reinforced by a stiff shell is opened up with displacements three times its radius, and three
wavy shells embedded in a soft arterial wall imprint their undulations on its deformation under
pressure. The lung example shows the potential of the approach: an airway tree of more than a
thousand rods with an intricate, organic geometry, and a closed pleura made of shells, are embedded
in a curved, soft solid inflated by the transpulmonary pressure, with about fifty-five thousand
unknowns. The simulation shows how the airways and the pleura reduce the compliance of the lung, and
how the airways restrain the expansion of the parenchyma that surrounds them, effects that result
from the interaction of individual structural members with the solid and are therefore inaccessible
to homogenized models.

These features make the method attractive in many fields where slender, stiff structures are
embedded in soft or deformable matrices undergoing large deformations: biomechanics (airways,
blood vessels, collagen fibers and lamellae in arteries and intervertebral discs, tendons,
nerves, and implanted stents and electrodes), soft robotics and reinforced elastomers (fiber
reinforced actuators, cords in tires and hoses), plant and soil mechanics (root systems and soil
reinforcement), composite and architected materials (fibers, textiles, and lattices in polymeric
matrices), and civil and geotechnical engineering (rebars, anchors, piles, and geotextiles). In
all of them, the possibility of modifying, adding, or removing structural members without
remeshing the matrix is also very convenient for design and optimization.

Several extensions remain open. The stability condition of the linearized problems involves the
size of the gap, and a sharper analysis, as well as error estimates for the discrete problem,
would be valuable. Interfaces that allow for sliding, debonding, or damage between the structure
and the matrix, inelastic structural models, dynamics, and other reduced models such as
membranes and cables fit naturally in the framework. Finally, the coupling terms are local and
embarrassingly parallel, which makes the method well suited for large networks of structures.

\section*{Acknowledgements}
The authors would like to acknowledge the financial support from Ansys, Inc. (now Synopsys)
and the Spanish Ministry of Science and Innovation under grant
PID2025-174275NB-I00.

\section*{Declaration of competing interest}

The authors declare that they have no known competing financial interests or personal
relationships that could have appeared to influence the work reported in this paper.

\section*{CRediT authorship contribution statement}

\textbf{David Portillo:} Conceptualization, Methodology, Software, Formal analysis, Validation,
Investigation, Visualization, Funding acquisition, Writing -- original draft, Writing -- review \&
editing.
\textbf{Ignacio Romero:} Conceptualization, Methodology, Software, Formal analysis,
Investigation, Funding acquisition, Writing -- review \&
editing.

\section*{Data availability}

Data will be made available on request.

\section*{Declaration of generative AI and AI-assisted technologies in the manuscript preparation process}

During the preparation of this work, the authors used Claude (Anthropic), through the Claude Code
interface, in order to improve the language and readability of the manuscript, to assist with
its \LaTeX{} preparation, and to assist in writing and debugging the code used for the numerical
implementation, the numerical examples and the post-processing of the results. After using this
tool, the authors reviewed and edited the content as needed and take full responsibility for the
content of the publication.

\appendix

\section{Stability of the linearized problems}
\label{app-proof}

Throughout this appendix, the iterate is fixed and we drop the superscript $j$. For
$(\eta,\zeta)\in M$ we write $U\defined\gen{\eta}{\zeta}_{\Lambda}=\eta+\zeta\times w$ for the
associated multiplier field, where $w\defined\Lambda*\Xi$ is the current fiber vector, which is
linear in $\Xi$ and satisfies $|w|=|\Xi|$. We write $\partial_i\defined\partial/\partial\vartheta^i$,
$|\partial V|^2\defined\sum_{i=1}^3|\partial_iV|^2$ for the gradient with respect to all the
coordinates of $\base\times\fiber$, and $\partial_\sigma$ for the gradient with respect to the base
coordinates, as in Proposition~\ref{prop-nl-stability}. Finally,
\begin{equation*}
  p(\eta,\zeta)^2\defined|\eta|^2+\ell^2|\partial_\sigma\eta|^2+\ell^2|\zeta|^2+\ell^2\rho^2|\partial_\sigma\zeta|^2
\end{equation*}
is the integrand of the norm~\eqref{eq-Y-norm}, so that
$\|(\eta,\zeta)\|_Y^2=\int_{\tilde\base}p(\eta,\zeta)^2\,\dC$. Since $\Xi$ is measured from the
centroid of the fiber, $\int_{\fiber}w\,\dF=0$, and the integrals over the fiber of the products of
a field independent of $\xi$ and a field linear in $\Xi$ vanish. Moreover, by the Cauchy--Schwarz
inequality, $\int_{\fiber}|\Xi|\,\dF\le\rho|\fiber|$.

\subsection{Auxiliary results}
\label{app-lemmas}

The first lemma replaces the trace theorems of methods that couple the solid with the structure
on a lower-dimensional manifold: the solid enters the coupling only through its composition with
the embedding, which is bounded in $H^1$.

\begin{lemma}
  \label{lem-composition}
  Let the embedding $\Emb$ be bi-Lipschitz, with $|\partial\Emb|\le L_{\Emb}$ and $J\ge J_{min}>0$
  on $\tilde\base\times\fiber$. Then, for all $v\in X$,
  \begin{equation*}
    \int_{\tilde\base}\int_{\fiber}\left(|v\circ\Emb|^2+\ell^2|\partial(v\circ\Emb)|^2\right)\dF\,\dC
    \le C_{\Emb}^2\,\|v\|_X^2\ ,
    \qquad
    C_{\Emb}^2\defined\frac{\max(1,L_{\Emb}^2)}{J_{min}}\max\left(1,\frac{\ell^2}{\ell_\Omega^2}\right),
  \end{equation*}
  where $\ell_\Omega$ is the length employed in the norm~\eqref{eq-inner-linearized} of the solid.
\end{lemma}

\begin{proof}
  The composition of an $H^1$ function with a bi-Lipschitz map is in $H^1$, and the chain rule
  gives $\partial_i(v\circ\Emb)=(Dv\circ\Emb)\,\partial_i\Emb$, so
  $|\partial(v\circ\Emb)|\le L_{\Emb}|Dv\circ\Emb|$. For every integrable $f\ge0$ on
  $\tilde\solid$, the change of variables~\eqref{eq-jacobian} gives
  $\int_{\tilde\base}\int_{\fiber}f\circ\Emb\,\dF\,\dC=\int_{\tilde\solid}f\,J^{-1}\circ\Pi\,\dV\le
  J_{min}^{-1}\int_{\Omega}f\,\dV$. Applying it to $f=|v|^2+\ell^2L_{\Emb}^2|Dv|^2$ and
  comparing with~\eqref{eq-inner-linearized} gives the result.
\end{proof}

The second lemma shows that, on the multipliers, the structural norm in the current configuration
is equivalent to the norm~\eqref{eq-Y-norm}, with constants proportional to $|\fiber|$ and
independent of $\ell$.

\begin{lemma}
  \label{lem-norm-equivalence}
  Let the configuration $\gen{r}{\Lambda}$ satisfy the hypotheses of
  Proposition~\ref{prop-nl-stability}. Then, for all $(\eta,\zeta)\in M$,
  \begin{equation*}
    |||U|||_{\Lambda}^2\ge c_1\|(\eta,\zeta)\|_Y^2\ ,
    \qquad
    c_1\defined j_{min}\min(1,\lambda_{max}^{-1})\,\frac{i_{min}}{2\rho^2}\ ,
  \end{equation*}
  and, if $\ell\ge\rho$,
  \begin{equation*}
    |||U|||_{\Lambda}^2\le C_0\|(\eta,\zeta)\|_Y^2\ ,
    \qquad
    C_0\defined j_{max}\max(1,\lambda_{min}^{-1})\,(m+2)\,|\fiber|\ .
  \end{equation*}
\end{lemma}

\begin{proof}
  We compare first the current metric with a fixed one. Writing the gradient~\eqref{eq-Dk} in
  coordinates, $D_{\Lambda}U\cdot D_{\Lambda}U=a^{il}\,\partial_iU\cdot\partial_lU$, where
  $a^{il}=a^i\cdot a^l$ is the inverse of the metric. By (i), the eigenvalues of $a^{il}$ lie in
  $[\lambda_{max}^{-1},\lambda_{min}^{-1}]$ and $j_{min}\le j_\Lambda\le j_{max}$, so
  \begin{equation}
    \label{eq-app-metric}
    j_{min}\min(1,\lambda_{max}^{-1})\,N(U)
    \le|||U|||_{\Lambda}^2\le
    j_{max}\max(1,\lambda_{min}^{-1})\,N(U)\ ,
    \quad
    N(U)\defined\int_{\tilde\base}\int_{\fiber}\left(|U|^2+\ell^2|\partial U|^2\right)\dF\,\dC\ .
  \end{equation}

  Next, we integrate over the fiber. For every unit vector $a\in R_\Lambda$, (iii) gives
  $i_{min}\le\int_{\fiber}|a\times w|^2\dF\le\int_{\fiber}|\Xi|^2\dF=\rho^2|\fiber|$. Since
  $\zeta=P_\Lambda\zeta$, (iii) gives
  \begin{equation}
    \label{eq-app-a}
    \int_{\fiber}|U|^2\,\dF=|\fiber|\,|\eta|^2+\int_{\fiber}|\zeta\times w|^2\,\dF
    \ge|\fiber|\,|\eta|^2+i_{min}|\zeta|^2\ .
  \end{equation}
  The derivatives of $U$ with respect to the fiber coordinates are
  $\partial_{\xi^i}U=\zeta\times(\Lambda*E_i)$, which are independent of $\xi$, so, again by (iii),
  \begin{equation}
    \label{eq-app-b}
    \int_{\fiber}\sum_{i=1}^m|\partial_{\xi^i}U|^2\,\dF\ge|\fiber|\,|\zeta|^2\ .
  \end{equation}
  The derivatives with respect to the base coordinates are $\partial_\sigma U=\partial_\sigma\eta+B$,
  with $B\defined\partial_\sigma\zeta\times w+\zeta\times\partial_\sigma w$ linear in $\Xi$, and hence
  $\int_{\fiber}|\partial_\sigma U|^2\dF=|\fiber|\,|\partial_\sigma\eta|^2+\int_{\fiber}|B|^2\dF$.
  Using $|a+b|^2\ge\frac12|a|^2-|b|^2$, (ii), and (iii),
  \begin{equation*}
    \int_{\fiber}|B|^2\,\dF \ge
    \frac12\int_{\fiber}|\partial_\sigma\zeta\times w|^2\dF
    - \kappa^2\rho^2|\fiber|\,|\zeta|^2
    \ge
    \frac{i_{min}}2|P_\Lambda\partial_\sigma\zeta|^2
    - \kappa^2\rho^2|\fiber|\,|\zeta|^2\ .
  \end{equation*}
  Differentiating $\zeta=P_\Lambda\zeta$ gives $(I-P_\Lambda)\partial_\sigma\zeta=(\partial_\sigma
  P_\Lambda)\zeta$, so, by (ii),
  $|P_\Lambda\partial_\sigma\zeta|^2\ge|\partial_\sigma\zeta|^2-\kappa^2|\zeta|^2$, and, since
  $i_{min}\le\rho^2|\fiber|$,
  \begin{equation}
    \label{eq-app-c}
    \int_{\fiber}|\partial_\sigma U|^2\,\dF \ge
    |\fiber|\,|\partial_\sigma\eta|^2+\frac{i_{min}}2|\partial_\sigma\zeta|^2
    - \frac32\kappa^2\rho^2|\fiber|\,|\zeta|^2\ .
  \end{equation}
  Adding~\eqref{eq-app-a}, $\ell^2$ times~\eqref{eq-app-b}, and $\ell^2$ times~\eqref{eq-app-c}, and
  using $\kappa^2\rho^2\le\frac13$,
  \begin{equation*}
    \int_{\fiber}
    \left( |U|^2 + \ell^2|\partial U|^2 \right)\dF
    \ge
    |\fiber|\left(|\eta|^2+\ell^2|\partial_\sigma\eta|^2\right)
    + \left(i_{min}+\frac{\ell^2}2|\fiber|\right)|\zeta|^2
    + \frac{\ell^2 i_{min}}2|\partial_\sigma\zeta|^2\ .
  \end{equation*}
  Since $i_{min}\le\rho^2|\fiber|$, each coefficient is bounded from below by $i_{min}/(2\rho^2)$
  times the corresponding coefficient of $p(\eta,\zeta)^2$. Integrating over the base and
  using~\eqref{eq-app-metric} gives the lower bound.

  For the upper bound, the same decompositions give
  $\int_{\fiber}|U|^2\dF\le|\fiber|(|\eta|^2+\rho^2|\zeta|^2)$,
  $\int_{\fiber}\sum_i|\partial_{\xi^i}U|^2\dF\le m|\fiber||\zeta|^2$, since $|\Lambda*E_i|=1$, and,
  by (ii), $|B|^2\le2(|\partial_\sigma\zeta|^2+\kappa^2|\zeta|^2)|\Xi|^2$, so that
  \begin{equation*}
    \int_{\fiber}\left(|U|^2+\ell^2|\partial U|^2\right)\dF
    \le|\fiber|\left(|\eta|^2+\ell^2|\partial_\sigma\eta|^2
      +\left(\rho^2+2\kappa^2\rho^2\ell^2+m\ell^2\right)|\zeta|^2
      +2\ell^2\rho^2|\partial_\sigma\zeta|^2\right) .
  \end{equation*}
  With $\rho\le\ell$ and $\kappa^2\rho^2\le\frac13$, the right-hand side is bounded by
  $(m+2)|\fiber|\,p(\eta,\zeta)^2$, and~\eqref{eq-app-metric} gives the upper bound.
\end{proof}

The third lemma bounds the terms of the coupling form~\eqref{eq-newton-forms} that are
proportional to the gap.

\begin{lemma}
  \label{lem-gap-terms}
  Let the configuration $\gen{r}{\Lambda}$ satisfy the hypotheses of
  Proposition~\ref{prop-nl-stability}, let $\ell\ge\rho$, and let $g\in[W^{1,\infty}(\tilde\base\times\fiber)]^3$.
  Then, for all $(\eta,\zeta)\in M$ and all $\gen{\Gamma}{\beta}_\Lambda\in Y_\Lambda$,
  \begin{equation*}
    \left|\structinner{\delta_\beta U}{g}_{\Lambda}\right|
    +\left|\mathcal{I}_{\Lambda}(U,g)[\Gamma,\beta]\right|
    \le C_g\,\|g\|_\ell\,\|(\Gamma,\beta)\|_Y\,\|(\eta,\zeta)\|_Y\ ,
  \end{equation*}
  where $C_g$ is proportional to $|\fiber|$ and depends only on $j_{max}$, $\lambda_{min}$,
  $\lambda_{max}$, and $m$.
\end{lemma}

\begin{proof}
  We use $|D_\Lambda V\cdot D_\Lambda W|\le\lambda_{min}^{-1}|\partial V||\partial W|$, which
  follows from (i), and the following bounds, all of which hold because $\rho\le\ell$:
  $|\eta|$, $\ell|\partial_\sigma\eta|$, $\ell|\zeta|$, $\rho|\zeta|$, and $\ell\rho|\partial_\sigma\zeta|$
  are bounded by $p(\eta,\zeta)$, and similarly for $(\Gamma,\beta)$. Moreover,
  $\rho\|g\|_{L^\infty}\le\ell^2\|g\|_\ell$ and $\|Dg\|_{L^\infty}\le\|g\|_\ell$.

  By~\eqref{eq-multiplier-variation} with $\mu=\zeta$, the variation of the multiplier field is
  $\delta_\beta U=\zeta\times(\beta\times w)$ for beams and $\delta_\beta U=\beta\times(\zeta\times w)$
  for shells. In both cases, by (ii) and $|\Lambda*E_i|=1$,
  \begin{equation*}
    |\delta_\beta U|\le|\zeta||\beta||\Xi|\ ,
    \quad
    |\partial_\sigma\delta_\beta U|\le\left(|\partial_\sigma\zeta||\beta|+|\zeta||\partial_\sigma\beta|
      +\kappa|\zeta||\beta|\right)|\Xi|\ ,
    \quad
    |\partial_{\xi^i}\delta_\beta U|\le|\zeta||\beta|\ ,
  \end{equation*}
  and $|\partial\,\delta_\beta U|\le|\partial_\sigma\delta_\beta U|+\sqrt m\,|\zeta||\beta|$. Hence,
  integrating over the fiber,
  \begin{equation*}
    \begin{split}
    \left|\structinner{\delta_\beta U}{g}_{\Lambda}\right|
    &\le j_{max}\int_{\tilde\base}\int_{\fiber}\left(|\delta_\beta U|\,|g|
      +\lambda_{min}^{-1}\ell^2|\partial\,\delta_\beta U|\,|Dg|\right)\dF\,\dC
    \\
    &\le j_{max}|\fiber|\int_{\tilde\base}\Big(\rho\|g\|_{L^\infty}|\zeta||\beta|
      +\lambda_{min}^{-1}\|Dg\|_{L^\infty}\ell^2\big(\rho|\partial_\sigma\zeta||\beta|
      +\rho|\zeta||\partial_\sigma\beta|+(\kappa\rho+\sqrt m)|\zeta||\beta|\big)\Big)\dC
    \\
    &\le j_{max}|\fiber|\left(1+\lambda_{min}^{-1}(2+\kappa\rho+\sqrt m)\right)\|g\|_\ell
      \int_{\tilde\base}p(\Gamma,\beta)\,p(\eta,\zeta)\,\dC\ ,
    \end{split}
  \end{equation*}
  where we have written $\ell^2\rho|\partial_\sigma\zeta||\beta|=(\ell\rho|\partial_\sigma\zeta|)(\ell|\beta|)$, and
  similarly for the other products.

  For the second term, we use~\eqref{eq-inner-variation}. The convected
  basis~\eqref{eq-convected} consists of the vectors $\partial_\sigma r$ and $\Lambda*E_i$, and its
  variations in the direction $\gen{\Gamma}{\beta}_{\Lambda}$ are $\partial_\sigma\Gamma$ and
  $\beta\times(\Lambda*E_i)$, respectively, so $|\delta a_i|\le|\partial_\sigma\Gamma|+|\beta|$. Since
  $\delta j_{\Lambda}=j_{\Lambda}a^i\cdot\delta a_i$ and
  $\delta a^{il}=-a^{im}a^{ln}(a_m\cdot\delta a_n+a_n\cdot\delta a_m)$, (i) implies that
  $|\delta j_{\Lambda}|$ and $|\delta(j_{\Lambda}a^{il})|$ are bounded by
  $C_2(|\partial_\sigma\Gamma|+|\beta|)$, with $C_2$ dependent only on $j_{max}$, $\lambda_{min}$, and
  $\lambda_{max}$. These variations do not depend on $\xi$, and the decompositions of the proof of
  Lemma~\ref{lem-norm-equivalence} give
  $\int_{\fiber}|U|\dF\le|\fiber|(|\eta|+\rho|\zeta|)$ and
  $\int_{\fiber}|\partial U|\dF\le|\fiber|(|\partial_\sigma\eta|+\rho|\partial_\sigma\zeta|+(\kappa\rho+\sqrt m)|\zeta|)$.
  Therefore,
  \begin{equation*}
    \begin{split}
    \left|\mathcal{I}_{\Lambda}(U,g)[\Gamma,\beta]\right|
    &\le C_2\int_{\tilde\base}\int_{\fiber}\left(|\partial_\sigma\Gamma|+|\beta|\right)
    \left(|U|\,|g|+\ell^2|\partial U|\,|Dg|\right)\dF\,\dC
    \\
    &\le C_2|\fiber|\int_{\tilde\base}\Big(\frac{\|g\|_{L^\infty}}{\ell}
      \big(\ell|\partial_\sigma\Gamma|+\ell|\beta|\big)\big(|\eta|+\rho|\zeta|\big)
    \\
    &\qquad+\|Dg\|_{L^\infty}\big(\ell|\partial_\sigma\Gamma|+\ell|\beta|\big)
      \big(\ell|\partial_\sigma\eta|+\ell\rho|\partial_\sigma\zeta|+(\kappa\rho+\sqrt m)\ell|\zeta|\big)\Big)\dC
    \\
    &\le 2C_2|\fiber|\left(4+\kappa\rho+\sqrt m\right)\|g\|_\ell
      \int_{\tilde\base}p(\Gamma,\beta)\,p(\eta,\zeta)\,\dC\ .
    \end{split}
  \end{equation*}
  Adding both bounds, using $\kappa\rho\le1/\sqrt3$ and the Cauchy--Schwarz inequality on the base,
  $\int_{\tilde\base}p(\Gamma,\beta)\,p(\eta,\zeta)\,\dC\le\|(\Gamma,\beta)\|_Y\|(\eta,\zeta)\|_Y$,
  gives the result.
\end{proof}

\subsection{Proof of Proposition~\ref{prop-nl-stability}}
\label{app-proof-main}

Multipliers and variations of the structure are described with the same fields, and both take
their values in $R_\Lambda$, so we can choose $v=0$, $\Gamma=\eta$, and $\beta=\zeta$. With this
choice, the denominator of~\eqref{eq-nl-infsup} equals $\|(\eta,\zeta)\|_Y$ and, by the
definition~\eqref{eq-newton-forms},
\begin{equation*}
  b(0,\eta,\zeta;\eta,\zeta) = |||U|||_{\Lambda}^2
  + \structinner{\delta_\zeta U}{g}_{\Lambda}
  + \mathcal{I}_{\Lambda}(U,g)[\eta,\zeta]
  \ge\left(c_1-C_g\|g\|_{\ell}\right)\|(\eta,\zeta)\|_Y^2\ ,
\end{equation*}
by Lemmas~\ref{lem-norm-equivalence} and~\ref{lem-gap-terms}. Dividing by
$\|(0,\eta,\zeta)\|=\|(\eta,\zeta)\|_Y$ gives~\eqref{eq-nl-infsup} with $c=c_1$ and $C=C_g$, which
have the properties stated. For a straight beam or a flat shell in the reference configuration,
$\kappa=0$ and $j_{min}=\lambda_{max}=1$, and $c_1$ is the inf-sup constant of the linear problem
of Section~\ref{subs-linear-coupling} (Corollary~\ref{cor-linear}).

For the well-posedness, the form $b$ is continuous on $(X\times Y_\Lambda)\times M$: by the
Cauchy--Schwarz inequality for $\structinner{\cdot}{\cdot}_\Lambda$, \eqref{eq-app-metric},
and Lemmas~\ref{lem-composition}--\ref{lem-gap-terms},
\begin{equation*}
  |b(v,\Gamma,\beta;\eta,\zeta)|\le
  \left(C_0\|(\Gamma,\beta)\|_Y+\left(j_{max}\max(1,\lambda_{min}^{-1})\right)^{1/2}C_0^{1/2}C_{\Emb}\|v\|_X
    +C_g\|g\|_\ell\|(\Gamma,\beta)\|_Y\right)\|(\eta,\zeta)\|_Y\ ,
\end{equation*}
where the variation of the structure $\gen{\Gamma}{\beta}_\Lambda$ has been bounded as the
multiplier field in Lemma~\ref{lem-norm-equivalence}. If $c-C\|g\|_{\ell}>0$ and $a$ is continuous
and elliptic in $\ker b$, the theory of mixed problems~\cite{brezzi1991tn} gives the existence and
uniqueness of the solution of~\eqref{eq-newton} and its continuous dependence on the data. \qed

\subsection{The linear problem}
\label{app-linear}

The well-posedness of the linear embedded problem of Section~\ref{subs-linear-coupling} follows
from the same lemmas, with the multipliers $\eta+\zeta\times\Xi$ built with the reference fiber
vectors. Then $w=\Xi$, the gradient is~\eqref{eq-general-grad}, $j=\lambda_{min}=\lambda_{max}=1$,
$\kappa=0$, the projection $P$ onto the admissible rotations is constant, and the gap terms are
absent.

\begin{corollary}
  \label{cor-linear}
  Let $a_{LE}$ be continuous and coercive on $X$, with constant $\alpha_{LE}>0$, let $a_{ST}$ be
  continuous and positive semidefinite on $Y$, let $\ell\ge\rho$, and let the embedding be
  bi-Lipschitz. Then problem~\eqref{eq-saddle} satisfies the inf-sup condition with constant
  $c_1=i_{min}/(2\rho^2)$, and the form $a=a_{LE}+a_{ST}$ is elliptic in the kernel of the
  coupling form,
  \begin{equation*}
    a(u,\Sigma,\Theta;u,\Sigma,\Theta)\ge
    \frac{\alpha_{LE}}{1+C_{\Emb}^2/c_1}\left(\|u\|_X^2+\|(\Sigma,\theta)\|_Y^2\right)
    \qquad\text{for all }(u,\Sigma,\Theta)\in\ker b\ ,
  \end{equation*}
  so the problem is well-posed. The same holds, with the same constants, for conforming
  discretizations $X_h\subset X$, $Y_h\subset Y$, with multipliers $Z_h=Y_h$ and exact integration
  of the coupling terms.
\end{corollary}

\begin{proof}
  The inf-sup condition and the continuity of $b$ follow from Lemmas~\ref{lem-composition}
  and~\ref{lem-norm-equivalence}, as in the proof of Proposition~\ref{prop-nl-stability}. For
  the ellipticity, let $H$ be the space of vector fields $V$ on $\base\times\fiber$ with
  $\structinner{V}{V}<\infty$, a Hilbert space with the inner product~\eqref{eq-struct-inner}. By
  Lemma~\ref{lem-norm-equivalence}, the norm of $H$ is equivalent to $\|\cdot\|_Y$ on $Y$, so $Y$
  is a closed subspace of $H$. If $(u,\Sigma,\Theta)\in\ker b$, then
  $\structinner{\gen{\eta}{\zeta}}{\gen{\Sigma}{\Theta}-u\circ\Emb}=0$ for all
  $\gen{\eta}{\zeta}\in Y$, i.e., $\gen{\Sigma}{\Theta}$ is the orthogonal projection of
  $u\circ\Emb$ onto $Y$ in $H$. Hence, by Lemmas~\ref{lem-norm-equivalence}
  and~\ref{lem-composition},
  \begin{equation*}
    c_1\|(\Sigma,\theta)\|_Y^2\le|||\gen{\Sigma}{\Theta}|||^2\le|||u\circ\Emb|||^2\le C_{\Emb}^2\|u\|_X^2\ .
  \end{equation*}
  Since $a_{ST}$ is positive semidefinite,
  $a(u,\Sigma,\Theta;u,\Sigma,\Theta)\ge\alpha_{LE}\|u\|_X^2$, and the previous inequality gives
  the result. In the discrete case, $Y_h$ is finite-dimensional, hence closed, and
  $\gen{\Sigma_h}{\Theta_h}$ is the orthogonal projection of $u_h\circ\Emb$ onto $Z_h=Y_h$, so the
  same argument applies.
\end{proof}

In this argument, the structure is controlled in the kernel by the solid through the projection,
and it is the coercivity of $a_{LE}$, not that of $a_{ST}$, that provides the ellipticity. This is
why only the solid needs Dirichlet boundary conditions.

\begin{remark}
  \label{rem-quadrature}
  With exact integration, the constants of Corollary~\ref{cor-linear} do not depend on the
  meshes. With the quadrature~\eqref{eq-integral-coupling}, the lower bound of
  Lemma~\ref{lem-norm-equivalence} still holds for the multipliers if the quadrature of the structure integrates exactly the
  products of its shape functions and, on the fiber, the quadratic polynomials in $\Xi$, but Lemma~\ref{lem-composition} holds for
  the finite element functions of the solid with a constant that depends on how the quadrature
  points of the structure sample the elements of the solid. The constant is bounded when the
  structure is at least as fine as the solid, and it grows when a quadrature point represents a
  volume of the structure larger than the elements of the solid around it. This is the origin of
  the dependence of the ellipticity constant on the relative mesh sizes, and of the mesh
  conditions of Section~\ref{subs-discrete-analysis}.
\end{remark}

\subsection{The hypotheses of Proposition~\ref{prop-nl-stability} for beams and shells}
\label{app-beam-shell}

The following two results show that the geometrically exact beams and shells of
Sections~\ref{subs-nl-beam} and~\ref{subs-nl-shell} satisfy the structural assumptions of
Proposition~\ref{prop-nl-stability}, namely, that their fiber vectors are linear in $\Xi$ and
preserve its length, the condition on $P_\Lambda$ in (ii), and condition (iii). Conditions (i)
and the bounds on the curvature are, instead, properties of each particular iterate.

\begin{proposition}
  \label{prop-app-beam}
  Let $\gen{r}{\Lambda}$ be a configuration of the geometrically exact beam of
  Section~\ref{subs-nl-beam}, with directors $d_i=\Lambda E_i$, and let
  $\kappa\ge\|\Lambda^T\Lambda'\|$ bound its curvature. Then $R_\Lambda=\mathbb{R}^3$,
  $P_\Lambda=I$, the fiber vector $\Lambda\Xi$ is linear in $\Xi$ with $|\Lambda\Xi|=|\Xi|$,
  $|\partial_\sigma(\Lambda\Xi)|\le\kappa|\Xi|$, and condition (iii) holds with
  $i_{min}=\min(I_1,I_2)$, where $I_1=\int_{\fiber}(\xi^2)^2\dF$ and $I_2=\int_{\fiber}(\xi^1)^2\dF$
  are the principal moments of inertia of the cross-section.
\end{proposition}

\begin{proof}
  The admissible variations of the rotation, $\delta\Lambda=\skw{\beta}\Lambda$, and the
  multipliers $\mu$ are arbitrary vectors of $\mathbb{R}^3$, so $R_\Lambda=\mathbb{R}^3$ and
  $P_\Lambda=I$, which is constant, so the condition on $\partial_\sigma P_\Lambda$ in (ii) holds
  trivially. The vector $\Lambda\Xi$ is linear in $\Xi$, and $|\Lambda\Xi|=|\Xi|$ because $\Lambda$
  is orthogonal. Moreover, $\partial_\sigma(\Lambda\Xi)=\Lambda'\Xi=\Lambda(\Lambda^T\Lambda')\Xi$, so
  $|\partial_\sigma(\Lambda\Xi)|\le\|\Lambda^T\Lambda'\||\Xi|\le\kappa|\Xi|$.

  For the first inequality of (iii), let $a\in\mathbb{R}^3$ and $b\defined\Lambda^Ta$. Since
  $|a\times\Lambda\Xi|^2=|a|^2|\Lambda\Xi|^2-(a\cdot\Lambda\Xi)^2=|b|^2|\Xi|^2-(b\cdot\Xi)^2$,
  \begin{equation*}
    \int_{\fiber}|a\times\Lambda\Xi|^2\dF
    = b\cdot\left(\int_{\fiber}\left(\|\Xi\|^2I-\Xi\otimes\Xi\right)\dF\right)b
    = b\cdot i_{\fiber}\,b\ .
  \end{equation*}
  With $\Xi=\xi^\alpha E_\alpha$ and the principal axes $E_1,E_2$ of the cross-section, for which
  $\int_{\fiber}\xi^1\xi^2\dF=0$, the inertia is
  $i_{\fiber}=I_1E_1\otimes E_1+I_2E_2\otimes E_2+(I_1+I_2)E_3\otimes E_3$. Its smallest eigenvalue is
  $\min(I_1,I_2)$, which is positive because the cross-section has nonzero area, and therefore
  $b\cdot i_{\fiber}b\ge\min(I_1,I_2)|b|^2=\min(I_1,I_2)|a|^2$, since $\Lambda$ is orthogonal.

  For the second inequality of (iii), the fiber has dimension $m=2$ and $\Lambda*E_\alpha=d_\alpha$.
  Since $\{d_1,d_2,d_3\}$ is an orthonormal basis,
  \begin{equation*}
    \sum_{\alpha=1}^2|a\times d_\alpha|^2
    = \sum_{\alpha=1}^2\left(|a|^2-(a\cdot d_\alpha)^2\right)
    = 2|a|^2-(a\cdot d_1)^2-(a\cdot d_2)^2
    = |a|^2+(a\cdot d_3)^2\ \ge\ |a|^2\ ,
  \end{equation*}
  which completes the proof.
\end{proof}

\begin{proposition}
  \label{prop-app-shell}
  Let $\gen{r}{d}$ be a configuration of the geometrically exact shell of
  Section~\ref{subs-nl-shell}, and let $\kappa\ge|\partial_\sigma d|$ bound the gradient of
  its director. Then $R_d=\{a\in\mathbb{R}^3,\ a\cdot d=0\}$, $P_d=I-d\otimes d$, the fiber vector
  $\xi d$ is linear in $\xi$ with $|\xi d|=|\xi|$, $|\partial_\sigma(\xi d)|\le\kappa|\xi|$,
  $|(\partial_\sigma P_d)a|\le\kappa|a|$ for all $a\in R_d$, and condition (iii) holds with
  $i_{min}=t^3/12$.
\end{proposition}

\begin{proof}
  The admissible variations of the director, $\delta d=\beta\times d$, exclude the drilling
  rotation, $\beta\cdot d=0$, and the multipliers satisfy the same constraint, $\mu\cdot d=0$.
  Hence, $R_d$ is the plane orthogonal to the director and, since $|d|=1$, the orthogonal
  projection onto it is $P_d=I-d\otimes d$. The fiber vector $\Lambda*\Xi=\xi d$ is linear in
  $\xi$, $|\xi d|=|\xi|=|\Xi|$, and $|\partial_\sigma(\xi d)|=|\xi||\partial_\sigma d|\le\kappa|\xi|$.

  For the condition on the projection in (ii), differentiating $P_d$ gives
  $\partial_\alpha P_d=-(d_{,\alpha}\otimes d+d\otimes d_{,\alpha})$. For $a\in R_d$, $a\cdot d=0$
  and, therefore, $(\partial_\alpha P_d)a=-(d_{,\alpha}\cdot a)\,d$. Summing over $\alpha$,
  $|(\partial_\sigma P_d)a|^2=\sum_\alpha(d_{,\alpha}\cdot a)^2\le|\partial_\sigma d|^2|a|^2\le\kappa^2|a|^2$.

  For the first inequality of (iii), let $a\in\mathbb{R}^3$. Since $|d|=1$,
  $|a\times d|^2=|a|^2-(a\cdot d)^2=|P_da|^2$, and, since $\fiber=[-t/2,t/2]$,
  \begin{equation*}
    \int_{\fiber}|a\times\xi d|^2\dF
    = |a\times d|^2\int_{-t/2}^{t/2}\xi^2\,\mathrm{d}\xi
    = \frac{t^3}{12}\,|P_da|^2\ .
  \end{equation*}
  For the second inequality, the fiber has dimension $m=1$ and $\Lambda*E_1=d$, so
  $|a\times d|^2=|P_da|^2$, and the inequality holds with equality.
\end{proof}

These two results, together with Proposition~\ref{prop-nl-stability}, show that the
linearized problems of the embedded beams and shells are stable if their configurations are
non-degenerate, their curvatures satisfy $\kappa\rho\le1/\sqrt3$, and the gap is small enough. For
the beam, $\rho^2=(I_1+I_2)/|\fiber|$; for the shell, $\rho^2=t^2/12$.

\bibliographystyle{elsarticle-num}
\bibliography{bibshell}

\end{document}